\documentclass[11pt,a4paper]{article}
\usepackage[T1]{fontenc}
\usepackage{lmodern}
\usepackage[width=160mm,height=241mm,heightrounded]{geometry}
\usepackage{amsmath,amssymb,amsthm,mathtools}
\usepackage{graphicx,booktabs,tabularx,enumitem,placeins,makecell}
\usepackage[font=small,labelfont=bf,labelsep=period]{caption}
\usepackage{authblk}
\usepackage{microtype,xcolor}
\usepackage{tikz}
\usepackage[numbers,sort&compress]{natbib}
\usepackage{hyperref}

\newcommand{\dd}{\mathop{}\!\mathrm{d}}

\newcommand{\eps}{\varepsilon}

\newcommand{\calD}{\mathcal{D}}
\newcommand{\calF}{\mathcal{F}}

\newcommand{\calM}{\mathcal{M}}

\newcommand{\R}{\mathbb{R}}

\newcommand{\x}{\mathbf{x}}
\newcommand{\y}{\mathbf{y}}

\newcommand{\lrbrace}[1]{\left\{#1\right\}}

\newcommand{\abs}[1]{\left|#1\right|}
\newcommand{\inner}[1]{\left\langle#1\right\rangle}

\definecolor{lightblue}{rgb}{0.957,0.963,0.975}
\definecolor{midblue}{rgb}{0.937,0.943,0.965}
\definecolor{deepblue}{rgb}{0.325,0.427,0.569}
\definecolor{blocktitleblue}{rgb}{0.225,0.427,0.669}
\definecolor{lightred}{rgb}{0.996,0.969,0.969}
\definecolor{midred}{rgb}{0.976,0.949,0.949}
\definecolor{deepred}{rgb}{0.686,0.133,0.098}
\definecolor{deepgreen}{rgb}{0,0.5,0}
\definecolor{halfgray}{gray}{0.55}

\definecolor{lightpurple}{rgb}{0.978,0.978,1.0}
\definecolor{deeppurple}{rgb}{0.353,0.275,0.478}

\newcommand{\doi}[1]{\href{https://doi.org/#1}{doi\,\nolinkurl{#1}}}
\hypersetup{colorlinks,breaklinks,linkcolor=green!40!black,citecolor=green!40!black,
  urlcolor=blue!40!black,bookmarksdepth=2,
  pdftitle={Local Well-Posedness of Kohn-Sham Inversion on Closed Manifolds},
  pdfauthor={Yuanming Su and Xin Liu}}
\allowdisplaybreaks[2]
\makeatletter
\let\proof@qed\displaymath@qed
\makeatother
\numberwithin{equation}{section}
\newtheorem{theorem}{Theorem}[section]
\newtheorem{lemma}[theorem]{Lemma}
\newtheorem{corollary}[theorem]{Corollary}
\newtheorem{proposition}[theorem]{Proposition}
\newtheorem{definition}[theorem]{Definition}
\theoremstyle{remark}
\newtheorem{remark}[theorem]{Remark}
\setlist{itemsep=2pt,topsep=4pt}
\begin{document}
\title{ \textbf{Local Well-Posedness of Kohn–Sham Inversion on Closed Manifolds}\footnote{The work of Xin Liu was supported in part by the National Natural Science Foundation of China (Nos. 12125108, 12631014, and 12288201).}}

\author[1,2]{Yuanming Su}
\author[1,2]{Xin Liu}

\affil[1]{\small State Key Laboratory of Mathematical Sciences, Academy of Mathematics and Systems Science, Chinese Academy of Sciences, Beijing 100190, China}

\affil[2]{\small School of Mathematical Sciences, University of Chinese Academy of Sciences, Beijing 100049, China}
\date{}
\maketitle


\begin{abstract}
Kohn--Sham inversion seeks an effective potential under which a noninteracting system reproduces a prescribed electron density in its ground state.
Despite substantial progress in one dimension, a general theory of well-posedness in higher dimensions has remained elusive.
In this paper, we establish the local well-posedness of Kohn--Sham inversion on smooth, closed, connected Riemannian manifolds of arbitrary dimension $d$.
More precisely, near any reference potential with a positive Fermi gap, we prove that the Kohn--Sham map $\calF:v\mapsto\rho_v$ is a local real-analytic diffeomorphism modulo constants.
This result holds for two pairs of potential and density spaces $(H^s,H^{s+2})$ with $s>0$ and $s+2>\frac{d}{2}$, and $(L^p,W^{2,p})$ with $1<p<\infty$ and $p>\frac{d}{2}$.
In particular, the latter accommodates Coulomb singularities in three dimensions for $\frac{3}{2}<p<3$.
For both pairs, we derive two-sided Lipschitz estimates on $\calF$ and an explicit radius for local $v$-representability.
The two-derivative gap is sharp for stable inversion, as any compact weakening of the density norm destroys the continuity of the inverse $\calF^{-1}$.
We further show that, for every $1\leq q<\infty$, any nonnegative $L^q$ density of mass $N$ can be approximated in $L^q$ by ground-state densities generated by smooth potentials with a positive Fermi gap.
Moreover, for smooth reference potentials, we identify the principal symbol of the inverse response operator $\chi_0^{-1}$ as $-\frac{|\xi|_g^2}{4\rho_0(x)}$, which indicates the heightened sensitivity of KS inversion to density errors in low-density regions and to high-frequency density perturbations.
Numerical experiments on periodic, atomic, and molecular systems illustrate these effects.
\end{abstract}

{\small\tableofcontents}

\section{Introduction}\label{sec:introduction}

Kohn--Sham (KS) density functional theory is one of the most widely used methods for computing the ground-state properties of molecules and materials \cite{HohenbergKohn1964,KohnSham1965,Burke2012}.
Its central idea is to reproduce the ground-state density of an interacting electron system by means of an auxiliary system of noninteracting electrons moving in an effective potential. Consider a system of $N$ nonrelativistic electrons in a domain $\Omega\subset \R^d$ and treat them as spinless fermions.
The KS model amounts to solving the following KS equations
\begin{equation*}
  \begin{cases}
    h_{v_{\rm s}}\psi_i:= \left(-\frac{1}{2}\Delta+v_{\rm s}[\rho]\right)\psi_i=\eps_i\psi_i,\\
    \inner{\psi_i,\psi_j}:=\displaystyle\int_{\Omega}\overline{\psi_i(x)}\psi_j(x)\dd x=\delta_{ij},\quad 1\leq i,j\leq N.
  \end{cases}
\end{equation*}
Here $\{(\eps_i,\psi_i)\}_{i=1}^N$ correspond to the $N$ lowest eigenpairs; $\rho:=\sum_{i=1}^{N}\abs{\psi_i}^2$ refers to the electron density. The effective KS potential is given by
$$ v_{\rm s}[\rho]:=v_{\rm ext}+v_{\rm H}[\rho]+v_{\rm xc}[\rho], $$
where $v_{\rm ext}$ is the external potential, typically generated by the nuclei, and $v_{\rm H}[\rho]$ is the Hartree potential, which accounts for the classical Coulomb repulsion between electrons.
The exchange--correlation potential $v_{\rm xc}[\rho]$ is defined as the functional derivative of the exchange--correlation energy $E_{\rm xc}$ with respect to the electron density $\rho$.
Since the exact form of $E_{\rm xc}$ is in general unknown, one needs to approximate it in practice, thereby introducing modeling errors and potentially limiting the accuracy of KS calculations \cite{Cohen2008,Burke2012}.
Over the past several decades, numerous approximations to $E_{\rm xc}$ have been developed and successfully applied to a wide range of physical and chemical systems \cite{Perdew2001,Mardirossian2017}.
However, the accuracy of a given approximation may vary considerably from one system to another, and a universally reliable approximation is still lacking.

A promising approach to assessing and improving these approximations is through \emph{KS inversion}.
The starting point is a highly accurate ground-state electron density $\rho_{\rm tar}$ of an interacting $N$-electron system.\footnote{Such reference densities can be obtained from high-level \emph{ab initio} calculations, including full configuration interaction (FCI)~\cite{Khanna2025}, coupled-cluster calculations at the CCSD and CCSD(T) levels~\cite{Gould2023,Callow2020}, and complete active space self-consistent field (CASSCF) calculations~\cite{Boguslawski2013}.}
Then one seeks an effective  potential $v$ under which the corresponding noninteracting system has the same ground-state density. From a mathematical point of view, the KS inversion problem can be formulated as follows.
\begin{definition}[KS inversion]\label{def:ks-inversion}
Given a target density $\rho_{\rm tar}$, the KS inversion problem is to find an effective potential $v$, modulo additive constants, such that
$$ \sum_{i=1}^{N} |\psi_i|^2 = \rho_{\rm tar} \quad \text{a.e. in } \Omega, $$
where $\{\psi_i\}_{i=1}^{N}$ are orthonormal eigenfunctions of $h_v:=-\frac{1}{2}\Delta + v$ associated with its $N$ lowest eigenvalues, counted with multiplicity.
\end{definition}

Once such a potential $v$ is available, the corresponding exchange--correlation potential can be readily obtained via
$$ v_{\rm xc}^{\rm ref} = v - v_{\rm ext} - v_{\rm H}[\rho_{\rm tar}]. $$
The reference potentials so obtained provide valuable benchmarks for the assessment, correction, and design of exchange--correlation functionals \cite{vanLeeuwen1994,Kanungo2019}, thereby offering a means of systematically improving the accuracy of KS density functional theory.

A variety of numerical approaches have been developed for KS inversion, including penalty methods \cite{ZMP1994,KumarHarbola2020,Penz2023,ChaiLuber2026}, reduced potential optimization \cite{WuYang2003,JensenWasserman2018}, KS response methods \cite{ZhangCarter2018,Callow2020,Erhard2022,Gould2023}, PDE-constrained optimization \cite{JensenWasserman2018,Kanungo2019,ShiWasserman2021}, and Moreau--Yosida regularization \cite{Laestadius2018,Penz2023,Herbst2025,Bakkestuen2026}.
For comparative studies and related variational formulations, we refer to \cite{ShiWasserman2021,Kaiser2025,Sheng2026}.

In practice, even highly accurate reference densities are subject to errors arising from both the underlying \emph{ab initio} calculations and the numerical representation of the densities. A fundamental question thus arises as to how reliably one can recover the effective potential from an approximate density.
Despite the extensive literature on numerical methods for KS inversion, its well-posedness remains incompletely understood, particularly in dimensions $d\geq 2$. The aim of this paper is to develop a general mathematical framework for the well-posedness of KS inversion.

\subsection{Well-posedness}\label{sec:intro-wellposed}

Consider the one-particle Hamiltonian $h_v:=-\frac{1}{2}\Delta+v$ with appropriate boundary conditions.
Whenever the ground-state density is uniquely determined by the potential $v$, we define the \emph{Kohn--Sham map} by
\begin{equation}\label{eq:intro-ksmap}
  \mathcal F:v\mapsto\rho_v :=\sum_{i=1}^{N}\abs{\psi_i(v)}^2,
\end{equation}
where $\{\psi_i(v)\}_{i=1}^N$ are orthonormal eigenfunctions of $h_v$ associated with its $N$ lowest eigenvalues, counted with multiplicity.

By construction,
$$ \mathcal F(v+c)=\mathcal F(v),~~ c\in\R, \quad\text{and}\quad \int_\Omega\mathcal F(v)(x)\dd x=N. $$
Let $X$ and $Y$ denote the ambient normed spaces of potentials and densities, respectively.
In view of these identities, we work with the quotient space $X/\R$ of potentials modulo additive constants and restrict the target densities to those of mass $N$.
We use $v$ to denote both a potential and its equivalence class in $X/\R$.
In the setting of Section~\ref{sec:functional-setting}, we identify $X/\R$ with the mean-zero subspace $X_\diamond$ defined in \eqref{eq:mean-zero}.

Given a class of admissible potentials $\mathcal V\subset X/\R$ and a prescribed class of target densities $\mathcal D\subset Y$ such that $\mathcal F:\mathcal V\to\mathcal D$ is well defined, the KS inversion problem amounts to solving
\begin{equation*}
  \mathcal F(v)=\rho_{\rm tar}
\end{equation*}
for a given $\rho_{\rm tar}\in\mathcal D$. We say that the KS inversion problem is \emph{well-posed} if the following three conditions hold.
\begin{enumerate}[label=\textnormal{(\roman*)},leftmargin=2.25em]
\item \emph{Existence (v-representability).} Every target density $\rho_{\rm tar}\in\mathcal D$ is noninteracting $v$-representable. Equivalently, $\mathcal F$ is surjective, i.e.,
\begin{equation*}
  \operatorname{Range}(\mathcal F)=\mathcal D.
\end{equation*}

\item \emph{Uniqueness.} The representing potential is unique up to an additive constant. Equivalently, $\mathcal F$ is injective, i.e.,
\begin{equation*}
  v_1,v_2\in\mathcal V,\quad \mathcal F(v_1)=\mathcal F(v_2) \quad\Longrightarrow\quad v_1=v_2.
\end{equation*}

\item \emph{Stability.} The representing potential depends continuously on the target density, i.e., $\mathcal F^{-1}:\mathcal D\to\mathcal V$ is continuous with respect to the norm of $Y$ and the quotient norm of $X/\R$.
A stronger, quantitative form of stability is given by the Lipschitz estimate
\begin{equation*}
  \|v_1-v_2\|_{X/\R} \leq C\|\mathcal F(v_1)-\mathcal F(v_2)\|_Y, \quad v_1,v_2\in\mathcal V,
\end{equation*}
for some constant $C>0$.
\end{enumerate}

\subsection{Related work}\label{sec:intro-related}

Among the three issues discussed above, uniqueness is known to hold under fairly general assumptions. For $\Omega=\R^d$, Garrigue~\cite{Garrigue2018} derived the Hohenberg--Kohn theorem from the strong unique continuation property for many-body Schr\"odinger operators. Setting the interparticle interaction to zero yields uniqueness of the KS potential up to an additive constant within the class $L^p(\R^d)+L^\infty(\R^d)$ with $p>\max\{\frac{2d}{3},2\}$.
More recently, for a connected open set $\Omega\subset\R^d$, Corso~\cite{Corso2026Maximal} established the same uniqueness result for noninteracting systems within the larger class of Laplace form-bounded potentials.

The remaining two issues, existence and stability, concern the range of $\mathcal F$ and the regularity of its inverse, respectively, which depend crucially on the choice of function spaces. 
For a bounded connected domain $\Omega\subset\R^d$, Garrigue~\cite{Garrigue2021} proved that $\mathcal F$, restricted to potentials in $L^p(\Omega)~ (p>\max\{\frac{2d}{3},2\})$ with nondegenerate ground states, is compact as a map into $W^{1,1}(\Omega)$. In particular, $\operatorname{Range}(\mathcal F)$ has empty interior in $\{\rho\in W^{1,1}(\Omega):\int_\Omega\rho=N\}$, and $\mathcal F^{-1}$ is discontinuous. This suggests that the $W^{1,1}(\Omega)$ norm does not fully capture the gain in regularity under $\mathcal F$ and is too weak to ensure the stability of KS inversion.

More recently, positive results have been obtained in one dimension by adopting a weaker topology on the potentials and a stronger one on the densities.
For $\Omega=\mathbb T$ or $I=(0,1)$, we denote by $H^1_+(\Omega)$ the set of strictly positive functions in $H^1(\Omega)$, namely,
$$ H^1_+(\Omega):=\left\{\rho\in H^1(\Omega):\rho>0\ \text{on}\ \overline{\Omega}\right\}. $$
On the one-dimensional torus $\mathbb T$, Sutter et al.~\cite{Sutter2024} proved that every $\rho\in H^1_+(\mathbb T)$ of mass $N$ is ensemble $v$-representable by a potential in $H^{-1}(\mathbb T)$.
In the noninteracting case, Corso~\cite{Corso2025,Corso2026Interval} subsequently established pure-state $v$-representability of every such density and uniqueness of the representing potential up to an additive constant.
On the unit interval $I$ with generalized Neumann boundary conditions, Corso~\cite{Corso2026Interval} proved that the KS map
$$ \mathcal F\colon (H^1(I))^*/\R \longrightarrow
\left\{\rho\in H^1_+(I):\int_I\rho=N\right\} $$
is bijective.
Corso and Laestadius~\cite{CorsoLaestadius2025} further showed that $\mathcal F^{-1}$ is locally Lipschitz continuous and real analytic.
They also noted that both regularity results extend to $\Omega=\mathbb T$ for odd $N$~\cite[Remark~2.5]{CorsoLaestadius2025}.

In dimensions $d\geq 2$, a general characterization of $\operatorname{Range}(\mathcal F)$ in terms of verifiable density conditions remains an open problem. A natural starting point is the class of $N$-representable densities
with finite kinetic energy~\cite{Harriman1981,Lieb1983}.
For a general domain $\Omega$ with volume measure $\mu$, we denote
this class by
$$
\calD_N(\Omega):=\Big\{\rho\in L^1(\Omega):
\rho\geq 0,\quad \int_\Omega\rho\dd \mu=N,\quad
\sqrt{\rho}\in H^1(\Omega)\Big\}.
$$
For $\Omega=\R^3$, the classical formulation of Lieb~\cite{Lieb1983} adopts the density space $L^1(\R^3)\cap L^3(\R^3)$ and its dual potential space $\mathcal V_{\rm Lieb}:=L^{\frac{3}{2}}(\R^3)+L^\infty(\R^3)$.
Within this framework, however, $N$-representability alone does not imply noninteracting $v$-representability, as illustrated by the counterexamples in~\cite{EnglischEnglisch1983,Wagner2014}.

More recently, OpenAI~\cite{OpenAI2026} showed that such a failure can occur even for the ground-state density of an interacting Coulomb system.
Specifically, they constructed a three-electron Coulomb molecule whose spin-summed ground-state density $\rho\in\calD_3(\R^3)$ cannot be reproduced by any noninteracting ground-state ensemble associated with a spin-independent local potential in $\mathcal V_{\rm Lieb}$.
In a subsequent preprint, Haycraft~\cite{Haycraft2026} reported a pure-state representation of the same density by a local potential outside $\mathcal V_{\rm Lieb}$, further illustrating the importance of the choice of the potential space.

While a general characterization of $v$-representable densities remains open, a related line of work focuses on the closure of this set in suitable topologies. 
For $\Omega=\R^3$, Lieb~\cite{Lieb1983} showed that the ensemble $v$-representable densities associated with potentials in $\mathcal V_{\rm Lieb}$ are dense in $\calD_N(\R^3)$ with respect to the $L^1(\R^3)\cap L^3(\R^3)$ norm.
For a connected open set $\Omega\subset\R^d$ with Lipschitz boundary, Garrigue~\cite{Garrigue2022} obtained a constructive approximation result in the ensemble setting. Specifically, for every $\rho\in\calD_N(\Omega)$ satisfying $\rho>0$ a.e. and $\sqrt{\rho}\in H_0^1(\Omega)$, he constructed a sequence of bounded, compactly supported potentials whose associated ensemble ground-state densities $\rho_n$ satisfy $\sqrt{\rho_n}\to\sqrt{\rho}$ strongly in $H^1(\Omega)$.
For an open interval $\Omega\subset\R$, he further proved that noninteracting pure-state $v$-representable densities are dense in the set of all nonnegative densities of mass $N$ in $L^1(\Omega)$ with respect to the $L^1(\Omega)$ norm.

In summary, the theory of KS inversion remains incomplete in dimensions $d\geq 2$. The aim of this paper is to develop a general mathematical framework for KS inversion in higher dimensions.
On a smooth, closed, connected Riemannian manifold $\mathcal M$, we establish local $v$-representability and stability for the pairs $(H^s,H^{s+2})$ and $(L^p,W^{2,p})$ at any reference potential with a positive Fermi gap.
We further show that every nonnegative density of mass $N$ in $L^q(\mathcal M)$, $1\leq q<\infty$, can be approximated in $L^q(\mathcal M)$ by pure-state densities generated by smooth potentials with a positive Fermi gap.

Table~\ref{tab:literature} compares our results with those in the literature.

\begin{table}[!htb]
\centering
\caption{Summary of results on the well-posedness of KS inversion.}
\label{tab:literature}
\footnotesize
\setlength{\tabcolsep}{1.35pt}
\renewcommand{\arraystretch}{1.32}
\newcommand{\kscell}[2][c]{%
  \begingroup\renewcommand{\arraystretch}{1.02}%
  \begin{tabular}[c]{@{}#1@{}}#2\end{tabular}\endgroup}
\newcommand{\ksspace}[2]{%
  \kscell{$#1$\\{\scriptsize\thickmuskip=2mu $(#2)$}}}
\begin{tabular*}{\linewidth}{@{\extracolsep{\fill}}lcccccc@{}}
\toprule
Reference & Domain & \kscell{Potential\\space} & \kscell{Density\\space} & Representability & Uniqueness & Stability \\
\midrule
Garrigue~\cite{Garrigue2018} & $\mathbb R^d$ & \ksspace{L^p+L^\infty}{p>\max\{\frac{2d}{3},2\}} & $\mathcal D_{\mathrm{gs}}$ & --- & Yes & --- \\
\addlinespace[5pt]
Garrigue~\cite{Garrigue2021} & Bounded $\Omega$ & \ksspace{L^p}{p>\max\{\frac{2d}{3},2\}} & $W^{1,1}$ & Empty interior & Yes & Discontinuous \\
\addlinespace[5pt]
Sutter et al.~\cite{Sutter2024} & $\mathbb T$ & $H^{-1}$ & $H^1_{+}$ & Global (ensemble) & --- & --- \\
\addlinespace[5pt]
Corso~\cite{Corso2025,Corso2026Interval} & $\mathbb T$ & $H^{-1}$ & $H^1_{+}$ & Global (pure) & Yes & \kscell{Locally Lipschitz\\and analytic\\(odd $N$)} \\
\addlinespace[5pt]
\kscell[l]{Corso~\cite{Corso2026Interval}\\ Corso \& Laestadius~\cite{CorsoLaestadius2025}} & $I$ & $(H^1)^*$ & $H^1_{+}$ & Global (pure) & Yes & \kscell{Locally Lipschitz\\and analytic} \\
\addlinespace[5pt]
Corso~\cite{Corso2026Maximal} & Open $\Omega$ & Form-bounded & $\mathcal D_{\mathrm{gs}}$ & --- & Yes & --- \\
\midrule
This work & $\mathcal M$ & \ksspace{H^s}{s>0} & \ksspace{H^{s+2}}{s+2>\frac{d}{2}} & Local (pure) & Yes & \kscell{Locally Lipschitz\\and analytic} \\
\addlinespace[3pt]
This work & $\mathcal M$ & \ksspace{L^p}{1<p<\infty} & \ksspace{W^{2,p}}{p>\frac{d}{2}} & Local (pure) & Yes & \kscell{Locally Lipschitz\\and analytic} \\
\addlinespace[3pt]
This work & $\mathcal M$ & $C^\infty$ & \ksspace{L^q}{1\le q<\infty} & Dense (pure) & Yes & --- \\
\bottomrule
\end{tabular*}

\par\vspace{5pt}
\begin{minipage}{\linewidth}
\footnotesize
\begin{itemize}[leftmargin=1.35em,labelsep=.5em,itemsep=2pt, topsep=2pt,parsep=0pt,partopsep=0pt]
\item A dash ``---'' indicates that no claim is made here.

\item $\mathbb T$ denotes the one-dimensional torus, and $I=(0,1)$ denotes the unit interval with generalized Neumann boundary conditions. $\mathcal M$ is a smooth, closed, connected Riemannian manifold.

\item Throughout the table, potentials are understood modulo
additive constants, and densities satisfy the particle-number
constraint $\int_\Omega\rho\dd \mu=N$.

\item $\mathcal D_{\mathrm{gs}}$ denotes the set of ground-state densities. For $D=\mathbb T$ or $I$, $H^1_{+}(D):=\{\rho\in H^1(D):\rho>0\text{ on }\overline D\}$.


\end{itemize}
\end{minipage}
\end{table}


\subsection{Main idea and contributions}\label{sec:intro-contributions}

Motivated by the above discussion, we aim to develop a general mathematical framework for the well-posedness of KS inversion in higher dimensions.
We consider a smooth, closed, connected Riemannian manifold $(\mathcal M,g)$ of arbitrary dimension $d$.
Our main idea is to identify appropriate potential and density spaces in which the inverse function theorem in Banach spaces can be applied to the KS map $\mathcal F$.
The key to this approach lies in the analysis of the Fr\'echet derivative of $\mathcal F$ at a reference potential $v_0$ with a positive Fermi gap, namely, the static KS response operator $\chi_0:=D\mathcal F(v_0)$.
We show that $\chi_0$ is a compact perturbation of an isomorphism and hence a Fredholm operator of index zero.
By characterizing its kernel and range, we further establish that $\chi_0$ induces an isomorphism between the space of potentials modulo additive constants and the space of density perturbations with zero integral.
We write $\chi_0^{-1}$ for the inverse between the mean-zero subspaces and use the same notation for its extension by zero on constants.
For smooth reference potentials, we use pseudodifferential calculus to determine the principal symbols of $\chi_0$ and $\chi_0^{-1}$.

The main contributions of this paper are summarized as follows.
\begin{enumerate}[label=\textnormal{(\roman*)},leftmargin=2.25em]

\item \emph{Regularity of the KS map.}
We establish a two-derivative gain in regularity for the KS map $\mathcal F$.
More precisely, we identify the following two pairs of potential and density spaces
$$
(X,Y)=
\begin{cases}
(H^s,H^{s+2}), & s>0,\quad s+2>\frac{d}{2},\\
(L^p,W^{2,p}), & 1<p<\infty,\quad p>\frac{d}{2},
\end{cases}
$$
for which $\mathcal F$ is real analytic near any reference potential with a positive Fermi gap.
The two-derivative gain is sharp for stable inversion, as any reduction in the Sobolev order of the density norm destroys
the continuity of $\mathcal F^{-1}$.

\item \emph{Local well-posedness of KS inversion.}
For either pair $(X,Y)$ and any reference potential $v_0$ with a positive Fermi gap, we prove that the KS map $\mathcal F$ is a local real-analytic diffeomorphism from potentials modulo additive constants to densities of mass $N$.
We establish a two-sided Lipschitz estimate for $\mathcal F$ and derive a quantitative sufficient condition for local $v$-representability near $\rho_0=\mathcal F(v_0)$.

\item \emph{Structure of the static KS response operator.}
For either pair $(X,Y)$, we establish the decomposition
$$
\chi_0
=-4M_{\sqrt{\rho_0}}(I-\Delta_g)^{-1}
M_{\sqrt{\rho_0}}+K_0,
$$
where $\Delta_g$ is the Laplace--Beltrami operator and $M_f$ denotes multiplication by $f$. For $f\in Y$, the operators $M_f:X\to X$ and $M_f:Y\to Y$ are bounded.
Both $(I-\Delta_g)^{-1}$ and the first term on the right are isomorphisms from $X$ onto $Y$, and $K_0:X\to Y$ is compact.
For smooth reference potentials $v_0\in C^{\infty}(\calM)$, we further show that $\chi_0$ is an elliptic pseudodifferential operator of order $-2$ with principal symbol
$-\frac{4\rho_0(x)}{|\xi|_g^2}$ for $0\ne\xi\in T_x^*\mathcal M$, where $|\cdot|_g$ is the norm on covectors induced by $g$.

\item \emph{Approximation by pure-state $v$-representable densities.}
For every $N\geq 1$ and $1\leq q<\infty$, we prove that any nonnegative density of mass $N$ in $L^q(\mathcal M)$ can be approximated in the $L^q$ norm by ground-state densities of noninteracting systems with smooth potentials and a positive Fermi gap.
Consequently, the reference densities for our local well-posedness result are dense in the set of all nonnegative $L^q(\mathcal M)$ densities of mass $N$.

\item \emph{Sensitivity analysis and numerical validation.}
Combining a local linearization of the inverse KS map with a principal symbol analysis of $\chi_0^{-1}$, we provide a mathematical explanation for the sensitivity of KS inversion to density errors in low-density regions and to high-frequency density perturbations.
Numerical experiments on atomic, molecular and periodic systems illustrate these effects.

\end{enumerate}

\subsection{Organization}

The remainder of this paper is organized as follows.
Section~\ref{sec:results} introduces the basic setting and states the main theorems.
Section~\ref{sec:preliminaries} establishes the regularity and real analyticity of the KS map.
Section~\ref{sec:response} characterizes the kernel and range of the static KS response operator $\chi_0$ and determines the principal symbols of $\chi_0$ and $\chi_0^{-1}$ for smooth reference potentials.
Section~\ref{sec:inversion} proves local well-posedness, gives quantitative bounds for KS inversion, and examines how stability depends on the density norm.
It also establishes local analyticity of the constrained-search kinetic energy.
Section~\ref{sec:approximation} proves the approximation theorem by constructing smooth potentials with a positive Fermi gap.
Section~\ref{sec:numerics} presents numerical experiments illustrating how the sensitivity of KS inversion depends on the local electron density and the frequency of density perturbations.
Section~\ref{sec:conclusions} concludes the paper and discusses future directions.

Appendix~\ref{app:calculus} establishes the elliptic inversion result used in the analysis of the KS response operator.
It then derives asymptotic estimates for the response and inverse response to localized high-frequency perturbations.
Appendix~\ref{app:endpoints} provides two counterexamples illustrating the necessity of the regularity assumptions in our local well-posedness theorem.

\section{Main results}\label{sec:results}

\subsection{Basic setting}\label{sec:functional-setting}

We now specialize the KS map introduced in Section~\ref{sec:intro-wellposed} to a smooth, closed, connected Riemannian manifold $(\mathcal M,g)$ of dimension $d\geq 1$.
Throughout the paper, all integrals over $\mathcal M$ are taken with respect to the Riemannian volume measure $\dd \operatorname{vol}_g$, which is omitted from the notation.
We write $|\mathcal M|=\operatorname{Vol}_g(\mathcal M)$ and denote the Riemannian distance by $d_g$.
In local coordinates, the metric matrix $(g_{ij})$ has inverse $(g^{ij})$ and determinant $|g|$.

For $1\leq p\leq\infty$, the Lebesgue space $L^p(\mathcal M)$ consists of equivalence classes of measurable functions $f$ with finite norm~\cite[Section~8]{BehzadanHolst2022}
$$
\|f\|_p:=\|f\|_{L^p(\mathcal M)}=
\begin{cases}
\displaystyle\left(\int_{\mathcal M}|f|^p\right)^{\frac{1}{p}}, & 1\leq p<\infty,\\[6pt]
\displaystyle\operatorname*{ess\,sup}_{x\in\mathcal M}|f(x)|, & p=\infty.
\end{cases}
$$
Two functions are identified if they agree almost everywhere.
On $L^2(\mathcal M;\mathbb C)$, we use the inner product $\langle f,h\rangle_{L^2}=\int_{\mathcal M}\overline f h$.

For any nonnegative integer $k$ and $1<p<\infty$, we define the Sobolev space $W^{k,p}(\mathcal M)$ as the completion of $C^\infty(\mathcal M)$ with respect to the norm~\cite[Definition~2.1]{Hebey1999}
$$
\|f\|_{W^{k,p}}:=\sum_{j=0}^k\|\nabla_g^j f\|_p
=\sum_{j=0}^k\left(\int_{\mathcal M}|\nabla_g^j f|_g^p\right)^{\frac{1}{p}}.
$$
Here $\nabla_g^0 f=f$, and $\nabla_g^j f$ denotes the $j$th covariant derivative of $f$ with respect to the Levi-Civita connection for $j\geq 1$.
We extend the metric pairing $\langle\cdot,\cdot\rangle_g$ by complex bilinearity, so that the pointwise tensor norm satisfies $|T|_g^2=\langle\overline T,T\rangle_g$.
The resulting Sobolev norm is equivalent to the one defined using local coordinates and a partition of unity~\cite[Section~9.3]{BehzadanHolst2022}.

For $p=2$, we extend the Sobolev scale to arbitrary real orders using the spectral decomposition of the nonnegative Laplace--Beltrami operator $-\Delta_g$ on $L^2(\mathcal M)$ with domain $W^{2,2}(\mathcal M)$.
Since $\mathcal M$ is closed and connected, there exists an orthonormal basis $\{\omega_j\}_{j=0}^\infty$ of $L^2(\mathcal M)$ consisting of smooth, real-valued eigenfunctions satisfying
$$
-\Delta_g\omega_j=\nu_j\omega_j,\quad 0=\nu_0<\nu_1\leq\nu_2\leq\cdots\to\infty,
$$
where $\omega_0=|\mathcal M|^{-\frac{1}{2}}$ and the eigenvalues are counted with multiplicity.
We denote the bilinear pairing between $\mathcal D'(\mathcal M)$ and $C^\infty(\mathcal M)$ by $\langle\cdot,\cdot\rangle_{\mathrm{dist}}$.
For $f\in L^1(\mathcal M)$ and $\varphi\in C^\infty(\mathcal M)$, this pairing is given by $\langle f,\varphi\rangle_{\mathrm{dist}}=\int_{\mathcal M}f\varphi$.
For $f\in\mathcal D'(\mathcal M)$, we write $\widehat f_j:=\langle f,\omega_j\rangle_{\mathrm{dist}}$ for its $j$th Fourier coefficient.
The Sobolev space of order $s\in\R$ admits the spectral characterization~\cite[Eq.~(3.8)]{DelgadoRuzhansky2018}
$$
H^s(\mathcal M):=\left\{f\in\mathcal D'(\mathcal M):\sum_{j=0}^\infty(1+\nu_j)^s|\widehat f_j|^2<\infty\right\}.
$$
With $\Lambda=(I-\Delta_g)^{\frac{1}{2}}$, the spectral norm
$$
\|f\|_{H^s}:=\|\Lambda^s f\|_{L^2}=\left(\sum_{j=0}^\infty(1+\nu_j)^s|\widehat f_j|^2\right)^{\frac{1}{2}}
$$
makes $\Lambda^s:H^s(\mathcal M)\to L^2(\mathcal M)$ an isometric isomorphism.
This spectral norm is equivalent to the standard Sobolev norm in local coordinates~\cite[Chapter~4, Section~3]{Taylor2011}.
In particular, $H^k(\mathcal M)=W^{k,2}(\mathcal M)$ with equivalent norms for every nonnegative integer $k$.

We omit the domain $\mathcal M$ in the notation of function spaces whenever no confusion arises.
For normed spaces $E$ and $F$, we write $E\hookrightarrow F$ and $E\Subset F$ for continuous and compact embeddings, respectively.
Let $B_E(u,r)$ denote the open ball in $E$ of radius $r$ centered at $u$.
We write $\mathcal L(E,F)$ for the space of bounded linear maps from $E$ to $F$ with operator norm $\|\cdot\|_{E\to F}$ and set $\mathcal L(E):=\mathcal L(E,E)$.
The notation $T:E\xrightarrow{\sim}F$ means that $T$ is a Banach space isomorphism.
For an $E$-valued remainder $R$, we write $R=O_E(a)$ if $\|R\|_E=O(a)$.

We consider the two pairs of real Banach spaces introduced in Section~\ref{sec:intro-contributions},
\begin{equation}\label{eq:space-pairs}
  (X,Y)=
  \begin{cases}
    (H^s,H^{s+2}), & s>0,\quad s+2>\frac{d}{2},\\
    (L^p,W^{2,p}), & 1<p<\infty,\quad p>\frac{d}{2}.
  \end{cases}
\end{equation}
Here $X$ and $Y$ are the ambient spaces of real-valued potentials and densities, respectively.
We denote their complexifications by $X_{\mathbb C}:=X+\mathrm i X$ and $Y_{\mathbb C}:=Y+\mathrm i Y$, retaining $\|\cdot\|_X$ and $\|\cdot\|_Y$ for the corresponding norms.

To account for the additive constant in the potential and the particle-number constraint on the density, we decompose each function space into its constant and mean-zero subspaces.
For any Sobolev or Lebesgue space $E$ considered below, let
\begin{equation}\label{eq:mean-zero}
  E_\diamond:=\{f\in E:\langle f,1\rangle_{\mathrm{dist}}=0\},\quad
  \Pi_{\rm c}f:=\frac{1}{|\mathcal M|}\langle f,1\rangle_{\mathrm{dist}}\,1.
\end{equation}
Since $\omega_0=|\mathcal M|^{-\frac{1}{2}}$, we have $\Pi_{\rm c}f=\widehat f_0\omega_0$.
The distributional pairing in \eqref{eq:mean-zero} is well defined even for $f\in H^t$ with $t<0$, since $1\in C^\infty(\mathcal M)$.
For $f\in L^1$, it reduces to $\langle f,1\rangle_{\mathrm{dist}}=\int_{\mathcal M}f$.
In particular, on $L^2$ we have the orthogonal projection
$$
  \Pi_{\rm c}f=\frac{1}{|\mathcal M|}\langle 1,f\rangle_{L^2}\,1.
$$
On each space $E$, $\Pi_{\rm c}$ is a bounded projection onto the constant functions, and $I-\Pi_{\rm c}$ is the complementary projection onto $E_\diamond$.
Thus $E_\diamond=\ker\Pi_{\rm c}$ is a closed subspace of codimension one, and
$$
  E=\operatorname{span}\{1\}\oplus E_\diamond,\quad
  f=\Pi_{\rm c}f+(I-\Pi_{\rm c})f.
$$

For the potential space, this decomposition identifies $X/\R$ with $X_\diamond$ by assigning to each equivalence class $[v]$ its unique mean-zero representative $(I-\Pi_{\rm c})v$.
The quotient norm on $X/\R$ is equivalent to the $X$-norm of this representative since $I-\Pi_{\rm c}$ is bounded on $X$.
Any two densities in $Y$ of mass $N$ have the same constant component $\frac{N}{|\mathcal M|}\,1$, so their difference belongs to $Y_\diamond$.

For $v\in X$, the one-particle Hamiltonian $h_v=-\frac{1}{2}\Delta_g+v$ is defined through the sesquilinear form
\begin{equation*}
  \mathfrak h_v(u,w):=\frac{1}{2}\int_{\mathcal M}\langle\nabla_g\overline u,\nabla_g w\rangle_g
  +\int_{\mathcal M}\overline u\,v w,\quad u,w\in H^1(\mathcal M;\mathbb C).
\end{equation*}
As shown in Section~\ref{sec:preliminaries}, $\mathfrak h_v$ is closed and bounded from below, and the associated self-adjoint operator $h_v:D(h_v)\subset L^2(\mathcal M;\mathbb C)\to L^2(\mathcal M;\mathbb C)$ has compact resolvent.
For a self-adjoint operator $T$ bounded from below with compact resolvent, we list its eigenvalues $\eps_1(T)\leq\eps_2(T)\leq\cdots$ with multiplicity.
For $h_v$, we write $\eps_i(v):=\eps_i(h_v)$ and denote the corresponding orthonormal eigenfunctions by $\{\psi_i(v)\}_{i\geq 1}$.
Since $v$ is real, we may choose all the $\psi_i(v)$ to be real-valued.

\subsection{Regularity of the KS map}\label{sec:ks-map-regularity}

We first examine the regularity of the densities in \eqref{eq:intro-ksmap} and their dependence on the potential.
For a fixed particle number $N\geq 1$, define
\begin{equation*}
  \mathcal G_N(X):=\{v\in X:\eps_N(v)<\eps_{N+1}(v)\}.
\end{equation*}
We refer to elements of $\mathcal G_N(X)$ as \emph{gapped potentials}.
For $v\in\mathcal G_N(X)$, choose $\mu\in(\eps_N(v),\eps_{N+1}(v))$ and let $P(v):L^2(\mathcal M;\mathbb C)\to L^2(\mathcal M;\mathbb C)$ denote the orthogonal projection onto the occupied space $\operatorname{span}_{\mathbb C}\{\psi_1(v),\ldots,\psi_N(v)\}$.
The KS map in \eqref{eq:intro-ksmap} then admits the representation
\begin{equation}\label{eq:density-map}
  P(v):=\boldsymbol 1_{(-\infty,\mu)}(h_v),\quad
  \rho_v(x):=\sum_{i=1}^N|\psi_i(v)(x)|^2=P(v)(x,x).
\end{equation}
Here $P(v)(x,x)$ denotes the diagonal of the finite-rank kernel $P(v)(x,y)=\sum_{i=1}^N\psi_i(v)(x)\overline{\psi_i(v)(y)}$.
The finite sum defines $\rho_v=\mathcal F(v)$ almost everywhere, independently of the choice of $\mu$ in the gap and of the orthonormal basis of $\operatorname{Range}(P(v))$.

Our first result establishes a gain of two derivatives for the density without a gap assumption.
In particular, since $Y\hookrightarrow C^0(\mathcal M)$, each such density has a continuous representative.
We also prove that $\mathcal F$ is real analytic on the set of gapped potentials.

\begin{theorem}[Regularity and analyticity of the KS map]\label{thm:regularity}
Let $(X,Y)$ be either pair in \eqref{eq:space-pairs}.
\begin{enumerate}[label=\textnormal{(\roman*)},leftmargin=2.25em]
\item For every $v\in X$, all eigenfunctions of $h_v$ belong to $Y_{\mathbb C}$.
If $\psi_1,\ldots,\psi_N$ are $L^2$-orthonormal eigenfunctions satisfying $h_v\psi_i=\eps_i(v)\psi_i$ for $1\leq i\leq N$, then the KS density $\rho:=\sum_{i=1}^N|\psi_i|^2$ satisfies
$$
\rho\in Y,\quad \min_{\mathcal M}\rho>0,\quad \int_{\mathcal M}\rho=N.
$$
\item The set $\mathcal G_N(X)$ is open in $X$, and the KS map
$$
\mathcal F:\mathcal G_N(X)\to Y
$$
is real analytic.
\end{enumerate}
\end{theorem}

For $d\leq 3$, taking $p=2$ in Theorem~\ref{thm:regularity}\textup{(i)} yields $\rho\in H^2$ for every $v\in L^2$.
In dimension three, the range $\frac{3}{2}<p<3$ also allows Coulomb singularities.
Indeed, for finitely many centers $R_a\in\mathcal M$, charges $Z_a\in\mathbb R$, and smooth cutoffs $\kappa_a$ supported in normal neighborhoods of $R_a$ and equal to one near $R_a$, consider
$$
  v(x)=-\sum_a\frac{Z_a\kappa_a(x)}{d_g(x,R_a)}+u(x),\quad u\in L^p(\mathcal M).
$$
In normal coordinates around $R_a$, local $L^p$ integrability of the singularity follows from $\int_0^\epsilon r^{2-p}\dd r<\infty$ for $p<3$.
Thus $v\in L^p$ and changes in the charges give $L^p$ perturbations, while $p>\frac{3}{2}$ ensures $W^{2,p}\hookrightarrow C^0$.

Section~\ref{sec:preliminaries} gives the proof of Theorem~\ref{thm:regularity}.
The counterexamples in Appendix~\ref{app:endpoints} illustrate the distinct roles of the regularity assumptions $s+2>\frac{d}{2}$ and $p>\frac{d}{2}$ in \eqref{eq:space-pairs}.

We next relate \eqref{eq:density-map} to pure-state $v$-representability.
For a gapped potential $v$, consider the noninteracting $N$-particle Hamiltonian
$$
H_N(v):=\sum_{j=1}^N h_v^{(j)}
\quad\text{on}\quad
\mathcal H_N:=\bigwedge^N L^2(\mathcal M;\mathbb C),
$$
where $h_v^{(j)}$ acts on the $j$-th spatial coordinate.
Applying the form bound \eqref{eq:uniform-form-bound} to each coordinate yields the form domain $H^1(\mathcal M^N)\cap\mathcal H_N$.
Since the eigenvalues of $H_N(v)$ are sums of $N$ one-particle eigenvalues with distinct indices, the positive Fermi gap implies that its ground-state eigenspace is
$$
\bigwedge^N\operatorname{Range}(P(v))
=\operatorname{span}\{\Psi_v\},
\quad
\Psi_v:=\psi_1(v)\wedge\cdots\wedge\psi_N(v).
$$
Consequently, the normalized Slater determinant $\Psi_v$ is the unique ground state up to a phase factor, even in the presence of degeneracies among the occupied eigenvalues.
Its one-particle density is precisely $\rho_v$, which establishes the pure-state $v$-representability of $\mathcal F(v)$.

\subsection{The static response and local inversion}\label{sec:response-and-inversion}

For $v_0\in\mathcal G_N(X)\cap X_\diamond$, we study the local invertibility of $\mathcal F$ near $v_0$ as a map from $X_\diamond$ into $\rho_0+Y_\diamond$, where $\rho_0=\mathcal F(v_0)$.
By Theorem~\ref{thm:regularity}, the static KS response operator $\chi_0:=D\mathcal F(v_0)$ is a bounded linear operator from $X$ to $Y$.
To apply the inverse function theorem, we show that its restriction to $X_\diamond$ is an isomorphism onto $Y_\diamond$.

We denote by $M_f$ the operator of multiplication by $f$ and write $|\xi|_g^2=\sum_{i,j}g^{ij}(x)\xi_i\xi_j$ for the squared norm of $\xi\in T_x^*\mathcal M$.
As in Definition~\ref{def:psido}, we write $\Psi^m(\mathcal M)$ for the class of classical scalar pseudodifferential operators of order $m$ and $\sigma_m$ for the principal symbol map.
We denote the class of smoothing operators by $\Psi^{-\infty}(\mathcal M)$ (Proposition~\ref{prop:psido}\ref{item:psido-smoothing}).

\begin{theorem}[Structure of the static KS response operator]\label{thm:structure}
Let $(X,Y)$ be either pair in \eqref{eq:space-pairs}, and let $v_0\in\mathcal G_N(X)\cap X_\diamond$.
Set $\rho_0=\mathcal F(v_0)$ and $\chi_0=D\mathcal F(v_0)$.
Then the following statements hold.
\begin{enumerate}[label=\textnormal{(\roman*)},leftmargin=2.25em]
\item The operator $\chi_0:X\to Y$ is Fredholm of index zero, with
\begin{equation}\label{eq:response-kernel-range}
  \ker\chi_0=\operatorname{span}\{1\},\quad \operatorname{Range}(\chi_0)=Y_\diamond,\quad
  \chi_0|_{X_\diamond}:X_\diamond\xrightarrow{\sim}Y_\diamond.
\end{equation}
On $X\cap L^2$, $\chi_0$ agrees with a compact self-adjoint operator on $L^2$.
Moreover,
$$
  \int_{\mathcal M}w\,\chi_0w\leq 0,\quad w\in X,
$$
with equality if and only if $w$ is constant.
We denote the inverse of $\chi_0|_{X_\diamond}$ by $\chi_0^{-1}:Y_\diamond\xrightarrow{\sim}X_\diamond$ and use the same notation for its extension by zero on constants,
$$
  \chi_0^{-1}:Y\to X_\diamond,\qquad
  \chi_0^{-1}\eta:=\bigl(\chi_0|_{X_\diamond}\bigr)^{-1}(I-\Pi_{\rm c})\eta.
$$

\item Let $q_0=\sqrt{\rho_0}$ and $G=(I-\Delta_g)^{-1}$. Then
\begin{equation}\label{eq:main-compact-comparison}
  \chi_0=-4M_{q_0}GM_{q_0}+K_0,
\end{equation}
where $-4M_{q_0}GM_{q_0}:X\to Y$ is an isomorphism and $K_0:X\to Y$ is compact.

\item If $v_0\in C^\infty(\mathcal M)$, then $\chi_0\in\Psi^{-2}(\mathcal M)$ and $\chi_0^{-1}\in\Psi^2(\mathcal M)$ are elliptic, with principal symbols given for $(x,\xi)\in T^*\mathcal M\setminus 0$ by
\begin{align}
  \sigma_{-2}(\chi_0)(x,\xi)&=-\frac{4\rho_0(x)}{|\xi|_g^2},\label{eq:main-response-symbol}\\
  \sigma_2(\chi_0^{-1})(x,\xi)&=-\frac{|\xi|_g^2}{4\rho_0(x)}.\label{eq:main-inverse-symbol}
\end{align}
For every $t\in\mathbb R$, the realization $\chi_0:H^t\to H^{t+2}$ satisfies \eqref{eq:response-kernel-range} with $(X,Y)=(H^t,H^{t+2})$.
\end{enumerate}
\end{theorem}

The comparison modulo compact operators in \eqref{eq:main-compact-comparison} also covers $L^p$ directions with $p<2$. The source $w\psi_i$ in the orbital response equation then belongs to $H^{-1}$ but may lie outside $L^2$. In Section~\ref{sec:response}, we therefore construct the reduced resolvents on $H^{-1}$ before deriving the response formula.

The real analyticity of $\mathcal F$ and the isomorphism in \eqref{eq:response-kernel-range} allow us to apply the inverse function theorem on the mean-zero subspaces.
We thus obtain the following local well-posedness result.

\begin{theorem}[Local well-posedness of KS inversion]\label{thm:wellposed}
Let $(X,Y)$ be either pair in \eqref{eq:space-pairs}, and let $v_0\in\mathcal G_N(X)\cap X_\diamond$.
Set $\rho_0=\mathcal F(v_0)$.
There exist constants $R_*>0$ and $0<c\leq C<\infty$ such that, for every $0<R\leq R_*$, with
$$
  U:=B_{X_\diamond}(v_0,R),\quad W:=\mathcal F(U),
$$
the following statements hold.
\begin{enumerate}[label=\textnormal{(\roman*)},leftmargin=2.25em]
\item $U\subset\mathcal G_N(X)$, and $W$ is an open subset of $\rho_0+Y_\diamond$ consisting of strictly positive densities.
Moreover, the KS map
$$
  \mathcal F:U\to W
$$
is a real-analytic diffeomorphism.

\item For all $v_1,v_2\in U$,
\begin{equation}\label{eq:local-stability}
  c\|v_1-v_2\|_X\leq\|\mathcal F(v_1)-\mathcal F(v_2)\|_Y\leq C\|v_1-v_2\|_X.
\end{equation}

\item\label{lem:inverse-ball} The set $W$ contains the ball
$$
  \rho_0+B_{Y_\diamond}(0,cR).
$$
\end{enumerate}
\end{theorem}

One may take
$$
  c=\frac{1}{2\|\chi_0^{-1}\|},\quad C=\|\chi_0\|+\frac{1}{2\|\chi_0^{-1}\|},
$$
where the operator norms are taken on the mean-zero subspaces.
Section~\ref{sec:inversion} gives an admissible choice of $R_*$ and, in \eqref{eq:representability-radius}, the corresponding radius of a ball of $v$-representable densities centered at $\rho_0$.
For $d\leq 3$ and $p=2$, \eqref{eq:local-stability} gives two-sided estimates in the $L^2$ norm of the potential and the $H^2$ norm of the density.
The local restriction concerns existence and stability.
Proposition~\ref{prop:global-uniqueness} shows that two gapped potentials in $X$ representing the same density differ by a constant.
Corollary~\ref{cor:sharp-shift} shows that any compact weakening of the density norm destroys continuity of the inverse.

\subsection{Approximation by KS densities from smooth gapped potentials}\label{sec:main-approximation}

Theorem~\ref{thm:wellposed} establishes local $v$-representability near the density of each gapped reference potential.
Our final theorem, proved in Section~\ref{sec:approximation}, characterizes the $L^q$-closure of the densities generated by smooth gapped potentials.
For $1\leq q<\infty$, define
\begin{align}
  \mathcal D_N^{\mathrm{\infty,gap}} &=\lrbrace{\rho_v=\calF (v):v\in C^\infty(\mathcal M;\mathbb R),~~ \displaystyle\int_{\mathcal M}v=0,~~ \eps_N(v)<\eps_{N+1}(v)},\notag\\
  \mathcal P_N^q &=\lrbrace{\rho\in L^q(\mathcal M;\mathbb R):\rho\ge0\ \text{a.e.},~~ \displaystyle\int_{\mathcal M}\rho=N}.\label{eq:target-densities}
\end{align}

\begin{theorem}[Strong closure of gapped ground-state densities]\label{thm:approx}
For every $N\geq 1$ and $1\leq q<\infty$,
\begin{equation}\label{eq:global-closure}
  \overline{\mathcal D_N^{\mathrm{\infty,gap}}}^{\,L^q(\mathcal M)}
  =\mathcal P_N^q.
\end{equation}
For each smooth gapped potential $v$, the normalized ground state of $H_N(v)$ is unique up to a phase factor.
\end{theorem}

\begin{remark}[Approximation of $N$-representable densities]\label{rem:closure-topology}
The density of any normalized $N$-fermion pure state or ensemble with finite kinetic energy belongs to $\mathcal D_N(\mathcal M)$ by the Hoffmann--Ostenhof inequality (see~\cite{HoffmannOstenhof1977} for the Euclidean case).
For every $\rho\in\mathcal D_N(\mathcal M)$, the Sobolev embedding theorem applied to $\sqrt\rho\in H^1(\mathcal M)$ gives
$$
\rho\in L^q(\mathcal M)
\quad\text{for}\quad
\begin{cases}
  1\leq q<\infty, & d\leq 2,\\[2pt]
  1\leq q\leq \frac{d}{d-2}, & d\geq 3.
\end{cases}
$$
By Theorem~\ref{thm:approx}, $\rho$ is an $L^q$-limit of densities in $\mathcal D_N^{\mathrm{\infty,gap}}$ for every $q$ in this range and for larger finite $q$ whenever $\rho\in L^q(\mathcal M)$.
In particular, the theorem applies to ground-state densities of interacting $N$-fermion systems with finite kinetic energy, irrespective of their noninteracting $v$-representability.
\end{remark}

Combining the approximation result in Theorem~\ref{thm:approx} with the local well-posedness established in Theorem~\ref{thm:wellposed}, we further show that the approximating densities can be chosen to remain $v$-representable under sufficiently small particle-number-preserving perturbations in $Y$.

\begin{corollary}[Approximation and local $v$-representability]\label{prop:reference-criterion}
Let $(X,Y)$ be either of the pairs in \eqref{eq:space-pairs}, and let $1\leq q<\infty$.
For any $\rho\in\mathcal P_N^q$ and $\epsilon>0$, there exists a reference density $\rho_*\in\mathcal D_N^{\infty,\mathrm{gap}}$ such that
$$
  \|\rho_*-\rho\|_q<\epsilon.
$$
Moreover, there exists $r>0$ such that for every $\eta\in Y_\diamond$ with $\|\eta\|_Y<r$, there exists a potential $v_\eta\in\mathcal G_N(X)\cap X_\diamond$ satisfying
$$
  \mathcal F(v_\eta)=\rho_*+\eta,
  \quad
  \|\mathcal F(v_\eta)-\rho\|_q<\epsilon.
$$
\end{corollary}

\begin{proof}
By Theorem~\ref{thm:approx}, there exists a smooth potential $v_*\in\mathcal G_N(X)\cap X_\diamond$ such that
$$
  \rho_*:=\mathcal F(v_*)\in\mathcal D_N^{\infty,\mathrm{gap}},
  \quad
  \|\rho_*-\rho\|_q<\frac{\epsilon}{2}.
$$
Applying Theorem~\ref{thm:wellposed}\hyperref[lem:inverse-ball]{\textup{(iii)}} at $v_*$, we obtain $r_*>0$ such that for every $\eta\in Y_\diamond$ with $\|\eta\|_Y<r_*$, the equation
$$
  \mathcal F(v)=\rho_*+\eta
$$
admits a solution $v_\eta\in\mathcal G_N(X)\cap X_\diamond$.

On the other hand, the continuous embeddings $Y\hookrightarrow C^0(\mathcal M)\hookrightarrow L^q(\mathcal M)$ yield a constant $C_q>0$ such that
$$
  \|\eta\|_q\leq C_q\|\eta\|_Y,
  \quad \forall\,\eta\in Y.
$$
Setting
$$
  r:=\min\left\{r_*,\frac{\epsilon}{2C_q}\right\},
$$
we obtain, for every $\eta\in Y_\diamond$ with $\|\eta\|_Y<r$,
$$
  \|\rho_*+\eta-\rho\|_q
  \leq \|\rho_*-\rho\|_q+\|\eta\|_q
  <\frac{\epsilon}{2}+C_qr
  \leq\epsilon.
$$
This completes the proof.
\end{proof}


\section{Regularity of KS densities and analyticity of the KS map}\label{sec:preliminaries}

In this section, we prove Theorem~\ref{thm:regularity} for both pairs $(X,Y)$ in \eqref{eq:space-pairs}.
We first establish a gain of two derivatives for weak solutions of $(h_v-z)u=f$ with $v\in X$ and $f\in X_{\mathbb C}$.
The proof uses a bootstrap argument that improves Sobolev regularity for $X=H^s$ and integrability for $X=L^p$.
We then use the Harnack inequality to prove that the lowest eigenvalue is simple and admits a strictly positive eigenfunction.
These results give $\rho\in Y$ and $\min_{\mathcal M}\rho>0$ without a gap assumption.

Near a gapped potential $v_0$, we use a fixed contour to express the occupied spectral projection in terms of the resolvent.
The Neumann series for the resolvent converges uniformly along this contour in $\mathcal L(X_{\mathbb C},Y_{\mathbb C})$.
This allows us to construct an $L^2$-orthonormal basis of the occupied space whose elements depend real analytically on $v$ in the $Y$-norm.
The real analyticity of $\mathcal F$ follows from the algebra property of $Y$.

\subsection{Sobolev estimates and form bounds}

Although $v$ and $\rho$ are real-valued, the resolvent $(z-h_v)^{-1}$ in the contour integral for $P(v)$ can map real data to complex-valued functions when $z$ is nonreal.
We therefore use $X_{\mathbb C}$ and $Y_{\mathbb C}$ in the resolvent estimates.

We use the duality pairing between $H^1$ and $H^{-1}$ that extends the $L^2$ inner product.
For $f\in H^{-1}$, we set
$$
  \langle\varphi,f\rangle_{H^1,H^{-1}}
  :=\langle f,\overline\varphi\rangle_{\mathrm{dist}},
  \quad \varphi\in C^\infty(\mathcal M),
$$
where the right-hand side denotes the distributional pairing introduced in Section~\ref{sec:functional-setting}.
This pairing extends by continuity to $H^1\times H^{-1}$ and is conjugate linear in the first argument and linear in the second.
In particular, for $f\in L^2$,
$$
  \langle\varphi,f\rangle_{H^1,H^{-1}}
  =\langle\varphi,f\rangle_{L^2}
  =\int_{\mathcal M}\overline\varphi f,\quad \varphi\in H^1.
$$

We write $A:=I-\Delta_g:Y\xrightarrow{\sim}X$ and $G:=A^{-1}:X\xrightarrow{\sim}Y$.

\begin{lemma}[Sobolev and elliptic estimates]\label{lem:sobolev-elliptic-estimates}
The following statements hold for either pair in \eqref{eq:space-pairs} and its complexification.
\begin{enumerate}[label=\textnormal{(\roman*)},leftmargin=2.25em]
\item We have $Y\Subset X$ and
\begin{equation}\label{eq:potential-multiplication}
\|wu\|_X\leq C\|w\|_X\|u\|_Y,\quad
\|u_1u_2\|_Y\leq C\|u_1\|_Y\|u_2\|_Y,\quad
Y\hookrightarrow H^1\cap C^0.
\end{equation}
If $u\in Y$ is real and $\min_{\mathcal M}u>0$, then $\sqrt u,\frac{1}{u}\in Y$.
For $0\leq\gamma\leq\min\{\alpha,\beta\}$, we have
\begin{equation}\label{eq:app-shift-product}
  \|ab\|_{H^\gamma}\leq C\|a\|_{H^\alpha}\|b\|_{H^\beta}
  \quad\text{if }\alpha+\beta-\gamma>\frac{d}{2}.
\end{equation}
\item There is a finite $\ell>\max\{1,\frac{d}{2}\}$ with $X\hookrightarrow L^\ell\hookrightarrow H^{-1}$.
For each $v\in X$,
\begin{equation}\label{eq:compact-potential-multiplier}
  M_v:Y\longrightarrow X\quad\text{and}\quad M_v:H^1\longrightarrow H^{-1}
  \quad\text{are compact}.
\end{equation}
For $\|v\|_\ell\leq B$ and every $\epsilon>0$,
\begin{equation}\label{eq:uniform-form-bound}
  \int_{\mathcal M}|v||u|^2\leq
  \epsilon\|\nabla_g u\|_2^2+C_{\epsilon,B}\|u\|_2^2,\quad u\in H^1.
\end{equation}
\item For $t\in\mathbb R$ and $1<b<\infty$, the operator $G$ is an isomorphism from $H^t$ onto $H^{t+2}$ and from $L^b$ onto $W^{2,b}$, with
\begin{equation}\label{eq:free-estimates}
  \|Gf\|_{H^{t+2}}=\|f\|_{H^t},\quad
  \|Gf\|_{W^{2,b}}\leq C_b\|f\|_b.
\end{equation}
In both cases, $Gf$ is the unique distributional solution of $Au=f$.
Moreover, we have the following Sobolev embeddings
$$
  W^{2,b}\hookrightarrow
  \begin{cases}
    L^{\frac{db}{d-2b}}, & 2b<d,\\
    L^r\quad (1\leq r<\infty), & 2b=d,\\
    C^0, & 2b>d.
  \end{cases}
$$
\end{enumerate}
\end{lemma}

\begin{proof}
The embeddings in \textup{(i)} and \textup{(iii)} follow from the Sobolev and Rellich embedding theorems in a finite atlas~\cite[Chapter~2]{Hebey1999}, together with the local characterization of $H^t$~\cite[Chapter~4, Section~3]{Taylor2011}.

\textup{(i)} \emph{Multiplication estimates.}
A partition of unity reduces \eqref{eq:app-shift-product} to
\cite[Theorem~5.1]{BehzadanHolst2021} with all three integrability exponents equal to $2$.
For $X=H^s$ use $(\alpha,\beta,\gamma)=(s,s+2,s)$ and $(s+2,s+2,s+2)$.
For $X=L^p$, the product rule and
$$
 W^{2,p}\hookrightarrow C^0\cap W^{1,2p},\quad
 \big\|\,|\nabla_g u_1|_g|\nabla_g u_2|_g\,\big\|_p
 \leq\|\nabla_g u_1\|_{2p}\|\nabla_g u_2\|_{2p}
$$
give \eqref{eq:potential-multiplication}. Smooth composition on a neighborhood of the range follows from the Sobolev composition theorem for $H^{s+2}$ \cite{Taylor1991} and the second-order chain rule for $W^{2,p}$.

\textup{(ii)} \emph{Compactness and the form bound.}
We introduce the intermediate space
$$
 Z=\begin{cases}
 H^a,\quad \max\{s,\frac{d}{2}\}<a<s+2,& X=H^s,\\
 C^0(\mathcal M),&X=L^p.
 \end{cases}
 \quad
 \begin{gathered}
 Y\Subset Z\hookrightarrow X\cap L^2,\\
 \|vu\|_X\leq C\|v\|_X\|u\|_Z .
 \end{gathered}
$$
The multiplication estimate follows from \eqref{eq:app-shift-product} or H\"older's inequality.
This proves compactness of $M_v:Y\to X$.
Take $\ell=p$ for $X=L^p$. For $X=H^s$, choose a finite $\ell\geq2$ with
$\max\{0,\frac{1}{2}-\frac{s}{d}\}<\frac{1}{\ell}<\min\{1,\frac{2}{d}\}$,
which is possible since $s>0$ and $s+2>\frac{d}{2}$.
In either case, this choice gives $X\hookrightarrow L^\ell$.
With $q=\frac{2\ell}{\ell-1}$ and $\frac{1}{q'}=1-\frac{1}{q}$,
$$
 H^1\Subset L^q\xrightarrow{\,M_v\,}L^{q'}\hookrightarrow H^{-1},
 \quad \frac{1}{q'}=\frac{1}{\ell}+\frac{1}{q}.
$$
Also $L^\ell\hookrightarrow H^{-1}$ by duality since $H^1\hookrightarrow L^{\frac{q}{2}}$.
For $\theta=\frac{d}{2\ell}<1$, use $H^\theta\hookrightarrow L^q$ and H\"older's inequality on the spectral coefficients to obtain
$$
  \int_{\mathcal M}|v||u|^2
  \leq B\|u\|_q^2\leq CB\|u\|_{H^\theta}^2
  \leq CB\|u\|_{H^1}^{2\theta}\|u\|_2^{2(1-\theta)}.
$$
Young's inequality yields \eqref{eq:uniform-form-bound}.

\textup{(iii)} \emph{Elliptic estimates.}
We first establish the mapping properties of $G$ on the Sobolev scale.
For $f\in H^t$, the spectral representation in Section~\ref{sec:functional-setting} gives
$$
 \widehat{Gf}_k=\frac{\widehat f_k}{1+\nu_k},\quad
 \|Gf\|_{H^{t+2}}^2
 =\sum_{k=0}^\infty (1+\nu_k)^t|\widehat f_k|^2
 =\|f\|_{H^t}^2 .
$$
In particular, for every $\varphi\in C^\infty(\mathcal M)$, we have $G\varphi\in C^\infty(\mathcal M)$ and $AG\varphi=\varphi$.
This proves uniqueness in distributions, since $Au=0$ implies that for every $\varphi\in C^\infty(\mathcal M)$,
$$
 \langle u,\varphi\rangle_{\mathrm{dist}}
 =\langle u,AG\varphi\rangle_{\mathrm{dist}}
 =\langle Au,G\varphi\rangle_{\mathrm{dist}}=0.
$$

We next establish the $L^b$ estimate in \eqref{eq:free-estimates}.
Fix $1<b<\infty$.
For $d\geq2$, applying the interior elliptic estimate~\cite[Theorem~9.11]{GilbargTrudinger2001} on a finite cover by coordinate balls gives
$$
 \|u\|_{W^{2,b}}\leq C_b\bigl(\|Au\|_b+\|u\|_b\bigr),
 \quad u\in C^\infty(\mathcal M).
$$
For $d=1$, let $x$ denote arclength modulo $L=|\mathcal M|$.
Since $\int_0^L u'(x)\dd x=0$ and $u''=u-Au$, the Poincar\'e inequality gives
$$
 \|u'\|_b\leq C_{b,L}\|u''\|_b
 \leq C_{b,L}\bigl(\|u\|_b+\|Au\|_b\bigr),
$$
which yields the same estimate.

We now show that in every dimension
$$
 \|u\|_{W^{2,b}}\leq C_b\|Au\|_b,\quad u\in C^\infty(\mathcal M).
$$
Otherwise, by normalization, there would exist $u_j\in C^\infty(\mathcal M)$ such that
$$
 \|u_j\|_{W^{2,b}}=1,\quad \|Au_j\|_b\leq\frac{1}{j}.
$$
Since $W^{2,b}\Subset L^b$, we may assume that $u_j\to u$ in $L^b$.
For every $\varphi\in C^\infty(\mathcal M)$,
$$
 \langle Au,\varphi\rangle_{\mathrm{dist}}
 =\lim_{j\to\infty}\langle u_j,A\varphi\rangle_{\mathrm{dist}}
 =\lim_{j\to\infty}\langle Au_j,\varphi\rangle_{\mathrm{dist}}=0.
$$
Distributional uniqueness gives $u=0$, and the initial estimate yields the contradiction
$$
 1=\|u_j\|_{W^{2,b}}\leq C_b\bigl(\|Au_j\|_b+\|u_j\|_b\bigr)\longrightarrow0.
$$

Finally, for $f\in L^b$, choose $f_j\in C^\infty(\mathcal M)$ with $f_j\to f$ in $L^b$ and set $u_j=Gf_j$.
The improved estimate gives
$$
 \|u_j-u_k\|_{W^{2,b}}
 \leq C_b\|A(u_j-u_k)\|_b
 =C_b\|f_j-f_k\|_b\longrightarrow0.
$$
Thus $u_j\to u$ in $W^{2,b}$ for some $u$, and continuity of $A:W^{2,b}\to L^b$ gives
$$
 Au=\lim_{j\to\infty}Au_j=f,\quad
 \|u\|_{W^{2,b}}\leq C_b\|f\|_b.
$$
By uniqueness, $u=Gf$, which proves the second estimate in \eqref{eq:free-estimates}.
Conversely, for every $w\in W^{2,b}$, we have $Aw\in L^b$ and hence $G(Aw)=w$ by the same uniqueness argument.
\end{proof}

\begin{lemma}\label{lem:operator-domain}
For real $v\in X$, the form $\mathfrak h_v$ is closed on $H^1$ and bounded below uniformly for $v$ in bounded subsets of $X$.
The associated self-adjoint operator $h_v$ has compact resolvent, and $D(h_v)=H^2$ when $X=H^s$.
For $z\notin\sigma(h_v)$ the weak realization $z-h_v:H^1\to H^{-1}$ is an isomorphism.
Its inverse agrees on $L^2$ with the spectral resolvent.
\end{lemma}
\begin{proof}
For $\|v\|_\ell\leq B$, \eqref{eq:uniform-form-bound} with $\epsilon=\frac{1}{4}$ gives, for $b=1+C_{\frac{1}{4},B}$,
$$
 \frac{1}{4}\|u\|_{H^1}^2\leq
 \mathfrak h_v(u,u)+b\|u\|_2^2\leq C_B\|u\|_{H^1}^2.
$$
The form representation theorem \cite[Theorem~VI.2.1]{Kato1995} gives $h_v$.
The resolvent $(h_v+b)^{-1}$ is compact on $L^2$ since it maps $L^2$ boundedly into $H^1\Subset L^2$.

Write $T_1(z):H^1\to H^{-1}$ for the weak realization of $h_v-z$, defined by
$$
 \langle\varphi,T_1(z)u\rangle_{H^1,H^{-1}}=\mathfrak h_v(\varphi,u)-z\langle\varphi,u\rangle_{L^2}.
$$
By \eqref{eq:compact-potential-multiplier} and $H^1\Subset L^2\hookrightarrow H^{-1}$,
$$
 T_1(z)=\frac{1}{2} A+M_v-\left(z+\frac{1}{2}\right)I
 \quad\text{is Fredholm of index zero}
$$
as a compact perturbation of an isomorphism \cite[Theorem~IV.5.26]{Kato1995}.
If $T_1(z)u=0$, then $h_vu=zu\in L^2$ in the form sense, so $u\in D(h_v)$.
Thus $T_1(z)$ is injective and hence bijective off the spectrum. Uniqueness identifies $-T_1(z)^{-1}$ on $L^2$ with $(z-h_v)^{-1}$.

For $v\in H^s$, choose $\max\{0,\frac{d}{2}-s\}<a<2$. By \eqref{eq:app-shift-product},
$$
  H^2\Subset H^a\xrightarrow{\,M_v\,} L^2 .
$$
Thus $h_v+b:H^2\to L^2$ has index zero and is injective by the form bound.
It is therefore onto. By uniqueness of weak solutions, $D(h_v)=(h_v+b)^{-1}L^2=H^2$.
\end{proof}

\subsection{Regularity of weak solutions}\label{app:regularity}

\begin{lemma}\label{lem:weak-regularity}
Let $v\in X$ be real, $f\in X_{\mathbb C}$ and $z\in\mathbb C$. If $u\in H^1$ solves $(h_v-z)u=f$ weakly, then $u\in Y_{\mathbb C}$ and
\begin{equation}\label{eq:weak-regularity-bound}
  \|u\|_Y\le C_B(\|f\|_X+\|u\|_{H^1}) \quad\text{whenever}\quad \|v\|_X+|z|\le B.
\end{equation}
In particular, every eigenfunction belongs to $Y_{\mathbb C}$. For $z\notin\sigma(h_v)$ the weak inverse of $z-h_v$ restricts to a bounded isomorphism $X_{\mathbb C}\to Y_{\mathbb C}$.
\end{lemma}
\begin{proof}
We use a bootstrap argument based on the elliptic estimates in Lemma~\ref{lem:sobolev-elliptic-estimates}\textup{(iii)}.
In the sense of distributions, the weak equation takes the form
\begin{equation}\label{eq:app-free-equation}
  Au=2f+(1+2z)u-2vu .
\end{equation}
At each step, we estimate the product $vu$ using the current bound on $u$ and then apply \eqref{eq:free-estimates} to improve that bound.

\emph{Case 1. $X=H^s$.} Since $h_vu=zu+f\in L^2$, Lemma~\ref{lem:operator-domain} gives $u\in H^2$. To obtain a uniform starting estimate, choose
$$ \max\left\{0,\frac{d}{2}-s\right\}<a<2. $$
By \eqref{eq:app-shift-product} and interpolation inequality,
$$ \|vu\|_2\le C B\|u\|_{H^a} \le CB\|u\|_{H^2}^{\frac{a}{2}}\|u\|_2^{1-\frac{a}{2}} \le\frac{1}{4}\|u\|_{H^2}+C_B\|u\|_2. $$
Hence \eqref{eq:app-free-equation} gives $\|u\|_{H^2}\le C_B(\|f\|_2+\|u\|_2)$. Fix $0<\eta<\min\{2,s+2-\frac{d}{2}\}$ and let
$$ t_0=2,\quad t_{j+1}=\min\{s+2,t_j+\eta\},\quad b_j=t_{j+1}-2 . $$
If $t_j<s+2$, then
$$ 0\le b_j\le\min\{s,t_j\},\quad s+t_j-b_j=s+2-(t_{j+1}-t_j)>\frac{d}{2}. $$
Thus for $u\in H^{t_j}$, \eqref{eq:app-shift-product} yields
$$
\begin{aligned}
  \|u\|_{H^{t_{j+1}}} &=\|Au\|_{H^{b_j}}\\
  &\le 2\|f\|_{H^s}+(1+2|z|)\|u\|_{H^{t_j}} +C\|v\|_{H^s}\|u\|_{H^{t_j}}\\
  &\le C_B(\|f\|_{H^s}+\|u\|_{H^{t_j}}).
\end{aligned}
$$
Taking $j$ successively from $0$ to $\left\lceil\frac{s}{\eta}\right\rceil-1$ proves \eqref{eq:weak-regularity-bound} for every admissible real $s$.

\emph{Case 2. $X=L^p$.} For $d=1$, $H^1\hookrightarrow L^\infty$ directly. Suppose $d\ge2$ and start with $r_0=\frac{2d}{d-2}$ if $d>2$, and any sufficiently large finite $r_0$ if $d=2$. Then $H^1\hookrightarrow L^{r_0}$ and $\frac{1}{p}+\frac{1}{r_0}<1$. While $r_0\le r_j<\infty$, put
$$ \frac{1}{b_j}=\frac{1}{p}+\frac{1}{r_j},\quad \delta=\frac{2}{d}-\frac{1}{p}>0 . $$
We have $1<b_j<\min\{p,r_j\}$. By H\"older's inequality, finite volume and \eqref{eq:app-free-equation},
$$ \|u\|_{W^{2,b_j}} \le C\big(\|f\|_p+(1+2|z|)\|u\|_{r_j} +\|v\|_p\|u\|_{r_j}\big) \le C_B(\|f\|_p+\|u\|_{r_j}). $$
Sobolev embedding gives $W^{2,b_j}\hookrightarrow L^{r_{j+1}}$ with
$$
\frac{1}{r_{j+1}}=
\begin{cases}
  \frac{1}{r_j}-\delta,&2b_j<d,\\[4pt]
  \frac{\delta}{2},&2b_j=d,\\[2pt]
  0,&2b_j>d .
\end{cases}
$$
At equality any finite exponent is allowed, and the indicated choice gives $2b_{j+1}>d$. Each subcritical step decreases $\frac{1}{r_j}$ by $\delta$. After finitely many steps we therefore obtain $\|u\|_\infty\le C_B(\|f\|_p+\|u\|_{H^1})$. In all dimensions,
$$ \|u\|_{W^{2,p}}\le C_p\big(2\|f\|_p+|1+2z|\|u\|_p+2\|v\|_p\|u\|_\infty\big) \le C_B(\|f\|_p+\|u\|_{H^1}). $$

Taking $f=0$ gives the eigenfunction assertion. Off the spectrum, Lemma~\ref{lem:operator-domain} yields $\|u\|_{H^1}\le C_{v,z}\|f\|_{H^{-1}}\le C'_{v,z}\|f\|_X$. Together with \eqref{eq:weak-regularity-bound} and boundedness of $z-h_v:Y_{\mathbb C}\to X_{\mathbb C}$, this proves the last claim.
\end{proof}

For $p<2$ the space $W^{2,p}$ can differ from the Hilbert-space operator domain. Indeed, for $v\in L^p\setminus L^2$, $1\in W^{2,p}$ while $h_v1=v\notin L^2$. The weak formulation permits the source $w\psi_i$ in the response equation even when $w\psi_i\notin L^2$.

\subsection{Positivity of the density and analytic dependence on the potential}

\begin{lemma}\label{lem:positive-ground}
For every real $v\in X$, the lowest eigenvalue $\eps_1(v)$ of $h_v$ is simple and admits an $L^2$-normalized eigenfunction $\psi_1\in Y$ satisfying $\min_{\mathcal M}\psi_1>0$.
\end{lemma}
\begin{proof}
Write $\eps_1=\eps_1(v)$ and let $V$ be the real eigenspace associated with $\eps_1$.
Since $h_v$ commutes with complex conjugation, $\ker(h_v-\eps_1)=V\oplus\mathrm i V$.
For any $0\ne u\in V$, set $w=|u|$.
By the Sobolev chain rule, $w\in H^1$ and $|\nabla_g w|_g\leq|\nabla_g u|_g$ almost everywhere.
The variational principle gives
$$
 \eps_1\|u\|_2^2\leq\mathfrak h_v(w,w)\leq
 \mathfrak h_v(u,u)=\eps_1\|u\|_2^2.
$$
Thus $w$ also minimizes the Rayleigh quotient, so $w\in V$ and $w\in Y\hookrightarrow C^0$ by Lemma~\ref{lem:weak-regularity}.
In a coordinate chart it satisfies
$$
 -\partial_j\bigl(\sqrt{|g|}\,g^{jk}\partial_k w\bigr)
 +2\sqrt{|g|}(v-\eps_1)w=0 .
$$

For $d\geq2$, the equation for $w$ is uniformly elliptic on every relatively compact coordinate ball, and its zeroth-order coefficient belongs locally to $L^\ell$ with $\ell>\frac{d}{2}$.
Thus, for any coordinate ball $B_{5\tau}$ compactly contained in a chart, the local Harnack inequality~\cite[Corollary~5.2]{Trudinger1973} yields
$$
 \sup_{B_\tau}w\leq C\inf_{B_\tau}w.
$$

For $d=1$, take a local arclength coordinate $x\in I$ and set $W(x,y)=w(x)$ on $I\times(-1,1)$.
Testing the one-dimensional equation with $x\mapsto\int_{-1}^{1}\varphi(x,y)\dd y$ for $\varphi\in C_c^\infty(I\times(-1,1))$ gives, by Fubini's theorem,
$$
 -\Delta W+2(v(x)-\eps_1)W=0
 \quad\text{weakly on } I\times(-1,1).
$$
The two-dimensional Harnack inequality applies since $\ell>1$.

In either case, the zero set of $w$ is open by the Harnack inequality and closed by continuity.
Since $\mathcal M$ is connected and $u\ne0$, this set is empty.
By compactness, $\psi_1:=\frac{w}{\|w\|_2}$ satisfies $\min_{\mathcal M}\psi_1>0$.
As the argument applies to every nonzero $u\in V$, for any fixed $x_0\in\mathcal M$ the evaluation map
$$
 V\longrightarrow\mathbb R,\quad u\longmapsto u(x_0)
$$
is injective. Hence $\dim_{\mathbb C}\ker(h_v-\eps_1)=\dim_{\mathbb R}V=1$.
\end{proof}

Fix $v_0\in\mathcal G_N(X)$, write $P_0=P(v_0)$, and let
$\eps_N(v_0)<\mu<\eps_{N+1}(v_0)$.
Put
$$
 \delta=\frac{1}{2}\min\{\mu-\eps_N(v_0),\,\eps_{N+1}(v_0)-\mu\},
 \quad J=[\mu-\delta,\mu+\delta].
$$

\begin{lemma}\label{lem:gap-persistence}
There exist an open neighborhood $O$ of $v_0$ in $X$ and a positively oriented rectangular contour $\Gamma$ such that the following statements hold.
\begin{enumerate}[label=\textnormal{(\roman*)},leftmargin=2.25em]
\item For every $v\in O$, the interval $J$ lies in the Fermi gap of $h_v$, i.e.,
$$
 J\subset\bigl(\eps_N(v),\eps_{N+1}(v)\bigr).
$$

\item For every $v\in O$, the contour $\Gamma$ lies in the resolvent set of $h_v$ and encloses precisely its first $N$ eigenvalues, counted with multiplicity.
Moreover, the occupied spectral projection satisfies
$$
 P(v)=\frac{1}{2\pi\mathrm i}\int_\Gamma(z-h_v)^{-1}\dd z,
 \quad \|P(v)-P_0\|_{L^2\to L^2}<1.
$$

\item For each $(E,F)\in\{(H^{-1},H^1),(X_{\mathbb C},Y_{\mathbb C})\}$, the resolvent map
$$
 \mathcal R:O\longrightarrow C(\Gamma;\mathcal L(E,F)),
 \quad \mathcal R(v)(z):=(z-h_v)^{-1},
$$
is real analytic.
\end{enumerate}
\end{lemma}

\begin{proof}
\emph{Choice of contour.}
Fix $r_*>0$.
By Lemma~\ref{lem:operator-domain}, there exists $b_*\in\mathbb R$ such that $\inf\sigma(h_v)\geq b_*$ whenever $\|v-v_0\|_X\leq r_*$.
Set $\lambda_*:=b_*-\delta$ and let $\Gamma$ be the boundary of the rectangle $[\lambda_*,\mu]+\mathrm i[-\delta,\delta]$, oriented counterclockwise as shown in Figure~\ref{fig:fermi-contour}.
By the choice of $\delta$ and $\lambda_*$,
$$
 \operatorname{dist}(\Gamma\cup J,\sigma(h_{v_0}))\geq\delta,\quad
 \operatorname{length}(\Gamma)=2(\mu-\lambda_*)+4\delta.
$$

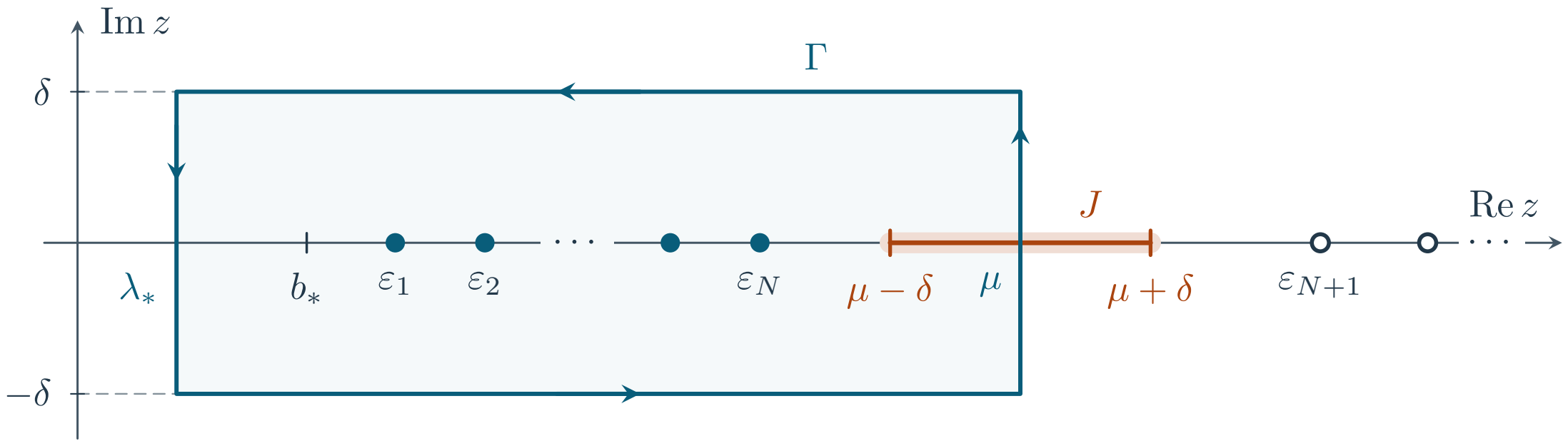
\begin{figure}[!ht]
\centering
\begin{tikzpicture}[x=0.965cm,y=1.12cm,font=\small,
    line cap=round,line join=round,>=stealth]
  \definecolor{ksink}{HTML}{223849}
  \definecolor{ksblue}{HTML}{095D7A}
  \definecolor{kswarm}{HTML}{AA440F}
  \color{ksink}
  \tikzset{
    contour/.style={draw=ksblue,line width=1.12pt},
    axis/.style={draw=ksink!85,line width=.56pt,->},
    guide/.style={draw=ksink!55,line width=.45pt,densely dashed},
    occupied/.style={fill=ksblue,draw=ksblue,line width=.6pt},
    empty/.style={fill=white,draw=ksink,line width=1.05pt}
  }
  \def\leftedge{.95}
  \def\rightedge{9.05}
  \def\heightgap{1.25}
  \fill[ksblue!4] (\leftedge,-\heightgap) rectangle (\rightedge,\heightgap);
  \draw[guide] (0,\heightgap)--(\leftedge,\heightgap)
                (0,-\heightgap)--(\leftedge,-\heightgap);
  \draw[axis] (-.32,0)--(14.25,0) node[above left=2pt,yshift=1pt] {$\operatorname{Re}z$};
  \draw[axis] (0,-1.62)--(0,1.84) node[right=2pt] {$\operatorname{Im}z$};
  \foreach \y/\txt in {1.25/\delta,-1.25/{-\delta}}{
    \draw (-.065,\y)--(.065,\y);
    \node[left=3pt] at (0,\y) {$\txt$};
  }
  \draw[kswarm!18,line width=5.5pt] (7.80,0)--(10.30,0);
  \draw[kswarm,line width=1.25pt] (7.80,0)--(10.30,0);
  \foreach \x in {7.80,10.30}
    \draw[kswarm,line width=1pt] (\x,-.102)--(\x,.102);
  \node[kswarm,below=4.5pt] at (7.80,0) {$\mu-\delta$};
  \node[kswarm,below=4.5pt] at (10.30,0) {$\mu+\delta$};
  \node[kswarm,above=3pt] at (9.72,0) {$J$};
  \draw[contour] (\leftedge,-\heightgap) rectangle (\rightedge,\heightgap);
  \draw[contour,->] (5.4,\heightgap)--(4.6,\heightgap);
  \draw[contour,->] (4.6,-\heightgap)--(5.4,-\heightgap);
  \draw[contour,->] (\leftedge,.97)--(\leftedge,.51);
  \draw[contour,->] (\rightedge,.51)--(\rightedge,.97);
  \node[ksblue,above=2pt] at (7.09,\heightgap) {$\Gamma$};
  \node[ksblue,below left=1pt,yshift=-3pt] at (\leftedge,0) {$\lambda_*$};
  \node[ksblue,below left=1pt,yshift=-3pt] at (\rightedge,0) {$\mu$};
  \draw[ksink,line width=.65pt] (2.2,-.08)--(2.2,.08);
  \node[below=4pt] at (2.2,0) {$b_*$};
  \foreach \x in {3.05,3.91,5.69,6.55}
    \path[occupied] (\x,0) circle[radius=2.25pt];
  \node[fill=ksblue!4,inner xsep=3pt] at (4.8,0) {$\cdots$};
  \node[below=4pt] at (3.05,0) {$\varepsilon_1$};
  \node[below=4pt] at (3.91,0) {$\varepsilon_2$};
  \node[below=4pt] at (6.55,0) {$\varepsilon_N$};
  \foreach \x in {11.93,12.96}
    \path[empty] (\x,0) circle[radius=2.25pt];
  \node[below=4pt] at (11.93,0) {$\varepsilon_{N+1}$};
  \node[fill=white,inner xsep=2pt] at (13.58,0) {$\cdots$};
\end{tikzpicture}
\caption{An illustration of the contour $\Gamma$ and the interval $J$. Filled and open circles indicate selected occupied and unoccupied eigenvalues of $h_{v_0}$, respectively.}\label{fig:fermi-contour}
\end{figure}

\emph{Uniform resolvent expansion.}
Write $w=v-v_0$ and set $\mathcal R_0(z):=(z-h_{v_0})^{-1}$ for $z\in\Gamma\cup J$.
For $(E,F)=(H^{-1},H^1)$ and $(X_{\mathbb C},Y_{\mathbb C})$, Lemmas~\ref{lem:operator-domain} and~\ref{lem:weak-regularity} and continuity of inversion give $\mathcal R_0\in C(\Gamma\cup J;\mathcal L(E,F))$.
By Lemma~\ref{lem:sobolev-elliptic-estimates} and compactness of $\Gamma\cup J$, we may choose a common constant $C_0>0$ for both pairs such that
$$
 \sup_{z\in\Gamma\cup J}\|M_w\mathcal R_0(z)\|_{E\to E}
 \leq C\|w\|_X\sup_{z\in\Gamma\cup J}\|\mathcal R_0(z)\|_{E\to F}
 \leq C_0\|w\|_X .
$$
For $C_0\|w\|_X<1$, factoring $z-h_v=(I-M_w\mathcal R_0(z))(z-h_{v_0})$ yields
\begin{equation}\label{eq:resolvent-factorization}
 (z-h_v)^{-1}
 =\mathcal R_0(z)(I-M_w\mathcal R_0(z))^{-1}
 =\sum_{k=0}^\infty\mathcal R_0(z)(M_w\mathcal R_0(z))^k .
\end{equation}
The weak inverse excludes eigenvalues on $\Gamma\cup J$, so $(\Gamma\cup J)\cap\sigma(h_v)=\varnothing$ by compactness of the resolvent.
The series in \eqref{eq:resolvent-factorization} converges in $C(\Gamma\cup J;\mathcal L(E,F))$, locally uniformly in $w$.
Since its $k$th term is a continuous homogeneous polynomial of degree $k$ in $w$, the series defines a real-analytic map of $v$ into $C(\Gamma\cup J;\mathcal L(E,F))$ for both pairs.
The restriction map from $C(\Gamma\cup J;\mathcal L(E,F))$ to $C(\Gamma;\mathcal L(E,F))$ is bounded and linear.
Applying it to the power series yields the real analyticity of $\mathcal R$ asserted in \textup{(iii)}.

By Lemma~\ref{lem:operator-domain}, composing the weak resolvent with the continuous embeddings $L^2\hookrightarrow H^{-1}$ and $H^1\hookrightarrow L^2$ gives the spectral resolvent on $L^2$.
Thus $\mathcal R$ is also real analytic as a map into $C(\Gamma;\mathcal L(L^2))$.

\emph{Spectral projection.}
By construction, $\Gamma$ encloses precisely the first $N$ eigenvalues of $h_{v_0}$, so the corresponding Riesz projection is $P_0$.
For $\|w\|_X<r_*$ and $C_0\|w\|_X\leq\frac{1}{2}$, we integrate \eqref{eq:resolvent-factorization} along $\Gamma$ and sum the bounds for $k\geq1$ to obtain
\begin{equation}\label{eq:riesz-projection}
 \widetilde P(v):=\frac{1}{2\pi\mathrm i}\int_\Gamma(z-h_v)^{-1}\dd z,
 \quad \|\widetilde P(v)-P_0\|_{L^2\to L^2}\leq C_1\|w\|_X .
\end{equation}
Choose $O=B_X(v_0,\tau)$ with $0<\tau<\min\{r_*,(2C_0)^{-1},C_1^{-1}\}$.
For every $v\in O$, the Riesz projection $\widetilde P(v)$ associated with $\Gamma$~\cite[Theorem~III.6.17]{Kato1995} satisfies $\|\widetilde P(v)-P_0\|_{L^2\to L^2}<1$.
It follows that
$$
 \operatorname{Range}(P_0)\cap\ker\widetilde P(v)=\{0\},\quad
 \operatorname{Range}(\widetilde P(v))\cap\ker P_0=\{0\}.
$$
Thus each projection is injective on the range of the other, and both have rank $N$.
The contour $\Gamma$ therefore encloses precisely $N$ eigenvalues, counted with multiplicity.
Since $h_v$ is self-adjoint and $\lambda_*<\inf\sigma(h_v)$, these are exactly the eigenvalues below $\mu$.
As $J$ contains $\mu$ and is disjoint from $\sigma(h_v)$, we obtain $J\subset(\eps_N(v),\eps_{N+1}(v))$ and $\widetilde P(v)=P(v)$.
This proves \textup{(i)} and \textup{(ii)}.
By the choice of $\tau$, \textup{(iii)} holds on the same neighborhood $O$.
\end{proof}

\begin{proposition}\label{prop:analytic-density}
Let $O$ be the neighborhood of $v_0$ given by Lemma~\ref{lem:gap-persistence}.
Then the KS map
$$
 \mathcal F:O\longrightarrow Y
$$
is real analytic.
\end{proposition}
\begin{proof}
We first construct an $L^2$-orthonormal basis of the occupied space $\operatorname{Range}(P(v))$ that depends real analytically on $v$ in the $Y$-norm.

Let $\{e_j\}_{j=1}^N$ be any $L^2$-orthonormal basis of $\operatorname{Range}(P_0)$ consisting of real-valued functions.
Each $e_j$ is a linear combination of occupied eigenfunctions of $h_{v_0}$ and hence belongs to $Y\subset X\cap L^2$ by Lemma~\ref{lem:weak-regularity}.
The $L^2$ and $X_{\mathbb C}\to Y_{\mathbb C}$ realizations of the resolvent agree on $e_j$ by uniqueness of weak solutions.
Since integration along $\Gamma$ is a bounded linear map from $C(\Gamma;Y_{\mathbb C})$ to $Y_{\mathbb C}$, Lemma~\ref{lem:gap-persistence}\textup{(ii)} and \textup{(iii)} imply that
$$
 f_j(v):=P(v)e_j=\frac{1}{2\pi\mathrm i}\int_\Gamma(z-h_v)^{-1}e_j\dd z
$$
depends real analytically on $v$ in $Y_{\mathbb C}$.
As $P(v)$ commutes with complex conjugation, $f_j$ takes values in $Y$.

Let $E:\mathbb C^N\to L^2(\mathcal M;\mathbb C)$ be the isometry with columns $e_j$.
Since $P(v)$ is an orthogonal projection, the Gram matrix of the functions $f_j(v)$ is given by
$$
 S(v):=E^*P(v)E=(P(v)E)^*P(v)E
 =\bigl(\langle f_i(v),f_j(v)\rangle_{L^2}\bigr)_{i,j=1}^N.
$$
Thus $S(v)$ is real symmetric and depends real analytically on $v$.
Since $P_0E=E$, we have
$$
 \|I_N-S(v)\|=\|E^*(P_0-P(v))E\|\leq\|P(v)-P_0\|_{L^2\to L^2}<1
$$
by Lemma~\ref{lem:gap-persistence}\textup{(ii)}.
Thus $S(v)$ is positive definite, and the Taylor series of $(1+t)^{-\frac{1}{2}}$ at $t=0$ gives
$$
 S(v)^{-\frac{1}{2}}=\sum_{k=0}^\infty\binom{-\frac{1}{2}}{k}\bigl(S(v)-I_N\bigr)^k,
$$
where the generalized binomial coefficients are given by
$$
 \binom{-\frac{1}{2}}{k}=(-1)^k\frac{(2k)!}{4^k(k!)^2},\quad k=0,1,\ldots.
$$
This matrix power series converges absolutely in the operator norm for $\|I_N-S(v)\|<1$ and defines a real-analytic function of $S(v)$.

We now set
\begin{equation}\label{eq:analytic-frame}
 \Phi(v):=P(v)E S(v)^{-\frac{1}{2}}:\mathbb C^N\to Y_{\mathbb C}\hookrightarrow L^2(\mathcal M;\mathbb C).
\end{equation}
Its real-valued columns $u_j(v)$ depend real analytically on $v$ in $Y$.
Since $P_0E=E$ and $S(v_0)=I_N$, we have $\Phi(v_0)=E$.
With $\Phi(v)^*$ denoting the $L^2$ adjoint, we obtain
$$
 \Phi(v)^*\Phi(v)=S(v)^{-\frac{1}{2}}S(v)S(v)^{-\frac{1}{2}}=I_N.
$$
The columns $u_j(v)$ lie in the $N$-dimensional space $\operatorname{Range}(P(v))$ and hence form an $L^2$-orthonormal basis of this space with $u_j(v_0)=e_j$.
By the basis independence of the KS density in \eqref{eq:density-map},
$$
 \mathcal F(v)=\sum_{j=1}^N u_j(v)^2.
$$
The real analyticity of $\mathcal F:O\to Y$ now follows from the multiplication estimate \eqref{eq:potential-multiplication}.
\end{proof}

\begin{proof}[Proof of Theorem~\ref{thm:regularity}]
For \textup{(i)}, Lemma~\ref{lem:weak-regularity} gives $\psi_i\in Y_{\mathbb C}$.
By \eqref{eq:potential-multiplication}, Lemma~\ref{lem:positive-ground} and normalization,
$$
 \rho=\sum_{i=1}^N|\psi_i|^2\in Y,\quad
 \min_{\mathcal M}\rho\geq\min_{\mathcal M}|\psi_1|^2>0,\quad
 \int_{\mathcal M}\rho=\sum_{i=1}^N\|\psi_i\|_2^2=N .
$$
For \textup{(ii)}, every $v_0\in\mathcal G_N(X)$ has an open neighborhood $O\subset\mathcal G_N(X)$ by Lemma~\ref{lem:gap-persistence}\textup{(i)}.
Proposition~\ref{prop:analytic-density} gives analyticity on each such $O$ and hence on $\mathcal G_N(X)$.
\end{proof}

\section{Structure of the static KS response operator}\label{sec:response}

We prove Theorem~\ref{thm:structure} for both pairs $(X,Y)$ in \eqref{eq:space-pairs}.
We first work at an arbitrary $v\in\mathcal G_N(X)$ and set
$$
 \chi_v=D\mathcal F(v):X\to Y,\quad P=P(v),\quad Q=I-P .
$$
Choose a real $L^2$-orthonormal eigenbasis $\{\psi_j\}_{j\geq1}$ of $h_v$ with $h_v\psi_j=\eps_j\psi_j$ and $\psi_1>0$, listing the eigenvalues in nondecreasing order with multiplicity.
By Theorem~\ref{thm:regularity} and Lemma~\ref{lem:positive-ground}, $\psi_j\in Y$ and $\min_{\mathcal M}\psi_1>0$.

For any space $E$ on which $P$ and $Q$ act as bounded projections, we write
$$
 PE:=\{Pu:u\in E\},\quad QE:=\{Qu:u\in E\}.
$$
In particular, the spectral projection $P$ in \eqref{eq:density-map} and its complement $Q$ yield the orthogonal direct sum
$$
 L^2=PL^2\oplus QL^2,
$$
where the occupied and unoccupied subspaces are given by
$$
 \begin{aligned}
 PL^2&=\operatorname{Range}(P)=\operatorname{span}\{\psi_1,\ldots,\psi_N\},\\
 QL^2&=\operatorname{Range}(Q)=(PL^2)^\perp
 =\overline{\operatorname{span}\{\psi_a:a>N\}}^{L^2}.
 \end{aligned}
$$

We use the contour representation of $P(v)$ from Section~\ref{sec:preliminaries} to express $\chi_v$ in terms of the reduced resolvents on the unoccupied space.
The resulting quadratic form determines $\ker\chi_v$.
To determine $\operatorname{Range}(\chi_0)$ at the reference potential $v_0$, we show that $\chi_0$ is a compact perturbation of the isomorphism $-4M_{\sqrt{\rho_0}}GM_{\sqrt{\rho_0}}:X\to Y$.
For smooth $v_0$, we also compute the principal symbols of $\chi_0$ and $\chi_0^{-1}$.

\subsection{Reduced resolvents on the unoccupied subspace}

For each $1\leq i\leq N$, the gap $\eps_{N+1}-\eps_i>0$ ensures that $h_v-\eps_i:D(h_v)\cap QL^2\to QL^2$ is bijective.
We define the reduced resolvents $R_i^Q:L^2\to QL^2$, $1\leq i\leq N$, by
\begin{equation}\label{eq:reduced-resolvent-general}
 R_i^Q f:=\bigl((h_v-\eps_i)|_{D(h_v)\cap QL^2}\bigr)^{-1}Qf
 =\sum_{a>N}\frac{\langle\psi_a,f\rangle_{L^2}}{\eps_a-\eps_i}\,\psi_a,\quad f\in L^2.
\end{equation}
Thus $R_i^Q$ vanishes on the entire occupied space $PL^2$ and has range $D(h_v)\cap QL^2$.
Since $\eps_a\to\infty$, the spectral representation \eqref{eq:reduced-resolvent-general} shows that $R_i^Q$, viewed as an operator on $L^2$, is compact and self-adjoint, with
$$
 0\leq R_i^Q\leq\frac{1}{\eps_{N+1}-\eps_i}Q .
$$

For $w\in X$, the source $w\psi_i$ in the orbital response equation belongs to $X\hookrightarrow H^{-1}$ by Lemma~\ref{lem:sobolev-elliptic-estimates}.
It may lie outside $L^2$ when $X=L^p$ and $p<2$.
We therefore extend $R_i^Q$ to $H^{-1}$.
Since $\psi_j\in H^1$, the projections $P$ and $Q$ are bounded on $H^1$ and extend by duality to bounded projections on $H^{-1}$, with
$$
 Pf=\sum_{j=1}^N\psi_j\langle\psi_j,f\rangle_{H^1,H^{-1}},\quad
 \langle\varphi,Qf\rangle_{H^1,H^{-1}}=\langle Q\varphi,f\rangle_{H^1,H^{-1}} .
$$
For $\varphi,u\in H^1$, set
$$
 a_i(\varphi,u):=\mathfrak h_v(\varphi,u)-\eps_i\langle\varphi,u\rangle_{L^2},
 \quad a_i[u]:=a_i(u,u).
$$

\begin{lemma}\label{lem:weak-reduced-resolvent}
For each $1\leq i\leq N$, the following statements hold.
\begin{enumerate}[label=\textnormal{(\roman*)},leftmargin=2.25em]
\item There exist constants $0<c\leq C<\infty$ depending on $v$ and $i$ such that
\begin{equation}\label{eq:reduced-form-norm}
 c\|u\|_{H^1}^2\leq a_i[u]\leq C\|u\|_{H^1}^2,\quad u\in QH^1 .
\end{equation}
\item The reduced resolvent $R_i^Q$ admits a unique bounded linear extension $R_i^Q:H^{-1}\to QH^1$.
For every $f\in H^{-1}$, $u=R_i^Qf$ is the unique element of $QH^1$ satisfying
\begin{equation}\label{eq:weak-reduced-resolvent}
 a_i(\varphi,u)=\langle\varphi,f\rangle_{H^1,H^{-1}},\quad \varphi\in QH^1 .
\end{equation}
Equivalently, $u$ is the unique solution of
$$
 u\in QH^1,\quad (h_v-\eps_i)u=Qf\quad\text{in }H^{-1}.
$$
Moreover, $R_i^Q$ maps real data to real solutions.
\end{enumerate}
\end{lemma}
\begin{proof}
For $u\in QH^1$, the second representation theorem~\cite[Theorem~VI.2.23]{Kato1995} applied to a positive shift of $\mathfrak h_v$ gives
$$
 a_i[u]=\sum_{a>N}(\eps_a-\eps_i)|\langle\psi_a,u\rangle_{L^2}|^2
 \geq(\eps_{N+1}-\eps_i)\|u\|_2^2 .
$$
Combining this lower bound with \eqref{eq:uniform-form-bound} for $\epsilon=\frac{1}{4}$, we obtain
$$
 \frac{1}{4}\|\nabla_g u\|_2^2
 \leq a_i[u]+C\|u\|_2^2
 \leq\left(1+\frac{C}{\eps_{N+1}-\eps_i}\right)a_i[u] .
$$
These estimates give the lower bound in \eqref{eq:reduced-form-norm}, and the upper bound follows directly from \eqref{eq:uniform-form-bound}.

Since $QH^1$ is closed in $H^1$, \eqref{eq:reduced-form-norm} makes $(QH^1,a_i)$ a Hilbert space.
For each $f\in H^{-1}$, the Riesz representation theorem gives a unique $u\in QH^1$ satisfying \eqref{eq:weak-reduced-resolvent}.
Taking $\varphi=u$ yields
$$
 c\|u\|_{H^1}^2\leq a_i[u]=\langle u,f\rangle_{H^1,H^{-1}}
 \leq\|u\|_{H^1}\|f\|_{H^{-1}} .
$$
Thus the solution map is linear and bounded from $H^{-1}$ to $QH^1$.
For $u\in QH^1$ and $\varphi\in H^1$, the eigenvalue equations give $a_i(P\varphi,u)=0$.
Testing \eqref{eq:weak-reduced-resolvent} with $Q\varphi$ therefore gives
$$
 a_i(\varphi,u)=a_i(Q\varphi,u)=\langle Q\varphi,f\rangle_{H^1,H^{-1}}
 =\langle\varphi,Qf\rangle_{H^1,H^{-1}} .
$$
This is the weak form of $(h_v-\eps_i)u=Qf$, and restricting the test functions to $QH^1$ recovers \eqref{eq:weak-reduced-resolvent}.
For $f\in L^2$, the vector in \eqref{eq:reduced-resolvent-general} solves this equation and hence coincides with $u$.
Since $L^2$ is dense in $H^{-1}$, the bounded extension is unique.
Finally, $h_v$ and $Q$ commute with complex conjugation, so uniqueness implies that $u$ is real whenever $f$ is real.
\end{proof}

We next compare $R_i^Q$ with $2G$ modulo compact operators from $X$ to $Y$, where $G=A^{-1}$ and $A=I-\Delta_g$.
For $f\in X$ and $u\in Y$, smooth approximation and Lemma~\ref{lem:sobolev-elliptic-estimates} give
$$
 \langle u,f\rangle_{H^1,H^{-1}}=\int_{\mathcal M}\overline u f,\quad
 \left|\int_{\mathcal M}\overline u f\right|\leq\|u\|_\infty\|f\|_1\leq C\|u\|_Y\|f\|_X .
$$
In particular, $P:X\to Y$ is bounded and has finite rank, and $Q$ preserves both $X$ and $Y$.
We use the distributional realization $h_v:Y\to X$, which is bounded by \eqref{eq:potential-multiplication} and satisfies
$$
 \langle\varphi,h_vu\rangle_{H^1,H^{-1}}=\mathfrak h_v(\varphi,u),\quad
 \varphi\in H^1,\quad u\in Y .
$$
This identity follows by density, so the two realizations of $h_v$ agree on $Y\cap D(h_v)$.
To obtain an invertible operator, we keep $h_v-\eps_i$ on the unoccupied space and replace its restriction to the entire occupied space by the identity.
This avoids any assumption on the separation of the occupied eigenvalues.

\begin{lemma}\label{lem:rough-reduced-comparison}
For each $1\leq i\leq N$, the reduced resolvent $R_i^Q:X\to QY$ is bounded, and the operator
$$
 T_i:=(h_v-\eps_i)Q+P:Y\longrightarrow X
$$
is an isomorphism with inverse $T_i^{-1}=P+R_i^Q:X\to Y$.
Moreover, $R_i^Q-2G:X\to Y$ is compact.
\end{lemma}
\begin{proof}
Let $f\in X$ and set $z=R_i^Qf$.
By Lemma~\ref{lem:weak-reduced-resolvent}\textup{(ii)}, $z\in QH^1$ solves $(h_v-\eps_i)z=Qf$ in $H^{-1}$.
Since $Qf\in X$ and $z$ is real, Lemma~\ref{lem:weak-regularity} gives $z\in Y$, and \eqref{eq:weak-regularity-bound} yields
$$
 \|z\|_Y\leq C_{v,i}\bigl(\|Qf\|_X+\|z\|_{H^1}\bigr)
 \leq C'_{v,i}\|f\|_X .
$$
Here we used the boundedness of $Q$ on $X$, the embedding $X\hookrightarrow H^{-1}$ and the bound in Lemma~\ref{lem:weak-reduced-resolvent}\textup{(ii)}.
Since $Qz=z$, we have $z\in QY$.

For $u\in Y$ and $1\leq j\leq N$, the weak eigenvalue equation gives
$$
 \langle\psi_j,(h_v-\eps_i)Qu\rangle_{H^1,H^{-1}}
 =a_i(\psi_j,Qu)=(\eps_j-\eps_i)\langle\psi_j,Qu\rangle_{L^2}=0.
$$
Hence $P(h_v-\eps_i)Qu=0$.
Applying $P$ and $Q$ to $T_i u=f$ gives the equivalent system
\begin{equation}\label{eq:occupied-coefficients}
 Pu=Pf,\quad (h_v-\eps_i)Qu=Qf .
\end{equation}
By uniqueness in Lemma~\ref{lem:weak-reduced-resolvent}\textup{(ii)}, the second equation determines $Qu=R_i^Qf$.
Thus \eqref{eq:occupied-coefficients} has the unique solution $u=Pf+R_i^Qf\in Y$, proving the asserted isomorphism.

To prove compactness, observe that
$$
 T_i-\frac{1}{2}A
 =M_v-\left(\eps_i+\frac{1}{2}\right)I+P-(h_v-\eps_i)P .
$$
The first two terms are compact from $Y$ to $X$ by \eqref{eq:compact-potential-multiplier} and $Y\Subset X$.
The remaining terms have range in $\operatorname{Range}(P)$ and hence have finite rank.
Since $2G=(\frac{1}{2}A)^{-1}$, the resolvent identity gives
\begin{equation*}
 T_i^{-1}-2G=T_i^{-1}\left(\frac{1}{2}A-T_i\right)2G .
\end{equation*}
The right-hand side is compact from $X$ to $Y$.
Since $P:X\to Y$ has finite rank, the identity
\begin{equation}\label{eq:smooth-reduced}
 R_i^Q=T_i^{-1}-P
\end{equation}
proves that $R_i^Q-2G:X\to Y$ is compact.
\end{proof}

\subsection{Representation and kernel of the response operator}

For a nondegenerate ground state, the density response can be expressed in terms of the reduced resolvent of the many-body Hamiltonian~\cite{Garrigue2021}.
In the present noninteracting setting, the ground-state density is determined by the occupied spectral projection $P(v)$ through \eqref{eq:density-map}.
Differentiating its Riesz integral representation yields an explicit formula for $\chi_v$ in terms of the occupied orbitals and the one-particle reduced resolvents $R_i^Q$, without requiring the occupied eigenvalues to be simple.

\begin{proposition}\label{prop:response-formula}
For real $w\in X$, set $z_i:=R_i^Q(w\psi_i)$ for $1\leq i\leq N$.
Then $z_i\in Y\cap QH^1$ and
\begin{equation}\label{eq:response-reduced-general}
 \chi_v=-2\sum_{i=1}^N M_{\psi_i}R_i^Q M_{\psi_i}:X\to Y,\quad
 \chi_v w=-2\sum_{i=1}^N\psi_i z_i .
\end{equation}
In particular,
\begin{equation}\label{eq:response-form-sign}
 -\int_{\mathcal M} w\,\chi_vw=2\sum_{i=1}^N a_i[z_i]\geq0.
\end{equation}
Moreover, $\chi_v1=0$ and $\int_{\mathcal M}\chi_vw=0$.
The restriction of $\chi_v$ to $X\cap L^2$ extends to a compact self-adjoint operator on $L^2$, also given by \eqref{eq:response-reduced-general}.
\end{proposition}

\begin{proof}
\emph{Derivative of the occupied projection.}
By \eqref{eq:potential-multiplication} and Lemma~\ref{lem:rough-reduced-comparison}, $w\psi_i\in X$ and $z_i\in QY\subseteq Y\cap QH^1$.
Let $P_t=P(v+tw)$ and use dots for derivatives at $t=0$.
By Lemma~\ref{lem:gap-persistence}\textup{(ii)}, a single contour $\Gamma$ encloses the occupied eigenvalues for all sufficiently small $|t|$.
The integral in \eqref{eq:riesz-projection} agrees with $P_t$ on smooth functions by uniqueness of weak solutions.
For $(E,F)=(X_{\mathbb C},Y_{\mathbb C})$ or $(H^{-1},H^1)$, both sides are bounded from $E$ to $F$, so the identity extends by density.
By Lemma~\ref{lem:sobolev-elliptic-estimates}, $M_w:F\to E$ is bounded.
Integrating the coefficient of $t$ in the uniformly convergent Neumann series \eqref{eq:resolvent-factorization} for the perturbation $tw$ gives the real-linear derivative $DP(v):X\to\mathcal L(E,F)$,
$$
 \dot P=\left.\frac{\dd}{\dd t}P_t\right|_{t=0}=DP(v)[w]=\frac{1}{2\pi\mathrm i}\int_\Gamma
 (z-h_v)^{-1}M_w(z-h_v)^{-1}\dd z.
$$
By the embeddings $L^2\hookrightarrow H^{-1}$ and $H^1\hookrightarrow L^2$, the formula also holds in $\mathcal L(L^2)$.

For $i\leq N$, the identity $(z-h_v)^{-1}\psi_i=(z-\eps_i)^{-1}\psi_i$ gives
$$
 \dot P\psi_i=\frac{1}{2\pi\mathrm i}\int_\Gamma
 \frac{(z-h_v)^{-1}(w\psi_i)}{z-\eps_i}\dd z .
$$
Applying the bounded map $h_v-\eps_i:Y_{\mathbb C}\to X_{\mathbb C}$ under the integral and using $(h_v-\eps_i)(z-h_v)^{-1}=(z-\eps_i)(z-h_v)^{-1}-I$, we obtain
$$
 \begin{aligned}
 (h_v-\eps_i)\dot P\psi_i
 &=\frac{1}{2\pi\mathrm i}\int_\Gamma
 \left((z-h_v)^{-1}(w\psi_i)-\frac{w\psi_i}{z-\eps_i}\right)\dd z\\
 &=P(w\psi_i)-w\psi_i=-Q(w\psi_i).
 \end{aligned}
$$
The second line follows from \eqref{eq:riesz-projection} and Cauchy's integral formula.
This calculation holds in $X$ even when $X=L^p$ with $p<2$ and $w\psi_i\notin L^2$.

Differentiating $P_t^2=P_t$ gives $\dot P P+P\dot P=\dot P$.
Multiplication by $P$ on both sides yields $P\dot P P=0$, so $\dot P\psi_i\in Y\cap QH^1$.
Since $X\hookrightarrow H^{-1}$, uniqueness in Lemma~\ref{lem:weak-reduced-resolvent}\textup{(ii)} gives
$$
 \dot P\psi_i=-R_i^Q(w\psi_i)=-z_i .
$$
This projection onto the unoccupied space also appears in the Sternheimer formulation of density-functional perturbation theory~\cite{Baroni2001}.

\emph{Density derivative.}
Apply the construction in \eqref{eq:analytic-frame} with reference potential $v$ and initial basis $\{\psi_i\}_{i=1}^N$.
Let $u_i(t)$ denote the $i$th column of $\Phi(v+tw)$, so that $u_i(0)=\psi_i$.
By the analyticity of $P_t$ and the identity $P\dot P P=0$, the entries of the Gram matrix satisfy
$$
 S(v+tw)_{ji}=\langle P_t\psi_j,P_t\psi_i\rangle_{L^2}
 =\langle\psi_j,P_t\psi_i\rangle_{L^2}
 =\delta_{ji}+O(t^2).
$$
The power series in the proof of Proposition~\ref{prop:analytic-density} therefore gives $S(v+tw)^{-\frac{1}{2}}=I_N+O(t^2)$.
Since the columns $P_t\psi_j$ are locally bounded in $Y$, \eqref{eq:analytic-frame} yields
$$
 u_i(t)=P_t\psi_i+O_Y(t^2),\quad \dot u_i=\dot P\psi_i=-z_i .
$$
For $f,h,u$ in a Hilbert space $\mathcal H$, write $(f\otimes h)u:=f\langle h,u\rangle_{\mathcal H}$.
Differentiating $P_t=\sum_i u_i(t)\otimes u_i(t)$ in $\mathcal L(L^2)$ and $\mathcal F(v+tw)=\sum_i u_i(t)^2$ in $Y$ by \eqref{eq:potential-multiplication}, we find
\begin{align*}
 DP(v)[w]&=-\sum_{i=1}^N(z_i\otimes\psi_i+\psi_i\otimes z_i),\\
 \chi_vw&=2\sum_{i=1}^N\psi_i\dot u_i=-2\sum_{i=1}^N\psi_i z_i .
\end{align*}

\emph{The quadratic form.}
Testing \eqref{eq:weak-reduced-resolvent} with $z_i$ gives
$$
 -\int_{\mathcal M}w\,\chi_vw
 =2\sum_{i=1}^N\langle z_i,w\psi_i\rangle_{H^1,H^{-1}}
 =2\sum_{i=1}^N a_i[z_i]\geq0 .
$$
The identities $\chi_v1=0$ and $\int_{\mathcal M}\chi_vw=0$ follow from $R_i^Q\psi_i=0$ and $z_i\perp\psi_i$, respectively.
On $L^2$, each $M_{\psi_i}$ is bounded and self-adjoint, so each $M_{\psi_i}R_i^QM_{\psi_i}$ is compact and self-adjoint.
The two realizations of \eqref{eq:response-reduced-general} agree on $X\cap L^2$ by Lemma~\ref{lem:weak-reduced-resolvent}\textup{(ii)}.
We use the same notation $\chi_v$ for its $L^2$ realization.
For real $w\in L^2$, we have $w\psi_i\in L^2$ since $\psi_i\in L^\infty$, and hence $z_i=R_i^Q(w\psi_i)\in QH^1$.
Testing \eqref{eq:weak-reduced-resolvent} with $z_i$ as above shows that \eqref{eq:response-form-sign} also holds for such $w$.
\end{proof}

We next examine the equality case in \eqref{eq:response-form-sign}.
In the many-body setting, Garrigue~\cite{Garrigue2021} used unique continuation to show that, under suitable integrability assumptions, the kernel of the density derivative consists precisely of the constant potentials.
In our setting, equality in \eqref{eq:response-form-sign} implies that multiplication by $w$ leaves the occupied subspace invariant.
This observation allows us to characterize $\ker\chi_v$ using only the finite dimensionality of the occupied subspace and the strict positivity of $\psi_1$.

\begin{lemma}\label{lem:multiplication-invariance}
Let $S\subset C^0(\mathcal M;\mathbb R)$ be a finite-dimensional subspace containing a strictly positive function.
If $w\in C^0(\mathcal M;\mathbb R)$ and $wS\subset S$, then $w$ is constant.
\end{lemma}

\begin{proof}
Let $n=\dim S$ and choose $u\in S$ such that $u(x)>0$ for all $x\in\mathcal M$.
Since $wS\subset S$, the $n+1$ functions $u,\,wu,\,w^2u,\,\ldots,\,w^nu$ belong to $S$ and are therefore linearly dependent.
Hence there exist $a_0,\ldots,a_n\in\mathbb R$, not all zero, such that
$$
 \sum_{k=0}^n a_k w^k(x) u(x)=0
 \quad x\in\mathcal M.
$$
Since $u$ is strictly positive, dividing by $u$ yields
$$
 \sum_{k=0}^n a_k w(x)^k=0,
 \quad x\in\mathcal M.
$$
Thus $w(\mathcal M)$ is contained in the finite zero set of the nonzero polynomial $p(t):=\sum_{k=0}^n a_k t^k.$
Since $w$ is continuous and $\mathcal M$ is connected, the finite set $w(\mathcal M)$ is connected and hence a singleton.
Thus $w$ is constant.
\end{proof}

\begin{proposition}\label{prop:response-kernel}
On both $X$ and $L^2$, the response operator $\chi_v$ satisfies
$$
 \ker\chi_v=\operatorname{span}\{1\}.
$$
\end{proposition}
\begin{proof}
For real $w\in X\cup L^2$, set $z_i:=R_i^Q(w\psi_i)$ for $1\leq i\leq N$.
By \eqref{eq:response-reduced-general}, \eqref{eq:response-form-sign} and \eqref{eq:reduced-form-norm},
$$
 \chi_vw=0
 \quad\Longleftrightarrow\quad
 \int_{\mathcal M}w\,\chi_vw=0
 \quad\Longleftrightarrow\quad
 z_i=0\quad\text{for all }1\leq i\leq N.
$$
Suppose that $\chi_vw=0$.
The weak equation in Lemma~\ref{lem:weak-reduced-resolvent}\textup{(ii)} then gives
$$
 Q(w\psi_i)=(h_v-\eps_i)z_i=0\quad\text{in }H^{-1},\quad 1\leq i\leq N .
$$
Since $w\psi_i\in L^1$, we have
$$
 w\psi_i=P(w\psi_i)=\sum_{j=1}^N\psi_j\int_{\mathcal M}\psi_jw\psi_i,\quad\text{a.e.}
$$
By Lemma~\ref{lem:positive-ground}, $\min_{\mathcal M}\psi_1>0$.
Consequently
$$
 \widetilde w:=\frac{P(w\psi_1)}{\psi_1}\in C^0(\mathcal M),\quad
 \widetilde w=w\quad\text{a.e.}
$$
For each $i$, the continuous functions $\widetilde w\psi_i$ and $P(w\psi_i)$ agree almost everywhere and hence everywhere.
Thus $\widetilde w S\subset S$ for $S=\operatorname{span}_{\mathbb R}\{\psi_1,\ldots,\psi_N\}$.
Lemma~\ref{lem:multiplication-invariance} implies that $\widetilde w$ is constant, so $w$ is constant almost everywhere.
Conversely, $\chi_v1=0$ gives $\chi_vw=0$ for every constant $w$.
\end{proof}

\begin{remark}[Spectral representation]\label{rem:response-spectral}
For real $w\in X\cup L^2$, the quadratic form and the response in Proposition~\ref{prop:response-formula} admit the spectral representations
\begin{align}
 -\int_{\mathcal M}w\,\chi_vw
 &=2\sum_{i=1}^N\sum_{a>N}
 \frac{\left|\int_{\mathcal M}\psi_a w\psi_i\right|^2}{\eps_a-\eps_i},\label{eq:response-negative-form}\\
 \chi_vw&=2\sum_{i=1}^N\psi_i\sum_{a>N}
 \frac{\displaystyle\int_{\mathcal M}\psi_a w\psi_i}{\eps_i-\eps_a}\,\psi_a .\label{eq:response-orbital-general}
\end{align}
To verify these identities, let $z_i=R_i^Q(w\psi_i)$.
Testing \eqref{eq:weak-reduced-resolvent} with $\psi_a$ for $a>N$ gives
$$
 \langle\psi_a,z_i\rangle_{L^2}
 =\frac{\langle\psi_a,w\psi_i\rangle_{H^1,H^{-1}}}
 {\eps_a-\eps_i}
 =\frac{\displaystyle\int_{\mathcal M}\psi_a w\psi_i}
 {\eps_a-\eps_i}.
$$
By the spectral expansion of $a_i$ in the proof of
Lemma~\ref{lem:weak-reduced-resolvent} and
\eqref{eq:reduced-form-norm}, the eigenfunction expansion
of $z_i$ converges in $H^1$.
Substituting this expansion into
\eqref{eq:response-form-sign} and
\eqref{eq:response-reduced-general} yields
\eqref{eq:response-negative-form} and
\eqref{eq:response-orbital-general}, respectively,
with absolute convergence in the former and
$L^2$ convergence in the latter.
For $w\in X$, the limit in
\eqref{eq:response-orbital-general} belongs to $Y$ by
Proposition~\ref{prop:response-formula}.
\end{remark}

\subsection{Comparison modulo compact operators and the range of the response}

We now take $v=v_0\in\mathcal G_N(X)\cap X_\diamond$ and write
$$
 \chi_0=\chi_{v_0},\quad
 \rho_0=\mathcal F(v_0)=\sum_{i=1}^N\psi_i^2,\quad q_0=\sqrt{\rho_0}.
$$

To compare $\chi_0$ with $-4M_{q_0}GM_{q_0}$, we first show that $G$ commutes with multiplication by $f\in Y$ modulo compact operators.
We write $[\mathcal P,\mathcal Q]:=\mathcal P\mathcal Q-\mathcal Q\mathcal P$ for the commutator of two operators.

\begin{lemma}\label{lem:rough-compactness}
For $f\in Y$, both $[M_f,A]:Y\to X$ and $[G,M_f]:X\to Y$ are compact.
\end{lemma}
\begin{proof}
For $f\in C^\infty(\mathcal M)$, the product rule gives
\begin{equation*}
 [M_f,A]u=2\langle\nabla_g f,\nabla_g u\rangle_g+(\Delta_g f)u .
\end{equation*}
This first-order operator with smooth coefficients is compact from $Y$ to $X$ by the factorizations
$$
 H^{s+2}\xrightarrow{\ [M_f,A]\ }H^{s+1}\Subset H^s,
 \quad
 W^{2,p}\xrightarrow{\ [M_f,A]\ }W^{1,p}\Subset L^p .
$$
For general $f\in Y$, choose $f_n\in C^\infty(\mathcal M)$ with $f_n\to f$ in $Y$.
By \eqref{eq:potential-multiplication} and boundedness of $A:Y\to X$,
$$
 \begin{aligned}
 \|[M_{f-f_n},A]u\|_X
 &\leq C\bigl(\|f-f_n\|_Y\|Au\|_X+\|(f-f_n)u\|_Y\bigr)\\
 &\leq C'\|f-f_n\|_Y\|u\|_Y .
 \end{aligned}
$$
Thus $[M_{f_n},A]\to[M_f,A]$ in $\mathcal L(Y,X)$, proving compactness.
The second assertion follows from $[G,M_f]=G[M_f,A]G$.
\end{proof}

\begin{proposition}\label{prop:rough-fredholm}
The operator $-4M_{q_0}GM_{q_0}:X\to Y$ is an isomorphism, and
\begin{equation}\label{eq:rough-response-comparison}
 \chi_0=-4M_{q_0}GM_{q_0}+K_0,\quad K_0:X\to Y\quad\text{compact}.
\end{equation}
Consequently, $\chi_0:X\to Y$ is Fredholm of index zero, with $\operatorname{Range}(\chi_0)=Y_\diamond$ and
\begin{equation}\label{eq:response-mean-zero}
 \chi_0|_{X_\diamond}:X_\diamond\xrightarrow{\ \sim\ }Y_\diamond .
\end{equation}
\end{proposition}
\begin{proof}
\emph{Comparison modulo compact operators.}
Since $\min_{\mathcal M}\rho_0>0$, Lemma~\ref{lem:sobolev-elliptic-estimates}\textup{(i)} gives $q_0,q_0^{-1}\in Y$.
For $f\in Y$, the commutator identity gives
$$
 M_fGM_f=M_{f^2}G+M_f[G,M_f].
$$
Applying this identity to the occupied orbitals and to $q_0$, and using $\sum_{i=1}^N\psi_i^2=\rho_0=q_0^2$, we obtain
$$
 \begin{aligned}
 \sum_{i=1}^N M_{\psi_i}GM_{\psi_i}
 &=M_{\rho_0}G+\sum_{i=1}^N M_{\psi_i}[G,M_{\psi_i}],\\
 M_{q_0}GM_{q_0}&=M_{\rho_0}G+M_{q_0}[G,M_{q_0}].
 \end{aligned}
$$
Subtracting these identities and using \eqref{eq:response-reduced-general} yields \eqref{eq:rough-response-comparison} with
$$
 \begin{aligned}
 K_0={}&-2\sum_{i=1}^N M_{\psi_i}(R_i^Q-2G)M_{\psi_i}\\
 &-4\sum_{i=1}^N M_{\psi_i}[G,M_{\psi_i}]+4M_{q_0}[G,M_{q_0}].
 \end{aligned}
$$
Each term is compact from $X$ to $Y$ by Lemmas~\ref{lem:rough-reduced-comparison} and~\ref{lem:rough-compactness}, since $Y$ acts by bounded multiplication on $X$ and $Y$.

\emph{Range.}
By \eqref{eq:potential-multiplication}, $M_{q_0}$ and $M_{q_0^{-1}}$ are mutually inverse bounded operators on both $X$ and $Y$.
Since $G:X\to Y$ is an isomorphism by \eqref{eq:free-estimates}, the weighted operator $-4M_{q_0}GM_{q_0}$ has the bounded inverse
\begin{equation*}
 (-4M_{q_0}GM_{q_0})^{-1}=-\frac{1}{4}M_{q_0^{-1}}A M_{q_0^{-1}}:Y\to X .
\end{equation*}
The Fredholm index is invariant under compact perturbations~\cite[Theorem~IV.5.26]{Kato1995}.
Hence \eqref{eq:rough-response-comparison} implies that $\chi_0$ is Fredholm of index zero.
By Propositions~\ref{prop:response-formula} and~\ref{prop:response-kernel},
$$
 \operatorname{Range}(\chi_0)\subseteq Y_\diamond,\quad
 \operatorname{codim}_Y\operatorname{Range}(\chi_0)
 =\dim\ker\chi_0=1=\operatorname{codim}_Y Y_\diamond .
$$
Hence $\operatorname{Range}(\chi_0)=Y_\diamond$.
Since $X=X_\diamond\oplus\ker\chi_0$, the restriction in \eqref{eq:response-mean-zero} is bijective and its inverse is bounded.
\end{proof}

\subsection{Ellipticity and principal symbols for smooth reference potentials}\label{sec:smooth}

Assume in addition that $v_0\in C^\infty(\mathcal M;\mathbb R)$.
All orbitals are smooth by elliptic regularity.
We use the same notation for the complex-linear extensions of the operators below and work in the classical pseudodifferential calculus on $\mathcal M$~\cite{Hormander1985,Shubin2001}.

\begin{lemma}\label{lem:smooth-reduced}
For $1\leq i\leq N$, the reduced resolvent $R_i^Q$ belongs to $\Psi^{-2}(\mathcal M)$ and
$$
 \sigma_{-2}(R_i^Q)(x,\xi)=\frac{2}{|\xi|_g^2},\quad \xi\ne0 .
$$
\end{lemma}
\begin{proof}
The kernel $P(x,y)=\sum_{j=1}^N\psi_j(x)\psi_j(y)$ is smooth.
Thus $T_i=(h_{v_0}-\eps_i)Q+P$ satisfies
$$
 T_i-(h_{v_0}-\eps_i)\in\Psi^{-\infty}(\mathcal M),\quad
 \sigma_2(T_i)(x,\xi)=\frac{1}{2}|\xi|_g^2 .
$$
Choose $s>0$ with $s+2>\frac{d}{2}$.
Lemma~\ref{lem:rough-reduced-comparison} gives $T_i:H^{s+2}\xrightarrow{\sim}H^s$.
By Lemma~\ref{lem:elliptic-inverse},
$$
 T_i^{-1}\in\Psi^{-2}(\mathcal M),\quad
 \sigma_{-2}(T_i^{-1})(x,\xi)=\frac{2}{|\xi|_g^2}.
$$
By \eqref{eq:smooth-reduced}, $R_i^Q-T_i^{-1}=-P$ is smoothing, so $R_i^Q$ has the same principal symbol.
Lemma~\ref{lem:elliptic-inverse} also gives $T_i:H^1\xrightarrow{\sim}H^{-1}$.
Since $X\hookrightarrow H^{-1}$ and $Y\hookrightarrow H^1$, uniqueness in $H^1$ identifies $T_i^{-1}$ on $X$ with the inverse in Lemma~\ref{lem:rough-reduced-comparison} for either pair in \eqref{eq:space-pairs}.
\end{proof}

The distributional realization of $\chi_0=-2\sum_i M_{\psi_i}R_i^QM_{\psi_i}$ therefore agrees on $X$ with $D\mathcal F(v_0)$.
Since $\sigma_0(M_{\psi_i})(x,\xi)=\psi_i(x)$, Proposition~\ref{prop:psido}\ref{item:psido-product} gives
\begin{equation}\label{eq:smooth-symbol}
 \chi_0\in\Psi^{-2}(\mathcal M),\quad
 \sigma_{-2}(\chi_0)(x,\xi)
 =-2\sum_{i=1}^N\psi_i(x)^2\frac{2}{|\xi|_g^2}
 =-\frac{4\rho_0(x)}{|\xi|_g^2}.
\end{equation}
Since $\min_{\mathcal M}\rho_0>0$, the principal symbol satisfies $\sigma_{-2}(\chi_0)(x,\xi)\neq 0$ for all $(x,\xi)\in T^*\mathcal M\setminus 0$.
Hence, $\chi_0$ is an elliptic pseudodifferential operator of order $-2$.

\begin{proposition}\label{prop:smooth-all-scales}
For every $r\in\mathbb R$, the operator $\chi_0:H^r\to H^{r+2}$ is Fredholm of index zero, with
$$
 \ker\chi_0=\operatorname{span}\{1\},\quad
 \operatorname{Range}(\chi_0)=H^{r+2}_\diamond,\quad
 \chi_0|_{H^r_\diamond}:H^r_\diamond\xrightarrow{\sim}H^{r+2}_\diamond.
$$
The inverses of these restrictions agree on their common domains.
Extended by zero on constants, $\chi_0^{-1}:H^{r+2}\to H^r_\diamond$ is an elliptic pseudodifferential operator of order $2$ with principal symbol
$$
 \sigma_2(\chi_0^{-1})(x,\xi)
 =\frac{1}{\sigma_{-2}(\chi_0)(x,\xi)}
 =-\frac{|\xi|_g^2}{4\rho_0(x)},
 \quad (x,\xi)\in T^*\mathcal M\setminus 0.
$$
For each pair $(X,Y)$ in \eqref{eq:space-pairs}, the restriction of $\chi_0^{-1}$ to $Y_\diamond$ coincides with the inverse
$$
 \bigl(\chi_0|_{X_\diamond}\bigr)^{-1}:
 Y_\diamond\xrightarrow{\sim}X_\diamond
$$
in Theorem~\ref{thm:structure}\textup{(i)}.
\end{proposition}
\begin{proof}
To remove the kernel of $\chi_0$, we modify its action on the constants.
Let $\mathcal C_0:=\chi_0-\Pi_{\rm c}$, where $\Pi_{\rm c}$ is the projection in \eqref{eq:mean-zero}.
Fix $s>0$ with $s+2>\frac{d}{2}$.
Proposition~\ref{prop:rough-fredholm} gives
$$
 \mathcal C_0=\begin{pmatrix}-I&0\\0&\chi_0|_{H^s_\diamond}\end{pmatrix}:
 \operatorname{span}\{1\}\oplus H^s_\diamond
 \xrightarrow{\sim}
 \operatorname{span}\{1\}\oplus H^{s+2}_\diamond .
$$
The projection $\Pi_{\rm c}$ has a smooth kernel and is therefore smoothing by Proposition~\ref{prop:psido}\ref{item:psido-smoothing}.
Thus $\mathcal C_0$ is elliptic with the same principal symbol as $\chi_0$ in \eqref{eq:smooth-symbol}.
Lemma~\ref{lem:elliptic-inverse} with $m=-2$ and $t_0=s+2$ yields
$$
 \mathcal C_0^{-1}\in\Psi^2(\mathcal M),\quad
 \mathcal C_0:H^r\xrightarrow{\sim}H^{r+2}\quad(r\in\mathbb R).
$$
On smooth functions and hence on every Sobolev scale,
$$
 \chi_0\Pi_{\rm c}=\Pi_{\rm c}\chi_0=0,\quad
 \mathcal C_0\Pi_{\rm c}=\Pi_{\rm c}\mathcal C_0=-\Pi_{\rm c}.
$$
The same block decomposition thus holds for every $r$, proving the kernel, range and index assertions.
Since $\mathcal C_0^{-1}\Pi_{\rm c}=\Pi_{\rm c}\mathcal C_0^{-1}=-\Pi_{\rm c}$, the inverse extended by zero on constants satisfies
\begin{align}
 \chi_0^{-1}&=\mathcal C_0^{-1}(I-\Pi_{\rm c})=\mathcal C_0^{-1}+\Pi_{\rm c}\in\Psi^2(\mathcal M),\label{eq:generalized-inverse}\\
 \chi_0^{-1}\chi_0&=\chi_0\chi_0^{-1}=I-\Pi_{\rm c},\quad
 \sigma_2(\chi_0^{-1})(x,\xi)=\frac{1}{\sigma_{-2}(\chi_0)(x,\xi)}
 =-\frac{|\xi|_g^2}{4\rho_0(x)}.\notag
\end{align}
In particular, $\chi_0^{-1}\Pi_{\rm c}=\Pi_{\rm c}\chi_0^{-1}=0$.

Finally, for $\eta\in Y$ set $w=(\chi_0|_{X_\diamond})^{-1}(I-\Pi_{\rm c})\eta$ using \eqref{eq:response-mean-zero}.
Since the two realizations of $\chi_0$ agree on $X$ and $\Pi_{\rm c}w=0$, we have
$$
 \mathcal C_0 w=\chi_0w=(I-\Pi_{\rm c})\eta .
$$
Since $w\in X\hookrightarrow H^{-1}$ and $\eta\in Y\hookrightarrow H^1$, we may apply $\mathcal C_0^{-1}:H^1\to H^{-1}$ to obtain $w=\mathcal C_0^{-1}(I-\Pi_{\rm c})\eta=\chi_0^{-1}\eta$.
\end{proof}

\begin{proof}[Proof of Theorem~\ref{thm:structure}]
Propositions~\ref{prop:response-formula}, \ref{prop:response-kernel} and~\ref{prop:rough-fredholm} give \textup{(i)} and \textup{(ii)}.
The equality case in \textup{(i)} follows from the equivalence established in the proof of Proposition~\ref{prop:response-kernel}.
For smooth $v_0$, \eqref{eq:smooth-symbol} and Proposition~\ref{prop:smooth-all-scales} give \textup{(iii)}.
\end{proof}

In Section~\ref{sec:inversion}, we use the isomorphism \eqref{eq:response-mean-zero} to invert the nonlinear KS map locally at $v_0$.

\section{Local inversion and stability}\label{sec:inversion}

We first apply the Banach inverse function theorem to establish the local invertibility of the KS map.
We then derive two-sided Lipschitz estimates and quantify the size of the neighborhoods on which KS inversion is well-posed.

We recall the following inverse function theorem from~\cite[Theorems~15.2 and~15.3(b)]{Deimling1985}.

\begin{theorem}[Banach inverse function theorem]\label{thm:banach-inverse}
Let $X$ and $Y$ be real Banach spaces, $U\subset X$ an open set, and $F:U\to Y$ a continuously Fr\'echet differentiable map.
If $DF(v_0):X\xrightarrow{\sim}Y$ for some $v_0\in U$, then there exist open neighborhoods $U_0\subset U$ of $v_0$ and $W_0\subset Y$ of $F(v_0)$ such that $F:U_0\to W_0$ is a $C^1$ diffeomorphism.
If $F$ is real analytic, then so is its local inverse.
\end{theorem}

\subsection{Local well-posedness and global uniqueness}

Throughout this section, fix either pair $(X,Y)$ in \eqref{eq:space-pairs} and a reference potential $v_0\in\mathcal G_N(X)\cap X_\diamond$.
Set $\rho_0=\mathcal F(v_0)$ and $\chi_0=D\mathcal F(v_0)$.
We take the operator norms of $\chi_0$ and $\chi_0^{-1}$ on the mean-zero subspaces and write $K:=\|\chi_0^{-1}\|_{Y_\diamond\to X_\diamond}$.

\begin{proof}[Proof of Theorem~\ref{thm:wellposed}]
By Theorems~\ref{thm:regularity} and~\ref{thm:structure}, the map
$$
  v\longmapsto\mathcal F(v)-\rho_0,\quad
  \mathcal G_N(X)\cap X_\diamond\longrightarrow Y_\diamond,
$$
is real analytic with $\chi_v|_{X_\diamond}:X_\diamond\xrightarrow{\sim}Y_\diamond$ at every $v$ in its domain.
Thus Theorem~\ref{thm:banach-inverse} gives a real-analytic local inverse of $\mathcal F$ near each such density in $\rho_0+Y_\diamond$.

Theorem~\ref{thm:banach-inverse} does not specify the size of the neighborhoods of local invertibility.
To estimate their size and derive the two-sided Lipschitz bounds, we control the variation of $D\mathcal F$ near $v_0$ in terms of the second derivative of $\mathcal F$.

By openness of $\mathcal G_N(X)$ and continuity of $D^2\mathcal F$ at $v_0$, we can choose $R_0,L>0$ such that $\overline{B_{X_\diamond}(v_0,R_0)}\subset\mathcal G_N(X)$ and
\begin{equation}\label{eq:local-forward-bound}
  \sup_{\|v-v_0\|_X\leq R_0,\ v\in X_\diamond}
  \|D^2\mathcal F(v)\|_{\mathcal L^2(X_\diamond;Y_\diamond)}\leq L.
\end{equation}
Here the norm is the operator norm of a bilinear map on $X_\diamond\times X_\diamond$ with values in $Y_\diamond$.
Set
$$
  R_*:=\min\left\{R_0,\frac{1}{2KL}\right\},\quad
  c:=\frac{1}{2K},\quad C:=\|\chi_0\|+c.
$$
Fix $0<R\leq R_*$ and let $U=B_{X_\diamond}(v_0,R)$ and $W=\mathcal F(U)$.
By \eqref{eq:local-forward-bound}, $\|D\mathcal F(v)-\chi_0\|_{X_\diamond\to Y_\diamond}\leq LR\leq c$ on $\overline U$.
Integrating along the segment joining $v,w\in\overline U$ gives
$$
  \|\mathcal F(v)-\mathcal F(w)-\chi_0(v-w)\|_Y\leq c\|v-w\|_X.
$$
Since $\|\chi_0(v-w)\|_Y\geq K^{-1}\|v-w\|_X$, we obtain
\begin{equation}\label{eq:rough-two-sided-stability}
  c\|v-w\|_X\leq\|\mathcal F(v)-\mathcal F(w)\|_Y\leq C\|v-w\|_X.
\end{equation}
In particular, $\mathcal F$ is injective on $U$, so its local inverses agree on overlaps and define a real-analytic inverse on the relatively open set $W$.
All densities in $W$ are strictly positive by Theorem~\ref{thm:regularity}\textup{(i)}.
This proves \textup{(i)} and \textup{(ii)}.

It remains to show that
\begin{equation}\label{eq:certified-density-ball}
  \rho_0+B_{Y_\diamond}(0,cR)\subset W.
\end{equation}
The intersection of $W$ with this ball is relatively open in the ball and contains $\rho_0$.
It is also relatively closed.
Indeed, let $v_j\in U$ with $\mathcal F(v_j)\to\rho$ in $Y$ and $\|\rho-\rho_0\|_Y<cR$.
By \eqref{eq:rough-two-sided-stability}, $\{v_j\}$ is a Cauchy sequence in $X_\diamond$.
Its limit $v$ satisfies $c\|v-v_0\|_X\leq\|\rho-\rho_0\|_Y<cR$.
Thus $v\in U$ and $\mathcal F(v)=\rho$ by continuity.
Connectedness of the ball now gives \eqref{eq:certified-density-ball}.
\end{proof}

The variational argument of Hohenberg and Kohn~\cite{HohenbergKohn1964} allows us to extend uniqueness up to an additive constant to all gapped potentials.

\begin{proposition}\label{prop:global-uniqueness}
If $v,w\in X$ both satisfy the gap condition at $N$, then
$$ \mathcal F(v)=\mathcal F(w) \quad\Longleftrightarrow\quad v-w\equiv\text{constant}. $$
\end{proposition}

\begin{proof}
Since $h_{v+c}=h_v+cI$ for every $c\in\mathbb R$, we have $P(v+c)=P(v)$ and hence $\mathcal F(v+c)=\mathcal F(v)$.
Conversely, suppose that $\mathcal F(v)=\mathcal F(w)=:\rho$.
Subtracting the mean from each potential, we may assume that $v,w\in X_\diamond$.

For $u\in X$, denote by $\mathfrak q_u$ the quadratic form of $H_N(u)$ on $\mathcal Q_N:=H^1(\mathcal M^N)\cap\mathcal H_N$.
Let $\Psi_v$ and $\Psi_w$ be the normalized ground states defined in Section~\ref{sec:ks-map-regularity}.
Since both states have density $\rho$,
$$
  \mathfrak q_w[\Psi_v]-\mathfrak q_v[\Psi_v]
  =\int_{\mathcal M}(w-v)\rho
  =\mathfrak q_w[\Psi_w]-\mathfrak q_v[\Psi_w].
$$
By the variational principle,
$$
  0\leq\mathfrak q_w[\Psi_v]-\mathfrak q_w[\Psi_w]
  =\mathfrak q_v[\Psi_v]-\mathfrak q_v[\Psi_w]\leq 0.
$$
Thus $\Psi_v$ is also a ground state of $H_N(w)$.

Set $v_t=(1-t)v+tw$ for $t\in[0,1]$.
For every $\Psi\in\mathcal Q_N$ with $\|\Psi\|_2=1$, we have
$$
\begin{aligned}
  \mathfrak q_{v_t}[\Psi]
  &=(1-t)\mathfrak q_v[\Psi]+t\mathfrak q_w[\Psi]\\
  &\geq (1-t)\mathfrak q_v[\Psi_v]+t\mathfrak q_w[\Psi_v]
   =\mathfrak q_{v_t}[\Psi_v].
\end{aligned}
$$
Hence $\Psi_v$ is a ground state of $H_N(v_t)$ for every $t\in[0,1]$.

By Theorem~\ref{thm:wellposed}\textup{(i)}, there exists a neighborhood $U$ of $v$ in $X_\diamond$ such that $U\subset\mathcal G_N(X)$ and $\mathcal F$ is injective on $U$.
For sufficiently small $t>0$, we have $v_t\in U$.
The nondegeneracy of the ground state of $H_N(v_t)$ then gives
$$
  \mathcal F(v_t)=\rho=\mathcal F(v).
$$
By injectivity, $t(w-v)=v_t-v=0$, whence $w=v$.
\end{proof}

\subsection{Quantitative error estimates}\label{subsec:quantitative-estimates}

\paragraph{Reconstruction error.}
Fix $0<R\leq R_*$ and let $U$ and $W$ be as in Theorem~\ref{thm:wellposed}.
For $\eta\in Y_\diamond$ with $\|\eta\|_Y<\frac{R}{2K}$, the target density $\rho_0+\eta$ belongs to $W$ by \eqref{eq:certified-density-ball}.
The lower bound in \eqref{eq:rough-two-sided-stability} controls the reconstruction error of any trial potential $v\in\overline U$ by its density residual,
\begin{equation}\label{eq:inverse-residual}
  \|v-\mathcal F^{-1}(\rho_0+\eta)\|_X
  \leq 2K\|\mathcal F(v)-\rho_0-\eta\|_Y.
\end{equation}
In particular, the linear approximation $v_0+\chi_0^{-1}\eta$ lies in $U$ since $\|\chi_0^{-1}\eta\|_X\leq K\|\eta\|_Y<\frac{R}{2}$.
Taylor's formula with \eqref{eq:local-forward-bound}, followed by \eqref{eq:inverse-residual}, gives
\begin{align}
  \|\mathcal F(v_0+\chi_0^{-1}\eta)-\rho_0-\eta\|_Y
    &\leq \frac{1}{2}LK^2\|\eta\|_Y^2,\notag\\
  \|\mathcal F^{-1}(\rho_0+\eta)-v_0-\chi_0^{-1}\eta\|_X
    &\leq LK^3\|\eta\|_Y^2.\label{eq:linear-model-inversion}
\end{align}

\paragraph{An explicit radius for local $v$-representability.}
The estimate for $R_*$ in the proof of Theorem~\ref{thm:wellposed} depends on the constants $R_0$ and $L$ in~\eqref{eq:local-forward-bound}, whose existence follows from the continuity of $D^2\mathcal F$ and the openness of $\mathcal G_N(X)$.
We now obtain explicit choices of these constants by estimating the resolvent of $h_{v_0}$ and applying Cauchy's estimates.
Let $r_*$ and $\Gamma$ be as in the proof of Lemma~\ref{lem:gap-persistence}.
By Lemma~\ref{lem:sobolev-elliptic-estimates}, we can choose constants $a_X,c_Y,c_2>0$ such that on the complexified spaces
$$
  \|wu\|_X\leq a_X\|w\|_X\|u\|_Y,\quad
  \|fu\|_Y\leq c_Y\|f\|_Y\|u\|_Y,\quad
  \|u\|_2\leq c_2\|u\|_Y.
$$
Choose a real $L^2$-orthonormal basis $\{e_i\}_{i=1}^N$ of $\operatorname{Range}(P(v_0))$ and set
$$
  m:=\sup_{z\in\Gamma}\|(z-h_{v_0})^{-1}\|_{X_{\mathbb C}\to Y_{\mathbb C}},
  \quad D:=\frac{\operatorname{length}(\Gamma)}{\pi}\,a_Xm^2\max_i\|e_i\|_X.
$$
\begin{lemma}\label{lem:contour-bound}
Let
$$
  r:=\min\left\{r_*,\frac{1}{2a_Xm},
    \frac{\sqrt{1+\frac{1}{2N}}-1}{c_2D}\right\},
  \quad B:=2N^2c_Y\left(\max_i\|e_i\|_Y+Dr\right)^2.
$$
Then $B_X(v_0,r)\subset\mathcal G_N(X)$, and in \eqref{eq:local-forward-bound} one may take
$$
  R_0=\frac{r}{2},\quad L=\frac{25B}{r^2}.
$$
\end{lemma}

\begin{proof}
Let $v\in X_{\mathbb C}$ with $\|v-v_0\|_X<r$ and write $w=v-v_0$.
As in Lemma~\ref{lem:gap-persistence}, set $\mathcal R_0(z)=(z-h_{v_0})^{-1}$ and
$$
  \mathcal R(v)(z)=\mathcal R_0(z)(I-M_w\mathcal R_0(z))^{-1}.
$$
Since $\|M_w\mathcal R_0(z)\|_{X_{\mathbb C}\to X_{\mathbb C}}\leq a_Xmr\leq \frac{1}{2}$, the Neumann series in \eqref{eq:resolvent-factorization} gives, uniformly on $\Gamma$,
$$
  \|\mathcal R(v)(z)-\mathcal R_0(z)\|_{X_{\mathbb C}\to Y_{\mathbb C}}
  \leq 2a_Xm^2\|w\|_X.
$$
Thus the maps
$$
  f_i:B_{X_{\mathbb C}}(v_0,r)\to Y_{\mathbb C},\qquad
  f_i(v):=\frac{1}{2\pi\mathrm i}\int_\Gamma\mathcal R(v)(z)e_i\dd z
$$
are holomorphic and satisfy $f_i(v_0)=e_i$ and $\|f_i(v)-e_i\|_Y\leq D\|w\|_X$.

Suppose now that $v$ is real.
We show that $\Gamma$ encloses precisely the first $N$ eigenvalues of $h_v$ and that $f_i(v)=P(v)e_i$.
Set $v_t=v_0+tw$ for $0\leq t\leq1$.
For every $z\in\Gamma$, we have $\|tM_w\mathcal R_0(z)\|_{X_{\mathbb C}\to X_{\mathbb C}}\leq\frac{1}{2}$.
The factorization
$$
  z-h_{v_t}=(I-tM_w\mathcal R_0(z))(z-h_{v_0})
$$
therefore shows that $z-h_{v_t}:Y_{\mathbb C}\to X_{\mathbb C}$ is invertible.
If $z$ belonged to $\sigma(h_{v_t})$, it would be an eigenvalue since $h_{v_t}$ has compact resolvent by Lemma~\ref{lem:operator-domain}.
By Lemma~\ref{lem:weak-regularity}, a corresponding eigenfunction would belong to $Y_{\mathbb C}$, contradicting the injectivity of $z-h_{v_t}$.
Thus $\Gamma\cap\sigma(h_{v_t})=\varnothing$ for all $t\in[0,1]$.

Let $\widetilde P_t$ denote the Riesz projection of $h_{v_t}$ associated with $\Gamma$.
Since $Y_{\mathbb C}\hookrightarrow X_{\mathbb C}\cap L^2$, the two realizations of the resolvent agree on $Y_{\mathbb C}$ by uniqueness of weak solutions.
Consequently, for every $u\in Y_{\mathbb C}$,
$$
  \widetilde P_tu
  =\frac{1}{2\pi\mathrm i}\int_\Gamma (z-h_{v_t})^{-1}u\dd z
  =\frac{1}{2\pi\mathrm i}\int_\Gamma \mathcal R(v_t)(z)u\dd z.
$$
The Neumann series in \eqref{eq:resolvent-factorization} with $w$ replaced by $tw$ converges uniformly on $[0,1]\times\Gamma$ in $\mathcal L(X_{\mathbb C},Y_{\mathbb C})$.
It follows that $\widetilde P_t|_{Y_{\mathbb C}}$ depends continuously on $t$ in $\mathcal L(Y_{\mathbb C})$.

By Lemma~\ref{lem:weak-regularity}, the eigenfunctions spanning $\operatorname{Range}(\widetilde P_t)$ belong to $Y_{\mathbb C}$.
Since $\widetilde P_t$ acts as the identity on its range,
$$
  \operatorname{Range}\bigl(\widetilde P_t|_{Y_{\mathbb C}}\bigr)
  =\operatorname{Range}(\widetilde P_t).
$$
As in the proof of Lemma~\ref{lem:gap-persistence}, two projections whose difference has norm less than one have the same rank.
It follows that $\operatorname{rank}\widetilde P_t$ is locally constant in $t$, and hence
$$
  \operatorname{rank}\widetilde P_t
  =\operatorname{rank}\widetilde P_0=N,
  \quad 0\leq t\leq1.
$$

Since $r\leq r_*$, the choice of $\lambda_*$ in the proof of Lemma~\ref{lem:gap-persistence} gives $\lambda_*<b_*\leq\inf\sigma(h_{v_t})$.
By self-adjointness, the eigenvalues enclosed by $\Gamma$ are precisely those below $\mu$.
There are exactly $N$ such eigenvalues, counted with multiplicity, so
$$
  \eps_N(v_t)<\mu<\eps_{N+1}(v_t),
  \quad 0\leq t\leq1.
$$
Taking $t=1$, we obtain $v\in\mathcal G_N(X)$ and $\widetilde P_1=P(v)$.
Since $e_i\in Y$, the contour integral above gives $f_i(v)=P(v)e_i$.

To preserve holomorphic dependence on $v$, we extend the Gram matrix used in \eqref{eq:analytic-frame} by the complex bilinear formula $S_{ij}(v)=\int_{\mathcal M}f_i(v)f_j(v)$.
Since $\|f_i(v)-e_i\|_2\leq c_2Dr$, expanding each entry about $v_0$ gives
$$
  \|S(v)-I_N\|\leq N\bigl(2c_2Dr+(c_2Dr)^2\bigr)\leq\frac{1}{2}
$$
in the Euclidean operator norm, by the choice of $r$.
Thus $\|S(v)^{-1}\|\leq2$, and the holomorphic map $\widetilde{\mathcal F}:B_{X_{\mathbb C}}(v_0,r)\to Y_{\mathbb C}$ defined by
$$
  \widetilde{\mathcal F}(v):=\sum_{i,j=1}^N f_i(v)\bigl(S(v)^{-1}\bigr)_{ij}f_j(v)
$$
satisfies $\|\widetilde{\mathcal F}(v)\|_Y\leq 2N^2c_Y(\max_i\|e_i\|_Y+Dr)^2=B$.
For real $v$, the $f_i(v)$ form a basis of the occupied space.
Orthonormalizing them as in \eqref{eq:analytic-frame} and summing the squares gives $\widetilde{\mathcal F}(v)=\mathcal F(v)$.

Finally, take $v\in X_\diamond$ with $\|v-v_0\|_X\leq \frac{r}{2}$ and unit vectors $h_1,h_2\in X_\diamond$.
For $|z_1|,|z_2|\leq \frac{r}{5}$, we have $\|v+z_1h_1+z_2h_2-v_0\|_X\leq\frac{9r}{10}$.
Cauchy's estimate for the mixed derivative of $(z_1,z_2)\mapsto\widetilde{\mathcal F}(v+z_1h_1+z_2h_2)$ at the origin yields
$$
  \|D^2\mathcal F(v)[h_1,h_2]\|_Y\leq\frac{B}{\left(\frac{r}{5}\right)^2}=\frac{25B}{r^2}.\qedhere
$$
\end{proof}

Substituting the bounds from Lemma~\ref{lem:contour-bound} into the proof of Theorem~\ref{thm:wellposed} gives the admissible potential radius
$$
  R_*=\min\left\{R_0,\frac{1}{2KL}\right\}
      =\min\left\{\frac{r}{2},\frac{r^2}{50KB}\right\}.
$$
The corresponding density radius is
\begin{equation}\label{eq:representability-radius}
  r_\rho:=\frac{R_*}{2K}
  =\min\left\{\frac{r}{4K},\frac{r^2}{100K^2B}\right\}.
\end{equation}
Indeed, \eqref{eq:certified-density-ball} with $R=R_*$ gives
$$
  \rho_0+B_{Y_\diamond}(0,r_\rho)
  \subset\mathcal F\bigl(B_{X_\diamond}(v_0,R_*)\bigr).
$$
Thus every $\rho\in Y$ of mass $N$ with $\|\rho-\rho_0\|_Y<r_\rho$ is represented by a unique mean-zero gapped potential in $B_{X_\diamond}(v_0,R_*)$.

\subsection{Discontinuity of the inverse in weaker density norms}

The estimates above use the full $Y$-norm of the density.
Even on the set $W$ of exactly representable densities in Theorem~\ref{thm:wellposed}, a compact weakening of this norm destroys continuity of the inverse.

\begin{corollary}\label{cor:sharp-shift}
Let $J:Y_\diamond\to Z$ be a compact linear embedding into a normed space $Z$.
There exist $\rho_j\in W$ such that
$$
  \|J(\rho_j-\rho_0)\|_Z\longrightarrow0,\quad
  \inf_j\|\mathcal F^{-1}(\rho_j)-v_0\|_X>0.
$$
\end{corollary}

\begin{proof}
Since $Y_\diamond$ is infinite dimensional and $J$ is compact, $J$ cannot be bounded below.
Hence there exist $\eta_j\in Y_\diamond$ with $\|\eta_j\|_Y=1$ and $\|J\eta_j\|_Z\to0$.
Fix $0<\tau<cR$ and set $\rho_j=\rho_0+\tau\eta_j$.
By \eqref{eq:certified-density-ball}, $\rho_j\in W$, and \eqref{eq:rough-two-sided-stability} gives
$$
  \|J(\rho_j-\rho_0)\|_Z=\tau\|J\eta_j\|_Z\to0,\quad
  \|\mathcal F^{-1}(\rho_j)-v_0\|_X\geq\frac{\tau}{C}.\qedhere
$$
\end{proof}

For $Y=H^{s+2}$, one can take the nonconstant Laplace eigenfunctions from Section~\ref{sec:functional-setting}, normalized in $Y$.
For $j\geq1$ and any $\epsilon>0$,
$$
  \eta_j=(1+\nu_j)^{-\frac{s+2}{2}}\omega_j,\quad
  \|\eta_j\|_{H^{s+2}}=1,\quad
  \|\eta_j\|_{H^{s+2-\epsilon}}=(1+\nu_j)^{-\frac{\epsilon}{2}}\to0.
$$
Thus the inverse is discontinuous in every $H^{s+2-\epsilon}$ density norm.
For both pairs in \eqref{eq:space-pairs}, $Y\Subset C^0(\mathcal M)$, so the same conclusion holds in the uniform norm and in every $L^q$ norm with $1\leq q<\infty$.

Appendix~\ref{app:endpoints} shows how local well-posedness can fail when the regularity assumptions in \eqref{eq:space-pairs} are weakened.
At $s+2=\frac{d}{2}$, the range of $\mathcal F$ may fail to contain a neighborhood of the reference density in the fixed-mass affine space (Proposition~\ref{prop:endpoint-sobolev}).
At $p=\frac{d}{2}$, $\mathcal F$ may even fail to take values in $W^{2,p}$ (Proposition~\ref{prop:endpoint-lebesgue}).

\subsection{Local analyticity of the constrained-search kinetic energy}\label{subsec:kinetic}

We conclude with an application of the local inverse to the noninteracting kinetic energy.
For a normalized antisymmetric $\Psi\in H^1(\mathcal M^N)$ let
$$
\begin{aligned}
  \mathcal T[\Psi]&=\frac{1}{2}\sum_{j=1}^N\|\nabla_{x_j}\Psi\|_2^2,\\
  \rho_\Psi(x)&=N\int_{\mathcal M^{N-1}}|\Psi(x,x_2,\ldots,x_N)|^2\dd \operatorname{vol}_g^{\otimes(N-1)} .
\end{aligned}
$$
Here $\nabla_{x_j}$ denotes the Riemannian gradient in the $j$th variable.
Let $\gamma=\sum_k p_k(\Psi_k\otimes\Psi_k)$ be the spectral decomposition of an ensemble on $\mathcal H_N$, with $\{\Psi_k\}\subset H^1(\mathcal M^N)$ orthonormal in $\mathcal H_N$, $p_k>0$ and $\sum_k p_k=1$.
We require finite kinetic energy and set
$$ \mathcal T[\gamma]=\sum_k p_k\mathcal T[\Psi_k]<\infty,\quad \rho_\gamma=\sum_kp_k\rho_{\Psi_k}. $$
At fixed density, we minimize $\mathcal T$ separately over Slater determinants with $H^1$ orbitals, antisymmetric pure states, and ensembles~\cite{Lieb1983}.
For the one-dimensional Neumann problem, analyticity of the constrained-search functional was established in~\cite{CorsoLaestadius2025}.
The following local result holds in every dimension.

\begin{corollary}\label{prop:kinetic-energy}
Let $U$ and $W$ be as in Theorem~\ref{thm:wellposed}.
For every $\rho\in W$, all three infima are attained and coincide.
Their common value defines a real-analytic functional $T_s:W\to\mathbb R$.
Let $v[\cdot]:W\to U$ denote the local inverse of $\mathcal F$ and define $E_N:X\to\mathbb R$ by $E_N(v):=\sum_{j=1}^N\eps_j(v)$.
Then, for $\rho\in W$ and $\eta,\zeta\in Y_\diamond$,
\begin{align}
  T_s(\rho)&=E_N(v[\rho])-\int_{\mathcal M}v[\rho]\rho, \label{eq:kinetic-duality}\\
  DT_s(\rho)[\eta]&=-\int_{\mathcal M} v[\rho]\eta,\label{eq:Ts-first}\\
  D^2T_s(\rho)[\eta,\zeta] &=-\int_{\mathcal M}(\chi_{v[\rho]}^{-1}\eta)\zeta . \label{eq:Ts-second}
\end{align}
Here $\chi_v^{-1}$ denotes the inverse of $\chi_v|_{X_\diamond}:X_\diamond\to Y_\diamond$.
For each $\rho\in W$,
$$ D^2T_s(\rho)[\eta,\eta]>0\quad(\eta\ne0),\quad \inf_{\|\eta\|_Y=1,\ \eta\in Y_\diamond}D^2T_s(\rho)[\eta,\eta]=0 . $$
\end{corollary}

\begin{proof}
Fix $\rho\in W$ and let $v=v[\rho]$.
As shown in Section~\ref{sec:ks-map-regularity}, the occupied Slater determinant $\Psi_v$ is a normalized ground state of $H_N(v)$ with energy $E_N(v)$ and density $\rho$.
The variational principle~\cite[Theorem~XIII.2]{ReedSimon1978} therefore gives, for every normalized antisymmetric $\Psi\in H^1(\mathcal M^N)$,
$$ \mathcal T[\Psi]+\int_{\mathcal M}v\rho_\Psi \ge E_N(v)=\mathcal T[\Psi_v]+\int_{\mathcal M}v\rho . $$
For $\rho_\gamma=\rho$, Tonelli's theorem gives $\sum_kp_k\int_{\mathcal M}|v|\rho_{\Psi_k} =\int_{\mathcal M}|v|\rho\le\|v\|_1\|\rho\|_\infty<\infty$. Thus the same inequality holds after averaging over the ensemble. The determinant attains equality in the first two searches, and its rank-one density matrix does so in the third.
This proves \eqref{eq:kinetic-duality}.

For $\eta\in Y_\diamond$ sufficiently small, let $v'=v[\rho+\eta]$.
Using $\Psi_{v'}$ as a trial state for $H_N(v)$ and $\Psi_v$ for $H_N(v')$ gives
$$
  -\int_{\mathcal M}v\eta
  \leq T_s(\rho+\eta)-T_s(\rho)
  \leq -\int_{\mathcal M}v'\eta.
$$
Since $X\hookrightarrow L^1$ and $Y\hookrightarrow C^0$, the difference between the two bounds satisfies
$$
  \left|\int_{\mathcal M}(v-v')\eta\right|
  \leq\|v-v'\|_1\|\eta\|_\infty
  =O(\|\eta\|_Y^2)
$$
by \eqref{eq:local-stability}.
This proves \eqref{eq:Ts-first}.

Since $X\hookrightarrow L^1$ and $Y\hookrightarrow C^0$, the map
$$
  X\to Y_\diamond^*,\quad
  v\mapsto\left(\eta\mapsto-\int_{\mathcal M}v\eta\right)
$$
is bounded and linear.
By \eqref{eq:Ts-first}, $DT_s$ is the composition of this map with the real-analytic inverse $\mathcal F^{-1}:W\to U$ from Theorem~\ref{thm:wellposed}\textup{(i)}.
Hence $DT_s:W\to Y_\diamond^*$ is real analytic.
For sufficiently small $h\in Y_\diamond$, the segment $\{\rho+th:0\leq t\leq1\}$ lies in $W$, and
$$
  T_s(\rho+h)-T_s(\rho)
  =\int_0^1 DT_s(\rho+th)[h]\dd t.
$$
The power series of $DT_s$ about $\rho$ converges in $Y_\diamond^*$ uniformly on a sufficiently small ball centered at $\rho$.
Integrating this series term by term yields a convergent power series in $h$ for $T_s(\rho+h)$.
Thus $T_s$ is real analytic on $W$.

To compute the second derivative, we differentiate the identity $\mathcal F(v[\rho])=\rho$ with respect to $\rho$.
Since $\chi_v|_{X_\diamond}:X_\diamond\xrightarrow{\sim}Y_\diamond$, we obtain
$$
  D(\mathcal F^{-1})(\rho)
  =\bigl(D\mathcal F(v)|_{X_\diamond}\bigr)^{-1}
  =\chi_v^{-1}:Y_\diamond\to X_\diamond.
$$
We now apply \eqref{eq:Ts-first} to $\zeta$ and differentiate with respect to $\rho$ in the direction $\eta$ to obtain \eqref{eq:Ts-second}.

For $0\ne\eta\in Y_\diamond$, $w=\chi_v^{-1}\eta$ is nonzero and has zero mean.
By Theorem~\ref{thm:structure}\textup{(i)},
$$
  D^2T_s(\rho)[\eta,\eta]=-\int_{\mathcal M}w\,\chi_vw>0.
$$
As in the proof of Corollary~\ref{cor:sharp-shift}, the compact embedding $Y_\diamond\Subset C^0$ gives unit vectors $\eta_j\in Y_\diamond$ with $\|\eta_j\|_\infty\to0$.
Since $\chi_v^{-1}:Y_\diamond\to X_\diamond$ is bounded and $X\hookrightarrow L^1$,
$$
  0<D^2T_s(\rho)[\eta_j,\eta_j]
  \leq\|\chi_v^{-1}\eta_j\|_1\|\eta_j\|_\infty\longrightarrow0.\qedhere
$$
\end{proof}

\section{Approximation by KS densities from smooth gapped potentials} \label{app:approx}\label{sec:approximation}

The main step in the proof of Theorem~\ref{thm:approx} is to approximate an arbitrary density $\rho\in\mathcal P_N^q$ in $L^q$ by the ground-state density of a smooth potential with a positive Fermi gap.
For every $N\geq1$, the construction proceeds in three steps, corresponding to the three terms in the estimate
$$
  \|\rho-\rho_{V_K}\|_q
  \leq \|\rho-\widetilde\rho\|_q
  +\|\widetilde\rho-\sigma\|_q
  +\|\sigma-\rho_{V_K}\|_q.
$$

First, we use the heat semigroup to approximate $\rho$ by a smooth, strictly positive density $\widetilde\rho$ of the same mass.
Second, we approximate $\widetilde\rho$ by the density $\sigma$ of $N$ independent Dirichlet wells, each carrying one particle.
Finally, we introduce a potential barrier outside the wells to construct a single smooth potential $V_K$ on $\mathcal M$.
As $K\to\infty$, the density $\rho_{V_K}$ converges to $\sigma$ in $L^q$, and the Fermi gap is positive for all sufficiently large $K$.

\subsection{Approximation by the heat semigroup}

The following lemma reduces the problem to the approximation of smooth, strictly positive densities of mass $N$.

\begin{lemma}[Heat semigroup]\label{lem:approx-heat}
For $1\le q<\infty$, let $S_t:=e^{\frac{t\Delta_g}{2}}:L^q(\mathcal M)\to L^q(\mathcal M)$ be the heat semigroup.
For every $f\in L^q(\mathcal M)$, the function $u(t)=S_tf\in C^\infty(\mathcal M)$ solves $\partial_t u=\frac{1}{2}\Delta_g u$ for $t>0$ and satisfies
$$
  \|S_tf\|_q\leq\|f\|_q\quad(t>0),\quad
  \lim_{t\downarrow0}\|S_tf-f\|_q=0.
$$
If $\rho\in\mathcal P_N^q$, then for every $t>0$,
$$
  S_t\rho\in C^\infty(\mathcal M),\quad S_t\rho>0,\quad
  \int_{\mathcal M}S_t\rho=N.
$$
\end{lemma}

\begin{proof}
Since $\mathcal M$ is closed and connected, the heat kernel of $S_t$ is smooth, symmetric and strictly positive for $t>0$~\cite[Section~3]{BaerPfaeffle}.
The heat kernel representation gives a smooth solution for $t>0$, which is strictly positive whenever $f\geq0$ and $f\not\equiv0$.
Since $S_t1=1$, symmetry gives $\int_{\mathcal M}S_th=\int_{\mathcal M}h$ for every $h\in L^1(\mathcal M)$.
In particular, for $\rho\in\mathcal P_N^q$, the function $S_t\rho$ is smooth, strictly positive and has mass $N$.

By Jensen's inequality, $|S_tf|^q\leq S_t(|f|^q)$, so integration yields $\|S_tf\|_q\leq\|f\|_q$.
For $\varphi\in C^\infty(\mathcal M)$, the heat equation gives
$$
  S_t\varphi-\varphi=\frac{1}{2}\int_0^t S_s(\Delta_g\varphi)\dd s.
$$
Hence
$$
  \|S_tf-f\|_q
  \leq 2\|f-\varphi\|_q+\|S_t\varphi-\varphi\|_q
  \leq 2\|f-\varphi\|_q+\frac{t}{2}\|\Delta_g\varphi\|_q.
$$
Taking the limit superior as $t\downarrow0$ and using the density of $C^\infty(\mathcal M)$ in $L^q(\mathcal M)$ proves the convergence.
\end{proof}

By Lemma~\ref{lem:approx-heat}, we can make the first error term $\|\rho-\widetilde\rho\|_q$ arbitrarily small by taking $\widetilde\rho=S_t\rho$ with $t>0$ sufficiently small.

\subsection{Approximation by Dirichlet wells}

Fix $N\geq1$ and $1\leq q<\infty$.
Throughout this subsection, let $\widetilde\rho\in C^\infty(\mathcal M)$ be strictly positive and satisfy $\int_{\mathcal M}\widetilde\rho=N$.
We denote by $\mu$ the measure on $\mathcal M$ defined by $\mu(E):=\int_E\widetilde\rho$.

To approximate $\widetilde\rho$ by the density of $N$ independent Dirichlet wells, we first choose $N$ smooth domains with pairwise disjoint closures, each carrying nearly one unit of mass.
We then construct one normalized ground state on each domain.
Extending these ground states by zero gives an orthonormal family in $L^2(\mathcal M)$ since their supports are disjoint.

\begin{lemma}\label{lem:approx-partition}
For every $0<\delta<1$, there exist connected smooth domains $\Omega_1,\ldots,\Omega_N$ with nonempty boundaries and pairwise disjoint closures such that
$$ 1-\delta<m_i:=\mu(\Omega_i)\le1,\quad 1\le i\le N . $$
Set $\Omega:=\bigcup_{i=1}^N\Omega_i$.
The density $\widetilde\rho_\Omega:=\sum_{i=1}^N m_i^{-1}\widetilde\rho\,\boldsymbol 1_{\Omega_i}$ satisfies
\begin{equation}\label{eq:approx-discarded-mass}
  \|\widetilde\rho_\Omega-\widetilde\rho\|_q^q \le \left(\frac{\delta}{1-\delta}\right)^q\|\widetilde\rho\|_q^q +N\delta\,\|\widetilde\rho\|_\infty^{q-1}.
\end{equation}
\end{lemma}

\begin{proof}
Fix $o\in\mathcal M$ and identify $T_o\mathcal M$ with $\mathbb R^d$ by an orthonormal basis. By \cite[Theorems~10.33--10.34]{LeeRiem}, there is a bounded star-shaped open set $D$ about the origin such that
$$ \exp_o:D\xrightarrow{\ \simeq\ }\mathcal M\setminus\operatorname{Cut}(o), \quad \mu(\operatorname{Cut}(o))=0 . $$
The pullback measure $\widetilde\mu:=(\exp_o)^*\mu$ has a smooth positive density on $D$ and satisfies $\widetilde\mu(D)=N$.

For $d=1$ take $\theta(x)=x$ and $(\alpha,\beta)=D$. For $d\ge2$ take $\theta(x)=\arg(x_1+\mathrm i x_2)\in(0,2\pi)$ and $(\alpha,\beta)=(0,2\pi)$, omitting the null set $\{x_2=0,\ x_1\ge0\}$. Every level of $\theta$ has measure zero and every nonempty open subinterval of $(\alpha,\beta)$ has preimage of positive measure.
For $d\ge2$ the latter follows by restricting to a ball about zero in $D$. Thus
$$ B(t)=\widetilde\mu\{x\in D:\alpha<\theta(x)<t\},\quad B(\alpha)=0,\quad B(\beta)=N $$
is continuous and strictly increasing.
Set $t_i=B^{-1}(i)$ for $0\le i\le N$, so that $t_0=\alpha$ and $t_N=\beta$.
For $1\le i\le N$, put
$$ D_i=\{x\in D:t_{i-1}<\theta(x)<t_i\},\quad U_i=\exp_o(D_i),\quad \mu(U_i)=B(t_i)-B(t_{i-1})=1 . $$
The $D_i$ are intervals for $d=1$. For $d\ge2$, radial paths in $D_i$ join each point to a sphere of fixed small radius contained in $D$. The allowed directions on this sphere form a connected set, parametrized by
$$ (\theta,z)\longmapsto \big(\sqrt{1-|z|^2}\cos\theta,\sqrt{1-|z|^2}\sin\theta,z\big), \quad t_{i-1}<\theta<t_i,\quad z\in B^{d-2}(0,1), $$
with $B^0(0,1)=\{0\}$. Hence the $\{U_i\}$ are connected, open and disjoint.

By inner regularity, we can choose compact $K_i\subset U_i$ with $\mu(K_i)>1-\delta$. Cover $K_i$ by finitely many coordinate balls with closures in $U_i$ and join their centers by paths in $U_i$. The union of the closed balls and paths is a connected compact set $L_i\subset U_i$. Choose $\zeta_i\in C_c^\infty(U_i)$ equal to one near $L_i$.
By Sard's theorem, choose a regular value $c_i\in(0,1)$ of $\zeta_i$ and let $\Omega_i$ be the component of $\{\zeta_i>c_i\}$ containing $L_i$.
The regular level set theorem gives a smooth boundary, and the inclusions $K_i\subset\Omega_i\Subset U_i$ yield the mass bounds and separation illustrated in Figure~\ref{fig:mass-partition}.
Since $U_i$ is diffeomorphic to the noncompact open set $D_i$, it is a proper subset of $\mathcal M$.
Thus $\partial\Omega_i\ne\varnothing$ by connectedness of $\mathcal M$.

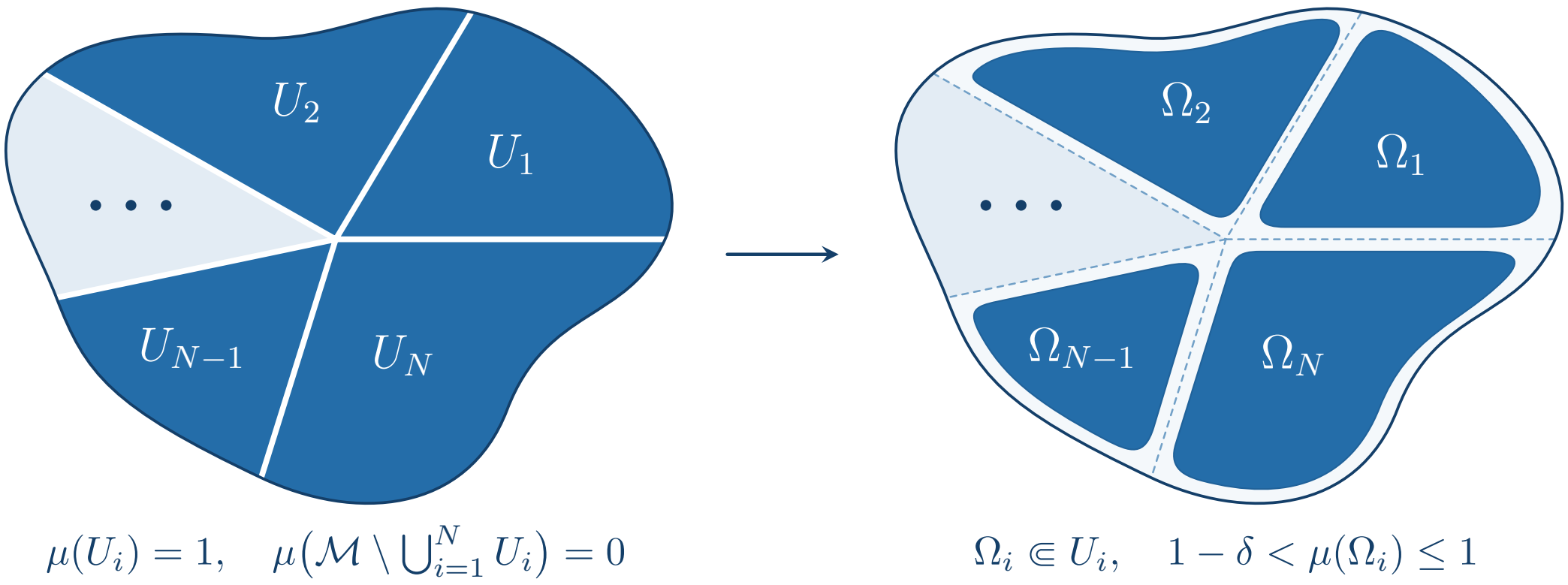
\begin{figure}[!htb]
\centering
\begin{tikzpicture}[x=.98cm,y=.83cm,line cap=round,line join=round,
    font=\small,>=stealth]
  \definecolor{wellblue}{HTML}{246DA9}
  \definecolor{welledge}{HTML}{143F69}
  \tikzset{
    well/.style={fill=wellblue,draw=wellblue!77!welledge,line width=.40pt},
    rim/.style={draw=welledge,line width=.70pt},
    labeltext/.style={text=white,font=\large,inner sep=0pt},
    mass/.style={text=welledge,anchor=base,font=\small,inner sep=0pt}
  }
  \def\welloutline{(2.96,0)
    .. controls (3.29,.86) and (2.27,2.14) .. (1.22,2.41)
    .. controls (.53,2.59) and (-.01,2.06) .. (-.77,2.14)
    .. controls (-1.53,2.22) and (-2.21,2.20) .. (-2.63,1.76)
    .. controls (-3.32,1.04) and (-2.77,.18) .. (-2.51,-.62)
    .. controls (-2.25,-1.42) and (-2.03,-1.77) .. (-.67,-2.53)
    .. controls (.17,-3.00) and (1.18,-2.92) .. (1.54,-1.81)
    .. controls (1.90,-.70) and (2.62,-.89) .. (2.96,0) -- cycle}
  \def\wellcuts{(2.96,0)--(0,0)--(1.22,2.41) (-2.63,1.76)--(0,0)--(-.67,-2.53) (0,0)--(-2.51,-.62)}
  \def\omittedsectors{(0,0)--(-2.63,1.76)
    .. controls (-3.32,1.04) and (-2.77,.18) .. (-2.51,-.62) -- cycle}
  \newcommand{\welllabels}[1]{%
    \foreach \i/\x/\y in {1/1.58/.90,2/-.35/1.45,N-1/-1.29/-1.17,N/.61/-1.23}
      \node[labeltext] at (\x,\y) {$#1_{\i}$};
    \node[text=welledge,font=\LARGE\boldmath,inner sep=0pt] at (-1.78,.35) {$\cdots$};}
  \fill[wellblue] \welloutline;
  \fill[wellblue!13] \omittedsectors;
  \draw[white,line width=1.45pt] \wellcuts;
  \draw[rim] \welloutline;
  \welllabels{U}
  \node[mass] at (0,-3.45) {$\mu(U_i)=1,\quad \mu\bigl(\mathcal M\setminus\bigcup_{i=1}^N U_i\bigr)=0$};
  \draw[->,welledge,line width=.85pt] (3.52,-.16)--(4.52,-.16);
  \begin{scope}[shift={(8,0)}]
    \fill[wellblue!5] \welloutline;
    \fill[wellblue!13] \omittedsectors;
    \draw[wellblue!65,dash pattern=on 1.5pt off 1.5pt,line width=.48pt] \wellcuts;
    \draw[rim] \welloutline;
    \path[well] (.53,.13)
      .. controls (.33,.13) and (.26,.21) .. (.35,.39) -- (1.17,2.01)
      .. controls (1.31,2.29) and (1.43,2.25) .. (1.70,2.07)
      .. controls (2.30,1.67) and (2.87,.86) .. (2.82,.45)
      .. controls (2.79,.20) and (2.64,.13) .. (2.33,.13) -- cycle;
    \path[well] (-.20,.30)
      .. controls (-.05,.20) and (.04,.21) .. (.15,.42) -- (.95,2.00)
      .. controls (1.11,2.32) and (.99,2.39) .. (.60,2.29)
      .. controls (.08,2.16) and (-.22,1.92) .. (-.92,2.00)
      .. controls (-1.62,2.08) and (-2.03,1.98) .. (-2.21,1.82)
      .. controls (-2.35,1.70) and (-2.24,1.66) .. (-2.02,1.51) -- cycle;
    \path[well] (-.26,-.47)
      .. controls (-.21,-.26) and (-.32,-.23) .. (-.53,-.28) -- (-2.05,-.66)
      .. controls (-2.26,-.71) and (-2.32,-.76) .. (-2.21,-1.00)
      .. controls (-2.01,-1.44) and (-1.71,-1.73) .. (-1.09,-2.12)
      .. controls (-.85,-2.27) and (-.73,-2.30) .. (-.65,-2.00) -- cycle;
    \path[well] (.31,-.13)
      .. controls (.10,-.13) and (.07,-.20) .. (.01,-.42) -- (-.45,-2.17)
      .. controls (-.51,-2.40) and (-.41,-2.50) .. (-.22,-2.56)
      .. controls (.55,-2.80) and (1.12,-2.57) .. (1.38,-1.79)
      .. controls (1.64,-1.01) and (2.10,-.90) .. (2.50,-.43)
      .. controls (2.67,-.23) and (2.62,-.13) .. (2.29,-.13) -- cycle;
    \welllabels{\Omega}
    \node[mass] at (0,-3.45) {$\Omega_i\Subset U_i,\quad 1-\delta<\mu(\Omega_i)\leq 1$};
  \end{scope}
\end{tikzpicture}
\caption{Equal-mass regions $U_i$ (left) and smooth subdomains $\Omega_i$ (right), shown in normal coordinates.}\label{fig:mass-partition}
\end{figure}

Since $\mu(\mathcal M\setminus\Omega)=\sum_{i=1}^N(1-m_i)$, we obtain
$$
\begin{aligned}
  \|\widetilde\rho_\Omega-\widetilde\rho\|_q^q &=\sum_i\left(\frac{1-m_i}{m_i}\right)^q\int_{\Omega_i}\widetilde\rho^q +\int_{\mathcal M\setminus\Omega}\widetilde\rho^q\\
  &\le \left(\frac{\delta}{1-\delta}\right)^q\|\widetilde\rho\|_q^q +\|\widetilde\rho\|_\infty^{q-1}\sum_i(1-m_i),
\end{aligned}
$$
which proves \eqref{eq:approx-discarded-mass}.
\end{proof}

We next modify $\sqrt{\frac{\widetilde\rho}{m_i}}$ near each boundary. The choice of the boundary profile ensures that division by the orbital gives a smooth potential up to the boundary.

\begin{lemma}\label{lem:approx-separated}
For any $\eta>0$, one can choose domains as in Lemma~\ref{lem:approx-partition} and real functions $a_i,u_i\in C^\infty(\overline{\Omega_i})$ such that the Dirichlet operator $A_i=-\frac{1}{2}\Delta_g+a_i$ on $L^2(\Omega_i)$, with domain $D(A_i)=H^2(\Omega_i)\cap H_0^1(\Omega_i)$, satisfies
$$ A_i u_i=0,\quad u_i>0\ \text{in }\Omega_i,\quad \|u_i\|_2=1,\quad \eps_1(A_i)=0<\eps_2(A_i). $$
Each $a_i$ is constant in a collar of $\partial\Omega_i$.
Let $J_i:L^r(\Omega_i)\to L^r(\mathcal M)$, $1\leq r\leq\infty$, denote extension by zero, which also maps $H_0^1(\Omega_i)$ into $H^1(\mathcal M)$. Then
\begin{equation*}
  \sigma=\sum_{i=1}^N |J_i u_i|^2,\quad \|\sigma-\widetilde\rho\|_q<\eta .
\end{equation*}
\end{lemma}

\begin{proof}
Choose $\delta$ in \eqref{eq:approx-discarded-mass} so that $\|\widetilde\rho_\Omega-\widetilde\rho\|_q<\frac{\eta}{2}$.
On $\Omega_i$ set $h_i=\sqrt{\frac{\widetilde\rho}{m_i}}$.
Then $\|h_i\|_{L^2(\Omega_i)}=1$ and $\widetilde\rho_\Omega=\sum_{i=1}^N|J_i h_i|^2$.
Let $e_i$ be the normalized positive Dirichlet ground state of $-\frac{1}{2}\Delta_g$ with eigenvalue $\alpha_i$.
Such a ground state exists and is unique by connectedness and the strong maximum principle~\cite[Theorem~8.38]{GilbargTrudinger2001}.
Applying elliptic boundary regularity in local coordinates~\cite[Section~6.3.2]{Evans2010} gives $e_i\in C^\infty(\overline{\Omega_i})$.
Take cutoffs $0\le\zeta_{i,n}\le1$ in $C_c^\infty(\Omega_i)$ tending pointwise to one, and set
$$ f_{i,n}=\zeta_{i,n}h_i+n^{-1}e_i,\quad u_{i,n}=\frac{f_{i,n}}{\|f_{i,n}\|_2} . $$
Dominated convergence and $L^{2q}(\Omega_i)\hookrightarrow L^2(\Omega_i)$ give $f_{i,n}\to h_i$ in $L^{2q}$ and $\|f_{i,n}\|_2\to\|h_i\|_2=1$. It follows that $u_{i,n}\to h_i$ in $L^{2q}$, whence
$$ \|u_{i,n}^2-h_i^2\|_q \le(\|u_{i,n}\|_{2q}+\|h_i\|_{2q})\|u_{i,n}-h_i\|_{2q} \longrightarrow0 . $$
Fix $n$ so that all these errors are less than $\frac{\eta}{2N}$, and put $u_i=u_{i,n}$. Since $u_i>0$ in $\Omega_i$ and $u_i$ is proportional to $e_i$ near $\partial\Omega_i$, the potential
$$ a_i=\frac{\Delta_g u_i}{2u_i}\quad\text{in }\Omega_i,\quad a_i=-\alpha_i\quad\text{near }\partial\Omega_i $$
extends smoothly to $\overline{\Omega_i}$.
We have $A_i u_i=0$ and $u_i|_{\partial\Omega_i}=0$.
As above, the first Dirichlet eigenvalue of $A_i$ is simple and admits a strictly positive eigenfunction.
Its inner product with $u_i$ is positive, so orthogonality gives $\eps_1(A_i)=0$. Finally,
$$ \|\sigma-\widetilde\rho\|_q \le\sum_i\|u_i^2-h_i^2\|_{L^q(\Omega_i)}+\|\widetilde\rho_\Omega-\widetilde\rho\|_q<\eta . \qedhere $$
\end{proof}

\subsection{Approximation via a smooth potential barrier}

The preceding construction yields $N$ orthonormal orbitals on $\mathcal M$ by extending the Dirichlet ground states by zero.
It remains to approximate their total density $\sigma$ by the ground-state density of a single smooth potential on $\mathcal M$ with a positive Fermi gap.
To this end, we introduce a potential barrier outside the wells and study the limit as the barrier height tends to infinity.

Fix the wells from Lemma~\ref{lem:approx-separated} and put $F=\bigcup_i\overline{\Omega_i}$. Extend each $a_i$ across the boundary by its collar value.
Multiplying these extensions by smooth cutoffs equal to one on $\overline{\Omega_i}$ with pairwise disjoint supports and summing gives $a\in C^\infty(\mathcal M)$ with $a|_{\Omega_i}=a_i$. Choose $b\in C^\infty(\mathcal M)$ with $b\ge0$ and $b^{-1}(0)=F$.
Indeed, for nonnegative $\beta_m\in C_c^\infty(\mathcal M\setminus F)$ whose positivity sets cover the complement of $F$, the series
$$ b=\sum_{m\ge1}\frac{2^{-m}\beta_m}{1+\|\beta_m\|_{C^m}} $$
converges in every $C^k$ norm and has this property. For $K\ge0$ define
$$ V_K=a+Kb,\quad h_K=h_{V_K},\quad \mathfrak a_K[f]=\frac{1}{2}\|\nabla_g f\|_2^2+\int_{\mathcal M}V_K|f|^2, \quad f\in H^1(\mathcal M). $$
In particular, $V_K\ge-C_0$ with $C_0=\max\{0,-\min a\}$ independent of $K$.
Let $A_D=\bigoplus_{i=1}^N A_i$ act on $\mathcal H_D:=\bigoplus_{i=1}^N L^2(\Omega_i)$.
By extension by zero, we identify $\mathcal H_D$ with a closed subspace of $L^2(\mathcal M)$.
Writing $\eps_j^D=\eps_j(A_D)$, we have
$$ \eps_j^D=0\quad(1\le j\le N),\quad \eps_{N+1}^D=\nu:=\min_{1\le i\le N}\eps_2(A_i)>0. $$

\begin{lemma}\label{lem:approx-projection}
As $K\to\infty$, $\eps_j(h_K)\uparrow\eps_j^D$ for $1\le j\le N+1$. In particular, for all sufficiently large $K$,
\begin{equation}\label{eq:approx-barrier-gap}
  \eps_N(h_K)\le0<\frac{\nu}{2}<\eps_{N+1}(h_K).
\end{equation}
Let $P_D$ be the orthogonal projection in $L^2(\mathcal M)$ onto $\operatorname{span}\{J_i u_i:1\le i\le N\}$.
Then $P_K=\boldsymbol 1_{(-\infty,\frac{\nu}{2})}(h_K)$ converges to $P_D$ in the trace norm $\|\cdot\|_{\mathfrak S_1}$, where $\mathfrak S_1$ denotes the space of trace-class operators on $L^2(\mathcal M)$.
\end{lemma}

\begin{proof}
Under this identification, the form domain of $A_D$ is
$$ \mathcal Q_D=\bigoplus_i J_i H^1_0(\Omega_i) =\{f\in H^1(\mathcal M): f=0\ \text{a.e. on }\mathcal M\setminus F\}. $$
The forward inclusion follows by approximation with test functions.
Conversely, let $f\in H^1(\mathcal M)$ vanish almost everywhere on $\mathcal M\setminus F$.
By smooth approximation in $H^1(\mathcal M)$ and continuity of the trace maps, the interior and exterior traces of $f$ agree on each $\partial\Omega_i$.
The exterior trace vanishes, so the trace theorem in local coordinates~\cite[Section~5.5, Theorems~1 and~2]{Evans2010} gives $f|_{\Omega_i}\in\ker\operatorname{Tr}_{\partial\Omega_i}=H^1_0(\Omega_i)$.
On $\mathcal Q_D$ the forms $\mathfrak a_K$  coincide with the Dirichlet form $\mathfrak a_D$ of $A_D$.

Since $b\ge0$, the min--max principle for quadratic forms~\cite[Theorem~XIII.2]{ReedSimon1978} gives, for $0\le K\le L$,
$$ \eps_j(h_K)\le\eps_j(h_L) \le \min_{\substack{S\subset\mathcal Q_D\\\dim S=j}} \max_{\substack{f\in S\\\|f\|_2=1}}\mathfrak a_D[f]=\eps_j^D . $$
Set $\ell_j=\lim_{K\to\infty}\eps_j(h_K)$. Given any sequence $\{K_m\}$ with $K_m\to\infty$, choose orthonormal eigenfunctions $\psi_{i,m}$ for the first $N+1$ eigenvalues of $h_{K_m}$. Then
$$ \frac{1}{2}\|\nabla_g\psi_{i,m}\|_2^2+K_m\int_{\mathcal M}b|\psi_{i,m}|^2 =\eps_i(h_{K_m})-\int_{\mathcal M}a|\psi_{i,m}|^2\le\nu+C_0 . $$
By compactness we may pass to a common subsequence such that
$$ \psi_{i,m}\rightharpoonup\psi_i\ \text{in }H^1,\quad \psi_{i,m}\to\psi_i\ \text{in }L^2,\quad \int_{\mathcal M}b|\psi_i|^2=\lim_m\int_{\mathcal M}b|\psi_{i,m}|^2=0 . $$
Thus $\psi_1,\ldots,\psi_{N+1}$ are orthonormal and belong to $\mathcal Q_D$. For $j\le N+1$ and $c\in\mathbb C^j$, set $f_m=\sum_{i=1}^j c_i\psi_{i,m}$ and $f=\sum_{i=1}^j c_i\psi_i$. Weak lower semicontinuity and $a\in L^\infty$ give
\begin{equation}\label{eq:approx-limit-space}
  \begin{aligned}
    \mathfrak a_D[f] &\le\liminf_m\left(\frac{1}{2}\|\nabla_g f_m\|_2^2+\int_{\mathcal M}a|f_m|^2\right) \le\liminf_m\mathfrak a_{K_m}[f_m]\\
    &=\lim_m\sum_{i=1}^j|c_i|^2\eps_i(h_{K_m}) =\sum_{i=1}^j|c_i|^2\ell_i\le\ell_j\|f\|_2^2 .
  \end{aligned}
\end{equation}
Min--max on $\operatorname{span}\{\psi_i:i\le j\}$ yields $\eps_j^D\le\ell_j$, proving equality and \eqref{eq:approx-barrier-gap}.

For $j=N$, \eqref{eq:approx-limit-space} gives $0\le\mathfrak a_D[f]\le0$. Hence the first $N$ limits span $\ker A_D$ after zero extension. Using $\|u\otimes v\|_{\mathfrak S_1}=\|u\|_2\|v\|_2$, we obtain
$$
\begin{aligned}
  \|P_{K_m}-P_D\|_{\mathfrak S_1} &\le\sum_{i=1}^N\big\|(\psi_{i,m}-\psi_i)\otimes\psi_{i,m} +\psi_i\otimes(\psi_{i,m}-\psi_i)\big\|_{\mathfrak S_1}\\
  &\le 2\sum_{i=1}^N\|\psi_{i,m}-\psi_i\|_2\longrightarrow0 .
\end{aligned}
$$
Every sequence $\{K_m\}$ tending to infinity admits such a subsequence with the same limit $P_D$. This proves the asserted convergence.
\end{proof}

\begin{lemma}\label{lem:approx-density}
For the fixed wells in Lemma~\ref{lem:approx-separated}, $\rho_{V_K}\to\sigma$ in $L^q(\mathcal M)$ for every $1\le q<\infty$.
\end{lemma}
\begin{proof}
For $K$ satisfying \eqref{eq:approx-barrier-gap}, trace duality gives
$$
\begin{aligned}
  \|\rho_{V_K}-\sigma\|_1 &=\sup_{\|s\|_\infty\le1}\left|\int_{\mathcal M}s(\rho_{V_K}-\sigma)\right| =\sup_{\|s\|_\infty\le1}|\operatorname{Tr}(M_s(P_K-P_D))|\\
  &\le\|P_K-P_D\|_{\mathfrak S_1}\longrightarrow0 .
\end{aligned}
$$
To obtain a bound independent of $K$, we use the heat semigroup $S_t$ from Lemma~\ref{lem:approx-heat}.
Let $B_s$ denote Brownian motion with generator $\frac{1}{2}\Delta_g$.
Since $V_K\ge-C_0$, the Feynman--Kac formula~\cite[Theorem~6.2]{BaerPfaeffle} applied to $e^{-th_K}=e^{\frac{t}{2}(\Delta_g-2V_K)}$ gives
$$ |e^{-th_K}f(x)| \le\mathbb E_x\!\left[ e^{-\int_0^t V_K(B_s)\dd s}|f(B_t)|\right] \le e^{tC_0}S_t|f|(x). $$
The smooth heat kernel on $\mathcal M$ gives $C_H=\|S_1\|_{L^2\to L^\infty}<\infty$. For any normalized occupied eigenfunction $\psi_i$ with eigenvalue $\eps_i\le0$,
$$ \|\psi_i\|_\infty=e^{\eps_i}\|e^{-h_K}\psi_i\|_\infty \le e^{C_0}C_H,\quad \|\rho_{V_K}\|_\infty\le Ne^{2C_0}C_H^2 . $$
Consequently,
$$ \|\rho_{V_K}-\sigma\|_q^q \le(Ne^{2C_0}C_H^2+\|\sigma\|_\infty)^{q-1} \|\rho_{V_K}-\sigma\|_1\longrightarrow0 . \qedhere $$
\end{proof}

\subsection{Proof of the closure theorem}

We now combine the three approximation steps to prove Theorem~\ref{thm:approx}.

\begin{proof}[Proof of Theorem~\ref{thm:approx}]
The set $\mathcal P_N^q$ is closed in $L^q$. Indeed, let $\rho_n\in\mathcal P_N^q$ converge to $\rho$ in $L^q$. Writing $\rho_-:=\max\{-\rho,0\}$ for the negative part of $\rho$, we have
$$ \|\rho_-\|_q\le\|\rho-\rho_n\|_q,\quad \left|\int_{\mathcal M}\rho-N\right| \le|\mathcal M|^{1-\frac{1}{q}}\|\rho-\rho_n\|_q . $$
This proves one inclusion in \eqref{eq:global-closure}.

Conversely, take $\rho\in\mathcal P_N^q$ and $\epsilon>0$.
By Lemma~\ref{lem:approx-heat}, we can choose $t>0$ such that
$$ \widetilde\rho:=S_t\rho\in C^\infty(\mathcal M),\quad \widetilde\rho>0,\quad \int_{\mathcal M}\widetilde\rho=N,\quad \|\widetilde\rho-\rho\|_q<\frac{\epsilon}{3} . $$
Applying Lemma~\ref{lem:approx-separated} to $\widetilde\rho$ with $\eta=\frac{\epsilon}{3}$, we obtain Dirichlet wells whose total density $\sigma$ satisfies $\|\widetilde\rho-\sigma\|_q<\frac{\epsilon}{3}$.
With the wells fixed, Lemmas~\ref{lem:approx-projection} and~\ref{lem:approx-density} imply that for all sufficiently large $K$, the potential $V_K$ has a positive Fermi gap and $\|\sigma-\rho_{V_K}\|_q<\frac{\epsilon}{3}$.
It follows that
$$
  \|\rho-\rho_{V_K}\|_q
  \leq \|\rho-\widetilde\rho\|_q
  +\|\widetilde\rho-\sigma\|_q
  +\|\sigma-\rho_{V_K}\|_q<\epsilon.
$$
Finally, set $v=(I-\Pi_{\rm c})V_K$.
Subtracting the mean of $V_K$ leaves both the density and the Fermi gap unchanged.
Thus $\rho_v=\rho_{V_K}\in\mathcal D_N^{\mathrm{\infty,gap}}$, which proves \eqref{eq:global-closure}.
For every smooth gapped potential $v$, the ground-state eigenspace of $H_N(v)$ is the one-dimensional space $\bigwedge^N\operatorname{Range}(P(v))$ by Section~\ref{sec:ks-map-regularity}, which proves the uniqueness assertion.
\end{proof}

\begin{remark}[The $L^\infty$ case]
The closure identity \eqref{eq:global-closure} fails for $q=\infty$.
Writing $\mathcal P_N^\infty$ for the set in \eqref{eq:target-densities} with $q=\infty$, we have
$$
  \overline{\mathcal D_N^{\mathrm{\infty,gap}}}^{\,L^\infty(\mathcal M)}
  \subseteq \mathcal P_N^\infty\cap C^0(\mathcal M)
  \subsetneq \mathcal P_N^\infty.
$$
Indeed, every density in $\mathcal D_N^{\mathrm{\infty,gap}}$ has a continuous representative by Theorem~\ref{thm:regularity}\textup{(i)}.
Since every nonempty open subset of $\mathcal M$ has positive volume, the $L^\infty$ norm of a continuous function equals its supremum norm.
Thus $C^0(\mathcal M)$ is closed in $L^\infty(\mathcal M)$, and uniform limits preserve nonnegativity and mass.

To see that the second inclusion is strict, let $E$ be a geodesic ball of radius smaller than the injectivity radius of $\mathcal M$.
Set
$$
  \rho_E:=c\boldsymbol 1_E,\quad c:=\frac{N}{\operatorname{Vol}_g(E)}.
$$
Then $\rho_E\in\mathcal P_N^\infty$.
For $f\in C^0(\mathcal M)$, let $a:=\|\rho_E-f\|_\infty$.
By the definition of the essential supremum, the inequalities
$$
  |c-f|\leq a\quad\text{in }E,\quad
  |f|\leq a\quad\text{in }\mathcal M\setminus\overline E
$$
hold almost everywhere on the indicated open sets.
Continuity of $f$ then implies that they hold at every point of these sets.
Since $\partial E$ is smooth, we can approach any $x\in\partial E$ from both sides to obtain
$$
  c\leq |c-f(x)|+|f(x)|\leq 2a.
$$
Consequently,
$$
  \inf_{\rho_v\in\mathcal D_N^{\mathrm{\infty,gap}}}\|\rho_E-\rho_v\|_\infty
  \geq \inf_{f\in C^0(\mathcal M)}\|\rho_E-f\|_\infty
  =\frac{c}{2}>0,
$$
where the equality follows by taking $f\equiv \frac{c}{2}$.
\end{remark}

\section{Numerical experiments}\label{sec:numerics}

Theorem~\ref{thm:wellposed} establishes the local well-posedness of KS inversion when density perturbations are measured in the $Y$ norm.
In practice, however, we rarely know how far the input density is from the exact ground-state density in this norm.
Two densities that are close in $L^2$ can yield significantly different KS potentials~\cite{Kaiser2025}.
Even small errors in the input density can give rise to numerical artifacts such as spurious oscillations in the reconstructed potential~\cite{JensenWasserman2018,Kanungo2019}.

To identify the sensitivity of KS inversion, we linearize $\mathcal F^{-1}$ at $\rho_0=\mathcal F(v_0)$, where $v_0\in X_\diamond$ is smooth and has a positive Fermi gap.
For sufficiently small $\eta\in Y_\diamond$, \eqref{eq:linear-model-inversion} gives
$$
  \mathcal F^{-1}(\rho_0+\eta)-v_0
  =\chi_0^{-1}\eta+O_X(\|\eta\|_Y^2).
$$
By Theorem~\ref{thm:structure}, the principal symbols of the KS response and its inverse are
$$
  \sigma_{-2}(\chi_0)(x,\xi)=-\frac{4\rho_0(x)}{|\xi|_g^2},
  \quad
  \sigma_2(\chi_0^{-1})(x,\xi)=-\frac{|\xi|_g^2}{4\rho_0(x)}.
$$
The principal symbol of $\chi_0^{-1}$ indicates that KS inversion is more sensitive to density perturbations in low-density regions and to perturbations of higher frequency.
For a localized high-frequency density perturbation, the magnitude of this symbol gives the leading-order local amplification factor in the linearized problem (Appendix~\ref{subsec:numerical-motivation}).
At a fixed wavenumber, this factor is inversely proportional to $\rho_0(x)$.
At a fixed location, it grows quadratically with the wavenumber.

We now investigate numerically how these two effects influence the reconstructed KS potential.
In Section~\ref{subsec:symbol-numerics}, we examine how accurately the principal symbol of $\chi_0$ captures both the magnitude and the spatial profile of the KS response as the wavenumber of the potential perturbation increases.
In Section~\ref{subsec:low-density-numerics}, we use the Ar atom to investigate the sensitivity of KS inversion to perturbations in low-density regions.
In Section~\ref{subsec:high-frequency-numerics}, we use the $\mathrm H_2$ molecule to investigate the sensitivity of KS inversion to high-frequency density perturbations.

We perform the electronic structure calculations with PySCF~\cite{Sun2020} and report all quantities in atomic units unless otherwise specified.
We denote the Bohr radius by $a_0$ and the Hartree energy by $E_h$.
For the inversion experiments in Sections~\ref{subsec:low-density-numerics} and~\ref{subsec:high-frequency-numerics}, we reconstruct a potential $v_{\mathrm{inv}}$ from each target density $\rho_{\mathrm{tar}}$ and compute the corresponding density $\rho_{\mathrm{inv}}=\mathcal F(v_{\mathrm{inv}})$.
We measure the accuracy of the inversion by the density residual $R_\rho$ and the maximum error $R_v$ in the reconstructed potential,
\begin{equation*}
  R_\rho:=\|\rho_{\mathrm{inv}}-\rho_{\mathrm{tar}}\|_2,\quad
  R_v:=\|v_{\mathrm{inv}}-v_{\mathrm{tar}}\|_\infty.
\end{equation*}
Here $v_{\mathrm{tar}}$ denotes the target potential.
We take the maximum over the grid nodes after fixing the additive constants in both potentials as specified in each experiment.
We quantify the sensitivity of KS inversion by the ratio $\frac{D_v}{\delta_\rho}$, where
\begin{equation*}
  \delta_\rho:=\|\rho_{\mathrm{tar}}-\rho_0\|_2,\quad
  D_v:=\|v_{\mathrm{inv}}-v_0\|_2.
\end{equation*}

\subsection{High-frequency KS response}\label{subsec:symbol-numerics}

In this subsection, we compare the KS response $\chi_0$ in crystalline LiH with its principal symbol approximation over a range of wavenumbers.

We consider the rock-salt structure with lattice constant $4.0834\,\text{\AA}$ and use the local density approximation~\cite{VWN1980} with local GTH--Pad\'e pseudopotentials~\cite{Goedecker1996}.
Here $\mathcal M$ is the flat torus obtained by identifying opposite faces of the primitive cell.
We average the densities over a $2\times2\times2$ Bloch mesh with two occupied spatial orbitals at each point to obtain $\rho_0$.

Let $a_j$ and $b_j$, $j=1,2,3$, denote the primitive and reciprocal lattice vectors, respectively, with $a_i\cdot b_j=2\pi\delta_{ij}$.
Let $a(x)\in \R$ be a periodized Gaussian of standard deviation $0.9\,a_0$ centered at $x_c=\frac{1}{4}\sum_{j=1}^3 a_j$.
For each integer $n\geq1$, we modulate $a$ by a cosine with wave vector $\xi_n=nb_1$ and wavenumber $|\xi_n|=n|b_1|$.
We define the potential perturbation $w_n$ by removing the mean of the modulated Gaussian and normalizing it in $L^2$,
$$
  u_n(x):=a(x)\cos(\xi_n\cdot(x-x_c)), \quad
  w_n:=\frac{(I-\Pi_{\rm c})u_n}{\|(I-\Pi_{\rm c})u_n\|_2}.
$$
In the numerical experiment, we sample eleven wave vectors along $b_1$ by taking
$$
  n\in\{2,3,4,6,8,12,24,48,100,500,1000\}.
$$
The corresponding wavenumbers range from approximately $2.82\,a_0^{-1}$ to $1.41\times10^3\,a_0^{-1}$.

To evaluate the action of $\chi_0$ on $w_n$ numerically, we solve the Sternheimer equations~\cite{Baroni2001} for the first-order variations of the occupied orbitals at each Bloch mesh point.
We then average the resulting density variations over the Bloch mesh to obtain $\chi_0w_n$.

Now we compare the computed KS response with its principal symbol approximation. We define the following three quantities
\begin{equation}\label{eq:symbol-diagnostics}
  g_n=-\langle w_n,\chi_0w_n\rangle_{L^2},\quad
  Q_n=\frac{|\xi_n|^2g_n}{4\int_{\mathcal M}\rho_0w_n^2},\quad
  E_n=\frac{\big\||\xi_n|^2\chi_0w_n+4\rho_0w_n\big\|_2}{4\|\rho_0w_n\|_2}.
\end{equation}
Here $g_n$ is the magnitude of the component of $\chi_0w_n$ along $w_n$, and $Q_n$ is the ratio of $g_n$ to its principal symbol approximation $g_n^{\mathrm{principal}}$.
The directional error $|Q_n-1|$ measures the relative error in this component, while $E_n$ measures the $L^2$ error in the full response relative to the $L^2$ norm of the principal symbol approximation.
Appendix~\ref{subsec:numerical-motivation} provides the details of computing $g_n$, $Q_n$ and $E_n$ under the principal symbol approximation.
It follows from~\eqref{eq:response-error-rates} that $Q_n\to1$ and $E_n\to 0$ as $n\to\infty$.

\begin{figure}[!htb]
\centering
\includegraphics[width=.98\linewidth]{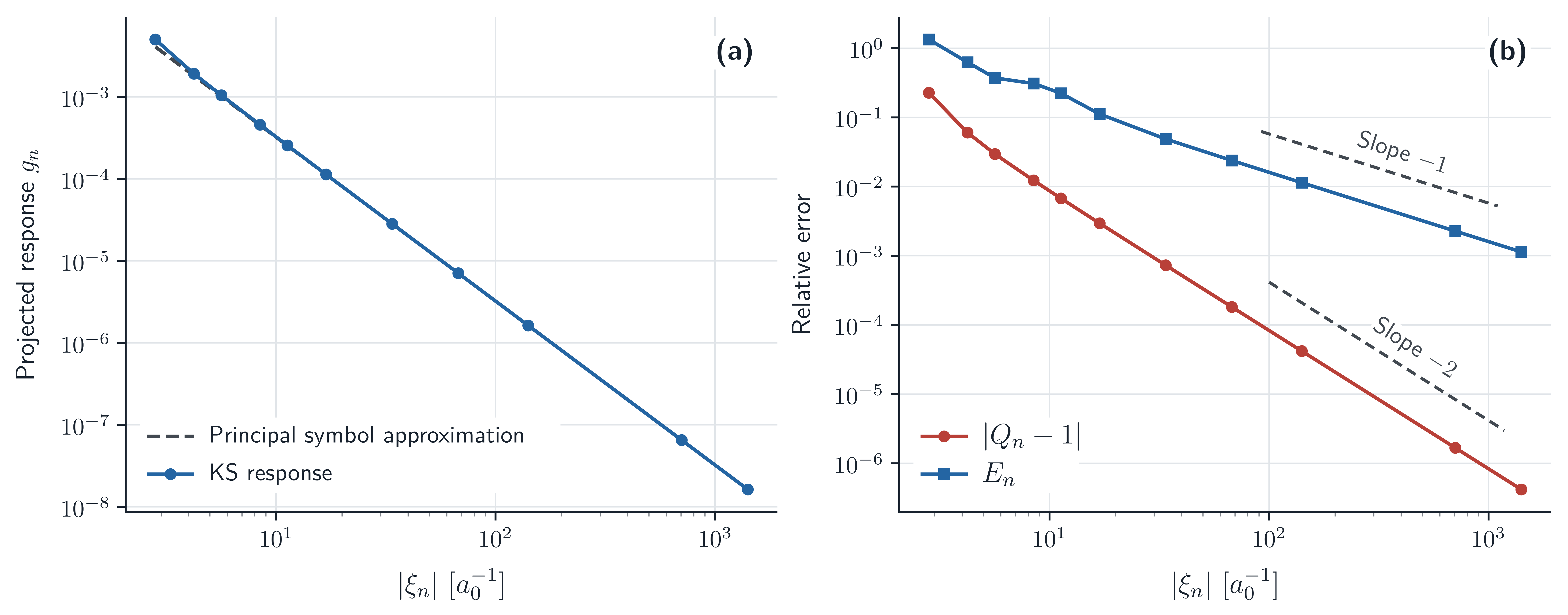}
\caption{High-frequency KS response in LiH.
(a) Projected KS response $g_n$ and its principal symbol approximation $g_n^{\mathrm{principal}}$.
(b) Directional error $|Q_n-1|$ and relative $L^2$ error $E_n$.
The dashed segments in (b) indicate slopes of $-2$ and $-1$, respectively.}\label{fig:lih-symbol}
\end{figure}

We plot the projected KS response $g_n$ and its principal symbol approximation $g_n^{\mathrm{principal}}$ in the left panel of Figure~\ref{fig:lih-symbol}.
The two curves agree closely and are nearly indistinguishable at high frequencies.
A linear fit of $\log g_n$ against $\log|\xi_n|$ at the three largest wavenumbers ($n=100,500,1000$) gives a slope of $-2.000$, in agreement with the predicted inverse-square decay.

We plot the directional error $|Q_n-1|$ and the relative $L^2$ error $E_n$ in the right panel.
Both errors decrease as the wavenumber increases, consistent with the theoretical predictions $Q_n\to1$ and $E_n\to0$.
The directional error decays faster than the relative $L^2$ error, with fitted log--log slopes of $-2.000$ and $-1.001$, respectively, over the same three data points.
This difference arises from the oscillatory cancellation of the first-order correction to the principal symbol approximation upon projection onto $w_n$ (see Appendix~\ref{subsec:numerical-motivation} for details).

These results provide numerical support for the estimates~\eqref{eq:response-error-rates} and show that, at high frequencies, the principal symbol in Theorem~\ref{thm:structure}\textup{(iii)} accurately captures both the magnitude and the spatial profile of the KS response.

\subsection{Sensitivity to perturbations in low-density regions}\label{subsec:low-density-numerics}

In this subsection, we investigate the dependence of the sensitivity of KS inversion on the local electron density.
In fact, previous studies have reported that KS inversion can be numerically unstable in regions of low electron density~\cite{Kaiser2025,Ravindran2026}.
We perform two inversions for the Ar atom.
In the first, we perturb the potential in an inner shell centered at $r_1=1.5\,a_0$, where the electron density is high.
In the second, we move the perturbation to an outer shell centered at $r_2=4.5\,a_0$, where the density is much lower.
We keep the wavenumber fixed and adjust the amplitude in each case so that the induced density changes have the same $L^2$ norm.

For the Ar atom, we truncate the physical domain $\mathbb R^3$ to the ball $\Omega:=B_{16a_0}(0)$ and exploit spherical symmetry to reduce the KS equations to radial equations on $0<r=|x|<16\,a_0$.
We compute the all-electron reference potential $v_0$ and the corresponding density $\rho_0$ in the local density approximation~\cite{VWN1980}.
The reduced radial orbitals satisfy Dirichlet boundary conditions, and we evaluate the $L^2$ norms of densities and potentials with respect to $4\pi r^2\dd r$.
For each center $r_c$, we set $t=r-r_c$ and define
$$
  u_{c,k}(r):=
  \begin{cases}
    \displaystyle\exp\!\left(-\frac{1}{1-\left(\frac{t}{0.95}\right)^2}
    -\frac{t^2}{2(0.3)^2}\right)\cos(kt), & |t|<0.95,\\[5pt]
    0, & |t|\geq0.95,
  \end{cases}
  \quad
  w_{c,k}:=\frac{u_{c,k}}{\|u_{c,k}\|_2}.
$$
At the fixed wavenumber $k=48$, we define the target potential and density by
\begin{equation*}
  v_{\mathrm{tar}}=v_0+A_c w_{c,k},\quad
  \rho_{\mathrm{tar}}=\mathcal F(v_{\mathrm{tar}}),
\end{equation*}
where $A_c>0$ is chosen so that $\delta_\rho=10^{-6}$.

We reconstruct $v_{\mathrm{inv}}$ from each target density using the Wu--Yang method~\cite{WuYang2003}.
For both inversions, we discretize the potential by
$$
  v_{\mathrm{inv}}-v_0
  \in\operatorname{span}
  \{w_{c,k}:c=1,2,\ k\in\{0,8,16,24,32,48\}\}.
$$
This twelve-dimensional space contains both target potential perturbations.
The additive constant is fixed by requiring the potentials to coincide with $v_0$ outside the two shells.

\begin{table}[!htb]
\centering
\caption{KS inversion in Ar for the two target densities.}
\label{tab:ar-reachable}
\renewcommand{\arraystretch}{1.30}
 \begin{tabular}{@{}lrr@{}}\toprule
 & $r_c=1.5\,a_0$ & $r_c=4.5\,a_0$\\\midrule
 $\displaystyle\int_\Omega \rho_0 w_{c,48}^2$ & $1.73100\times10^{-1}$ & $2.01261\times10^{-4}$\\
 $\frac{D_v}{\delta_\rho}$ & $3.05483\times10^3$ & $1.94468\times10^6$\\
 $R_\rho$ & $4.79260\times10^{-15}$ & $5.18799\times10^{-15}$\\
 $R_v$ & $1.47757\times10^{-13}$ & $3.36181\times10^{-12}$\\\bottomrule
 \end{tabular}
\end{table}

Table~\ref{tab:ar-reachable} reports the inversion accuracy
and the amplification factor $\frac{D_v}{\delta_\rho}$
for the two shells.
In both cases, the density residual $R_\rho$ is below
$5.2\times10^{-15}$, and the reconstructed potential agrees
with the target potential to within $3.4\times10^{-12}\,E_h$
in the maximum norm.
The weighted mean electron density $\int_\Omega \rho_0w_{c,48}^2$ in the inner shell is approximately $860$ times that in the outer shell. For the same density perturbation norm $\delta_\rho=10^{-6}$, the amplification factor increases from $3.05483\times10^3$ in the inner shell to $1.94468\times10^6$ in the outer shell. Consequently, the change in the reconstructed potential, measured in the $L^2$ norm, is approximately $636.6$ times as large in the outer shell as in the inner shell.

\begin{figure}[!htb]
\centering
\includegraphics[width=\linewidth]{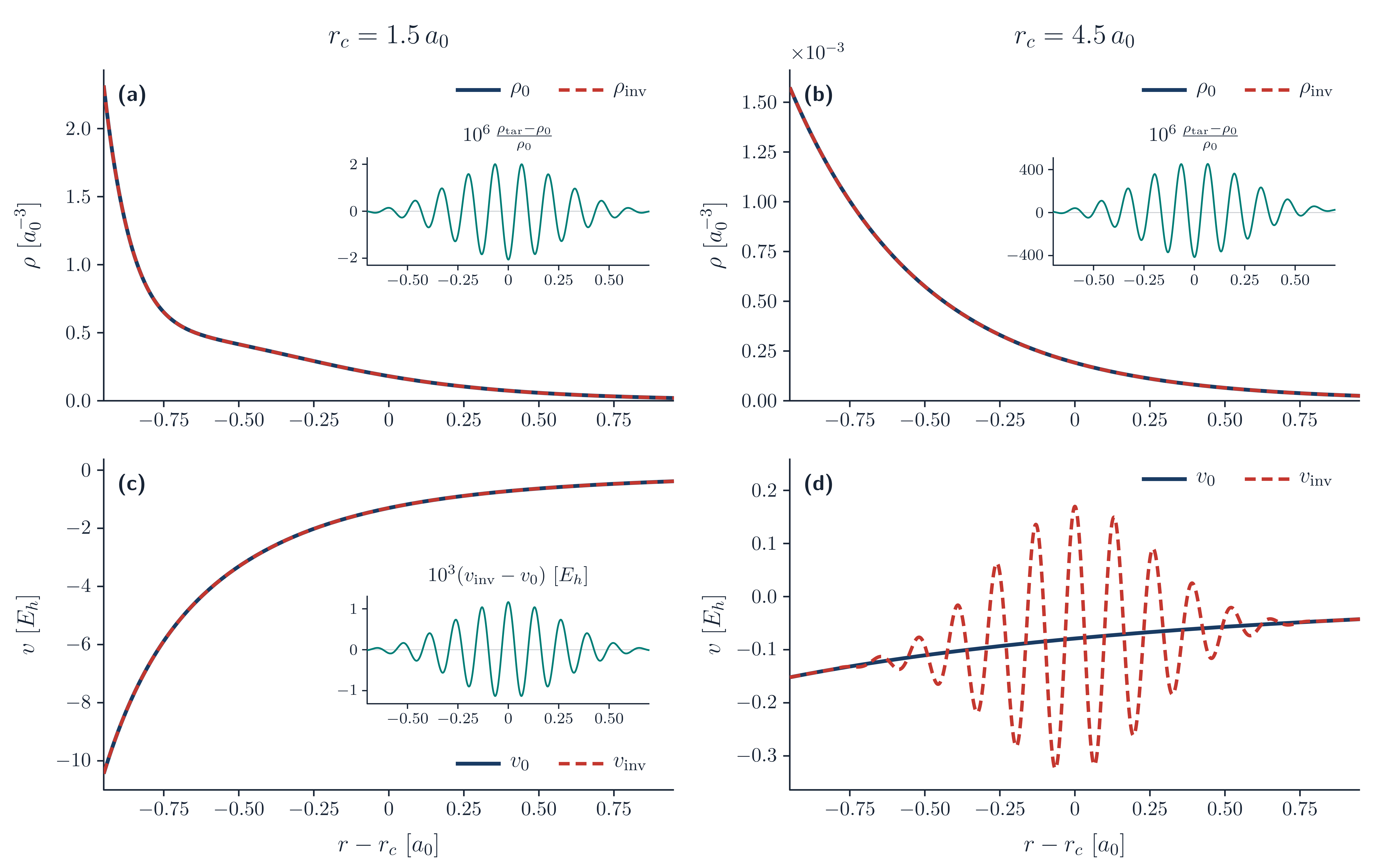}
\caption{KS inversion in Ar for $r_c=1.5\,a_0$ (left) and $4.5\,a_0$ (right).
The top row shows the densities and the bottom row the potentials. The reference and reconstructed curves are shown in solid blue and dashed red, respectively. }\label{fig:ar-reachable}
\end{figure}

In both shells, the reconstructed density $\rho_{\mathrm{inv}}$ is nearly indistinguishable from $\rho_0$ (Figure~\ref{fig:ar-reachable}(a,b)).
In the inner shell, the difference between $v_{\mathrm{inv}}$ and $v_0$ is visible only in the inset of panel (c).
In the outer shell, panel (d) shows pronounced oscillations of $v_{\mathrm{inv}}$ about $v_0$.
At the two shell centers, the values of $v_{\mathrm{inv}}-v_0$ are approximately $1.16\times10^{-3}\,E_h$ and $0.249\,E_h$, respectively.

These results demonstrate that density perturbations of the same $L^2$ norm can lead to substantially larger changes in the reconstructed KS potential in low-density regions.
This observation is consistent with the inverse dependence of the principal symbol of $\chi_0^{-1}$ on the local electron density in~\eqref{eq:main-inverse-symbol}.

\FloatBarrier

\subsection{Sensitivity to high-frequency perturbations}\label{subsec:high-frequency-numerics}

In this subsection, we investigate the sensitivity of KS inversion to high-frequency density perturbations in the $\mathrm H_2$ molecule.
We vary the wavenumber of a density perturbation centered at the bond midpoint while keeping its Gaussian envelope and $L^2$ norm fixed.

We place the nuclei at $z=\pm0.7\,a_0$ on the $z$-axis and compute the all-electron reference potential $v_0$ and density $\rho_0$ in the local density approximation~\cite{VWN1980}.
Exploiting axial symmetry, we use a $250\times401$ grid in prolate spheroidal coordinates with Gauss--Lobatto spectral elements in the radial direction and Gauss--Legendre nodes in the angular direction.
We impose a homogeneous Dirichlet condition on the orbital at the outer spheroid, where the sum of the distances to the nuclei is $26$ times the bond length.
We evaluate all $L^2$ norms with respect to the three-dimensional volume element.

With the origin at the bond midpoint, we prescribe the target density
$$
  \rho_{\mathrm{tar}}(x)=\rho_0(x)
  \left[1+A_k\exp\!\left(-\frac{|x|^2}{2\sigma^2}\right)\sin(kz)\right],
  \quad \sigma=0.14\,a_0.
$$
Since $\rho_0$ is even in $z$, the perturbation is odd in $z$ and preserves the electron number.
For each wavenumber $k\in\{1,32,128\}\,a_0^{-1}$, we choose
$$
  A_k=\frac{10^{-5}}{\left\|\rho_0\exp\!\left(-\frac{|x|^2}{2\sigma^2}\right)\sin(kz)\right\|_2}
$$
so that $\delta_\rho=10^{-5}$ in all three cases.

In the spin-restricted KS ground state of $\mathrm H_2$, the two electrons occupy the same spatial orbital.
Consequently, the KS potential can be obtained analytically from the density up to an additive constant.
We compute $v_{\mathrm{tar}}$ and $v_{\mathrm{inv}}$ using the continuous and discrete inversion formulas, respectively, with the same choice of additive constant.
We then solve the forward KS problem with $v_{\mathrm{inv}}$ to obtain $\rho_{\mathrm{inv}}$.
See Appendix~\ref{subsec:h2-inversion} for details.

\begin{table}[!htb]
\centering
\caption{KS inversion in $\mathrm H_2$ for the three wavenumbers.}
\label{tab:h2-frequency}
\renewcommand{\arraystretch}{1.30}
 \begin{tabular}{@{}lrrr@{}}\toprule
 & $k=1\,a_0^{-1}$ & $k=32\,a_0^{-1}$ & $k=128\,a_0^{-1}$\\\midrule
 $D_v$ & $1.41489\times10^{-3}$ & $1.10583\times10^{-2}$ & $1.59490\times10^{-1}$\\
 $\frac{D_v}{\delta_\rho}$ & $1.41489\times10^2$ & $1.10583\times10^3$ & $1.59490\times10^4$\\
 $R_\rho$ & $1.51551\times10^{-13}$ & $1.51862\times10^{-13}$ & $1.62619\times10^{-13}$\\
 $R_v$ & $1.89175\times10^{-10}$ & $5.38421\times10^{-10}$ & $4.36557\times10^{-11}$\\\bottomrule
 \end{tabular}
\end{table}

Table~\ref{tab:h2-frequency} reports the inversion accuracy and the amplification factor $\frac{D_v}{\delta_\rho}$ for the three wavenumbers.
In all three cases, the density residual $R_\rho$ is below $2\times10^{-13}$, and the reconstructed potential agrees with the target potential to within $5.4\times10^{-10}\,E_h$ in the maximum norm over the grid nodes.
At fixed $\delta_\rho=10^{-5}$, the potential displacement $D_v$ increases with the wavenumber, even though the density residual remains nearly unchanged.

\begin{figure}[!htb]
\centering
\includegraphics[width=\linewidth]{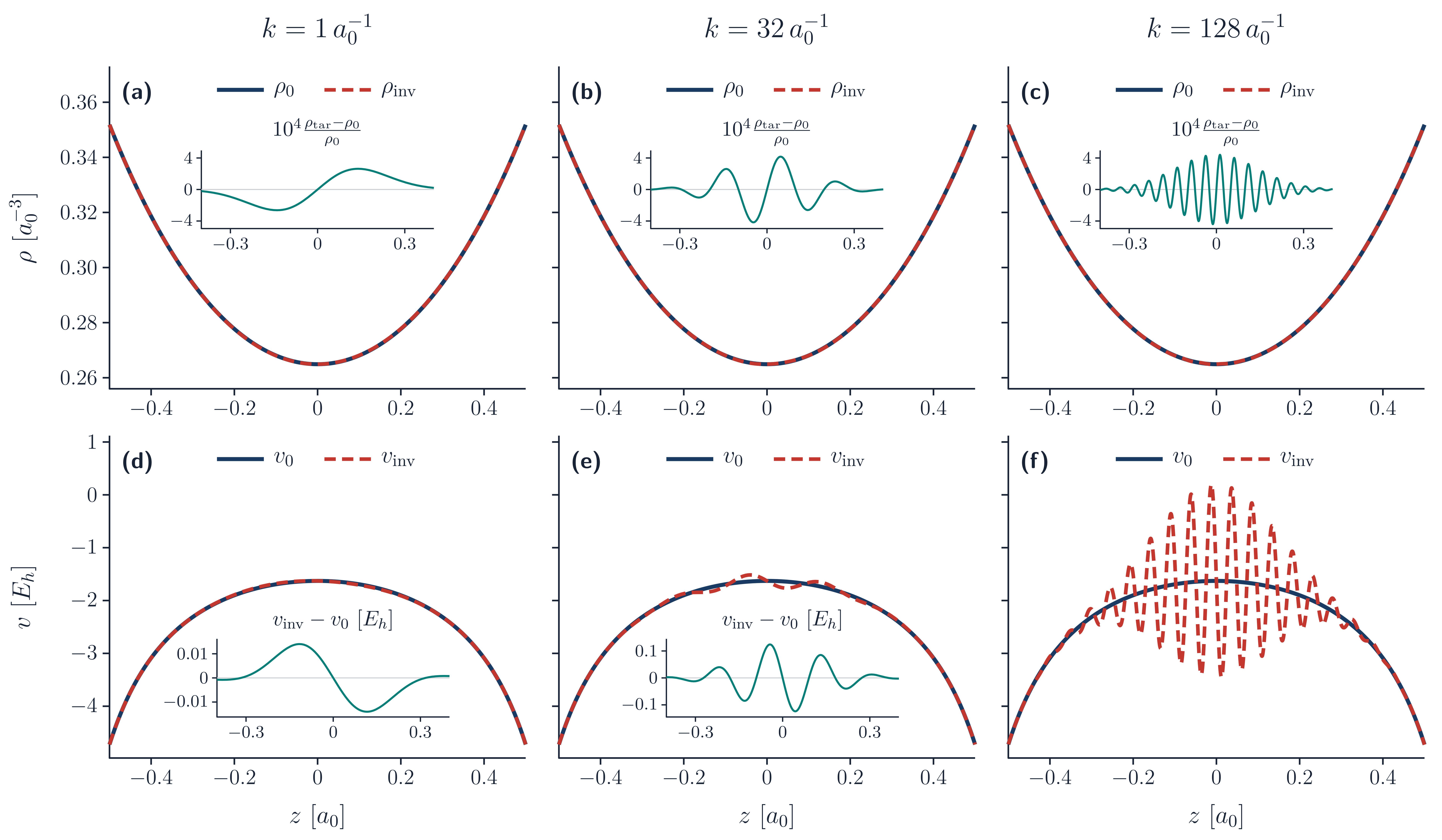}
\caption{KS inversion along the bond axis of $\mathrm H_2$.
The columns correspond to $k=1$, $32$ and $128\,a_0^{-1}$, from left to right.
The top row shows the densities and the bottom row the potentials. The reference and reconstructed curves are shown in solid blue and dashed red, respectively. }\label{fig:high-frequency-gain}
\end{figure}

In Figure~\ref{fig:high-frequency-gain}(a--c), the reference and reconstructed densities nearly coincide along the bond axis at all three wavenumbers.
The relative target density perturbation stays below $0.045\%$ in magnitude.
The insets show how the two broad lobes at $k=1\,a_0^{-1}$ give way to increasingly rapid oscillations near the bond midpoint.
At $k=1\,a_0^{-1}$, the difference between $v_{\mathrm{inv}}$ and $v_0$ is visible only in the inset of panel (d).
Panels (e,f) show small oscillations of $v_{\mathrm{inv}}$ about $v_0$ near the bond midpoint at $k=32\,a_0^{-1}$ and much larger oscillations at $k=128\,a_0^{-1}$.

These results show that density perturbations of the same $L^2$ norm localized near the bond midpoint produce larger changes in the reconstructed KS potential at higher wavenumbers.
This is consistent with the quadratic dependence of the principal symbol of $\chi_0^{-1}$ on the wavenumber in~\eqref{eq:main-inverse-symbol}.

\FloatBarrier

\section{Conclusions}\label{sec:conclusions}

In this paper, we study the local well-posedness of KS inversion on smooth, closed, connected Riemannian manifolds of arbitrary dimension.
For both admissible pairs of spaces, the KS map at fixed particle number is a local real-analytic diffeomorphism near any potential with a positive Fermi gap, modulo additive constants.
The two-derivative gap is sharp for stability, since any compact weakening of the density norm destroys continuity of the inverse.
For smooth reference potentials, the principal symbol of the inverse response operator explains why KS inversion is particularly sensitive to high-frequency density perturbations and to errors in low-density regions, as observed in our numerical experiments.
Finally, our approximation theorem establishes the denseness of reference density class considered in this paper.

Several issues deserve further investigation.
First, it is of particular interest to extend the present local well-posedness theory to unbounded domains, especially $\mathbb R^3$, which is directly relevant to atomic and molecular systems.
A major difficulty is that the electron density decays at infinity, so the uniform positive lower bound used in our analysis is no longer available.
A natural question is whether suitable weighted function spaces can accommodate this decay while preserving the local stability of KS inversion.
Second, for $N\geq 2$ and $d\geq 2$, a general characterization of $\operatorname{Range}(\mathcal F)$ in terms of verifiable conditions on the target density remains open.
Our closure theorem may provide a starting point for investigating this problem.
Finally, an important computational question is how our theoretical results and numerical observations can guide the design of more stable algorithms for KS inversion.
One promising direction is to develop regularization strategies tailored to the local electron density and the frequency of density perturbations.

\FloatBarrier
\appendix

\section{Pseudodifferential operators and high-frequency asymptotics}\label{app:calculus}

We recall the properties of classical pseudodifferential operators used in Section~\ref{sec:smooth} to compute the principal symbols of the KS response and its inverse.
We then derive the high-frequency asymptotics for localized perturbations considered in Section~\ref{sec:numerics}.
Finally, we derive the direct inversion formulas for the hydrogen molecule used in Section~\ref{subsec:high-frequency-numerics}.

\subsection{Pseudodifferential operators and elliptic inversion}\label{subsec:psido}

We work with complex-valued functions on $\mathcal M$.
On a coordinate patch $U$, the Fourier transform of the zero extension of $u\in C_c^\infty(U)$ is given by
$\widehat u(\xi)=\int_U e^{-\mathrm i y\cdot\xi}u(y)\dd y$.

\begin{definition}[Classical pseudodifferential operators and principal symbols]\label{def:psido}
\upshape
Let $m\in\mathbb R$. A continuous linear operator
$\mathcal P:C^\infty(\mathcal M)\to C^\infty(\mathcal M)$
is a \emph{classical pseudodifferential operator of order $m$}, written $\mathcal P\in\Psi^m(\mathcal M)$, if its Schwartz kernel is smooth off the diagonal and the following local representation holds.
For every coordinate patch $U$ and all $\varphi,\psi\in C_c^\infty(U)$, there exist
$p\in C^\infty(U\times\mathbb R^d)$ and an operator $\mathcal K$ with a smooth kernel on $U\times U$ such that
\[
  \varphi(x)\mathcal P(\psi u)(x)
  =\frac{1}{(2\pi)^d}\int_{\mathbb R^d}e^{\mathrm i x\cdot\xi}
    p(x,\xi)\widehat u(\xi)\dd\xi+(\mathcal K u)(x),
  \quad u\in C_c^\infty(U).
\]
The symbol $p$ admits an asymptotic expansion
\[
  p(x,\xi)\sim\sum_{j=0}^\infty p_{m-j}(x,\xi),
  \quad p_{m-j}(x,t\xi)=t^{m-j}p_{m-j}(x,\xi)
  \quad(t>0,\ \xi\ne0),
\]
where each $p_{m-j}$ is smooth for $\xi\ne0$.
More precisely, for every compact $K\subset U$, all multi-indices $\alpha,\beta$ and every integer $J\geq0$,
\[
  \left|\partial_x^\alpha\partial_\xi^\beta
  \left(p-\sum_{j=0}^{J-1}p_{m-j}\right)(x,\xi)\right|
  \leq C_{K,\alpha,\beta,J}|\xi|^{m-J-|\beta|},
  \quad x\in K,\quad |\xi|\geq1.
\]

For $x\in U$, choose $\varphi$ and $\psi$ equal to one near $x$.
The \emph{principal symbol} of $\mathcal P$ is
\[
  \sigma_m(\mathcal P)(x,\xi):=p_m(x,\xi),\quad
  \xi\in T_x^*\mathcal M\setminus\{0\}.
\]
We call $\mathcal P$ \emph{elliptic} if $\sigma_m(\mathcal P)$ is nowhere zero on $T^*\mathcal M\setminus 0$.
\end{definition}

The value of $p_m(x,\xi)$ is independent of the cutoffs used above.
The transformation law for symbols ensures that the local expressions for $\sigma_m(\mathcal P)$ define a smooth function on $T^*\mathcal M\setminus 0$~\cite[Section~18.1]{Hormander1985}.

\begin{proposition}[Basic properties]\label{prop:psido}
Let $m,\ell\in\mathbb R$ and $\mathcal P\in\Psi^m(\mathcal M)$.
\begin{enumerate}[label=\textnormal{(\roman*)},leftmargin=2.25em]
\item\label{item:psido-mapping}
For every $t\in\mathbb R$, $\mathcal P$ extends to a bounded operator from $H^{t+m}$ to $H^t$.
\item\label{item:psido-product}
If $\mathcal Q\in\Psi^\ell(\mathcal M)$, then
\[
  \mathcal P\mathcal Q\in\Psi^{m+\ell}(\mathcal M),\quad
  \sigma_{m+\ell}(\mathcal P\mathcal Q)=\sigma_m(\mathcal P)\sigma_\ell(\mathcal Q).
\]
\item\label{item:psido-order}
If $\mathcal Q\in\Psi^m(\mathcal M)$ and $\sigma_m(\mathcal P)=\sigma_m(\mathcal Q)$, then
$\mathcal P-\mathcal Q\in\Psi^{m-1}(\mathcal M)$.
\item\label{item:psido-smoothing}
The smoothing operators $\Psi^{-\infty}(\mathcal M):=\bigcap_{j=0}^\infty\Psi^{-j}(\mathcal M)$ are precisely those with smooth kernels or, equivalently, those that extend to bounded maps from $H^r$ to $H^s$ for all $r,s\in\mathbb R$.
\end{enumerate}
\end{proposition}

For \textup{(i)} and \textup{(ii)}, see~\cite[Theorems~18.1.29 and~18.1.23]{Hormander1985}, respectively.
Part~\textup{(iii)} follows by subtracting the local symbol expansions.
For \textup{(iv)}, see~\cite{Hormander1985,Shubin2001}.

In Section~\ref{sec:smooth}, we modify the shifted Hamiltonians on the occupied space and the KS response on the constants.
For smooth potentials, both modifications have smooth kernels and hence preserve the principal symbols.
The next lemma shows how invertibility for a single pair of Sobolev spaces determines the inverse on the entire Sobolev scale.

\begin{lemma}\label{lem:elliptic-inverse}
Suppose that $\mathcal P\in\Psi^m(\mathcal M)$ is elliptic and that
$\mathcal P:H^{t_0+m}\to H^{t_0}$ is an isomorphism for some $t_0\in\mathbb R$.
Then $\mathcal P:H^{t+m}\to H^t$ is an isomorphism for every $t\in\mathbb R$, and
\[
  \mathcal P^{-1}\in\Psi^{-m}(\mathcal M),\quad
  \sigma_{-m}(\mathcal P^{-1})=\frac{1}{\sigma_m(\mathcal P)}.
\]
\end{lemma}
\begin{proof}
By the parametrix theorem~\cite[Theorem~18.1.24]{Hormander1985}, there exist
$\mathcal E\in\Psi^{-m}(\mathcal M)$ and $\mathcal S,\mathcal T\in\Psi^{-\infty}(\mathcal M)$ such that
\[
  \mathcal E\mathcal P u=u-\mathcal S u,\quad
  \mathcal P\mathcal E u=u-\mathcal T u,\quad u\in C^\infty(\mathcal M).
\]
Since every distribution on $\mathcal M$ belongs to some Sobolev space, both identities extend to $\mathcal D'(\mathcal M)$ by density and Proposition~\ref{prop:psido}\ref{item:psido-mapping} and~\ref{item:psido-smoothing}.
If $\mathcal P u=0$, the first identity gives $u=\mathcal S u\in C^\infty(\mathcal M)$.
Injectivity at $t_0$ then implies $u=0$.

Let $\mathcal B:H^{t_0}\to H^{t_0+m}$ be the given inverse.
Since $\mathcal T$ is smoothing, $\mathcal B\mathcal T$ is defined on distributions and $\mathcal P\mathcal B\mathcal T=\mathcal T$.
The second identity now gives
\[
  \mathcal P(\mathcal E+\mathcal B\mathcal T)u=u,\quad u\in\mathcal D'(\mathcal M).
\]
To see that the correction $\mathcal B\mathcal T$ is smoothing, apply the first identity to $\mathcal B\mathcal T u$ to obtain
\[
  \mathcal B\mathcal T
  =\mathcal E\mathcal P\mathcal B\mathcal T+\mathcal S\mathcal B\mathcal T
  =\mathcal E\mathcal T+\mathcal S\mathcal B\mathcal T.
\]
For any $r,s\in\mathbb R$, both terms on the right are bounded from $H^r$ to $H^s$ by the factorizations
\[
  H^r\xrightarrow{\mathcal T}H^{s-m}\xrightarrow{\mathcal E}H^s,
  \quad
  H^r\xrightarrow{\mathcal T}H^{t_0}\xrightarrow{\mathcal B}H^{t_0+m}
      \xrightarrow{\mathcal S}H^s.
\]
Thus $\mathcal B\mathcal T$ is smoothing by Proposition~\ref{prop:psido}\ref{item:psido-smoothing}.
It follows that $\mathcal E+\mathcal B\mathcal T:H^t\to H^{t+m}$ is a bounded right inverse for every $t$.
By injectivity on distributions,
\[
  \mathcal P^{-1}=\mathcal E+\mathcal B\mathcal T\in\Psi^{-m}(\mathcal M).
\]
Applying Proposition~\ref{prop:psido}\ref{item:psido-product} to $\mathcal P\mathcal P^{-1}$ gives
$\sigma_m(\mathcal P)\sigma_{-m}(\mathcal P^{-1})=1$.
\end{proof}

We conclude with the example used in Appendix~\ref{subsec:numerical-motivation}.
Let $\mathcal P u=u-\Delta_g u$.
This differential operator belongs to $\Psi^2(\mathcal M)$ and has principal symbol $|\xi|_g^2$.
Since $\mathcal P:H^2\to L^2$ is an isomorphism by Lemma~\ref{lem:sobolev-elliptic-estimates}\textup{(iii)}, Lemma~\ref{lem:elliptic-inverse} gives
\[
  \mathcal P^{-1}\in\Psi^{-2}(\mathcal M),\quad
  \sigma_{-2}(\mathcal P^{-1})(x,\xi)=\frac{1}{|\xi|_g^2}.
\]
Multiplication by a smooth function $f$ has order zero and principal symbol $f(x)$.
For a smooth gapped potential $v_0$, it follows from \eqref{eq:main-response-symbol} and \eqref{eq:main-inverse-symbol} that the operators
\[
  u\longmapsto -4\rho_0\,\mathcal P^{-1}u,
  \quad
  u\longmapsto -\frac{\mathcal P u}{4\rho_0}
\]
have the same principal symbols as the KS response and its inverse, respectively.
By Proposition~\ref{prop:psido}\ref{item:psido-order}, the corresponding differences belong to $\Psi^{-3}(\mathcal M)$ and $\Psi^1(\mathcal M)$.

\subsection{Localized high-frequency perturbations}\label{subsec:numerical-motivation}

Let $v_0\in C^\infty(\mathcal M;\mathbb R)\cap X_\diamond$ have a positive Fermi gap and set $\rho_0=\mathcal F(v_0)$.
We use the complex-linear extensions of $\chi_0$ and $\chi_0^{-1}$, which commute with complex conjugation.
On a coordinate patch $U$, let $a\in C_c^\infty(U;\mathbb C)$ and $\theta\in C^\infty(U;\mathbb R)$ with $\dd\theta\ne0$ near $\operatorname{supp}a$.
Put $u_k=ae^{\mathrm i k\theta}$ and $\eta_k=(I-\Pi_{\rm c})u_k$.
We extend $u_k$ and all local amplitudes, including $\frac{a}{|\dd\theta|_g^2}$, by zero off $\operatorname{supp}a$.

\begin{proposition}\label{prop:oscillatory-response}
As $k\to\infty$,
\begin{align}
  \chi_0u_k&=-k^{-2}e^{\mathrm i k\theta}\frac{4\rho_0a}{|\dd\theta|_g^2}+O_{L^2}(k^{-3}),\label{eq:osc-forward}\\
  \chi_0^{-1}\eta_k&=-k^2 e^{\mathrm i k\theta}\frac{|\dd\theta|_g^2a}{4\rho_0}+O_{L^2}(k).\label{eq:osc-inverse}
\end{align}
\end{proposition}
\begin{proof}
Choose $Z\in C_c^\infty(U;T\mathcal M)$ with $Z\theta=1$ near $\operatorname{supp}a$ and write $Z^*f=-\operatorname{div}_g(fZ)$.
For any smooth $b$ supported in $\operatorname{supp}a$ and smooth $f$, integration by parts gives
$$
 \left|\int_U\overline f\, b e^{\mathrm i k\theta}\right|
 \leq k^{-j}\|(Z^*)^j(\overline f b)\|_1
 \leq C_{b,j}k^{-j}\|f\|_{H^j}.
$$
By duality and by taking $f=1$, respectively, we obtain
\begin{equation}\label{eq:osc-calculus}
 \|be^{\mathrm i k\theta}\|_{H^{-j}}=O(k^{-j}),\quad
 \left|\int_U be^{\mathrm i k\theta}\right|=O(k^{-j}),\quad j=1,2,3.
\end{equation}
Let $A=I-\Delta_g$ and $G=A^{-1}$.
The comparison at the end of Appendix~\ref{subsec:psido} and Proposition~\ref{prop:psido}\ref{item:psido-mapping} give
$$
 \chi_0u_k=-4\rho_0Gu_k+O_{L^2}(k^{-3}),\quad
 \chi_0^{-1}\eta_k=-\frac{Au_k}{4\rho_0}+O_{L^2}(k).
$$
Here we used \eqref{eq:osc-calculus} with $j=3$, the bound $\|u_k\|_{H^1}=O(k)$ and $\chi_0^{-1}\Pi_{\rm c}=0$ from \eqref{eq:generalized-inverse}.
The product rule yields
\begin{equation}\label{eq:packet-laplacian}
 A(be^{\mathrm i k\theta})=e^{\mathrm i k\theta}
 (k^2|\dd\theta|_g^2 b-\mathrm i k L_\theta b+Ab),
 \quad L_\theta b=2\langle\nabla_g\theta,\nabla_g b\rangle_g+(\Delta_g\theta)b.
\end{equation}
Taking $b=a$ proves \eqref{eq:osc-inverse}.
For $b=\frac{a}{|\dd\theta|_g^2}$, applying $k^{-2}G$ to \eqref{eq:packet-laplacian} gives
$$
 Gu_k-k^{-2}be^{\mathrm i k\theta}
 =\mathrm i k^{-1}G(e^{\mathrm i k\theta}L_\theta b)-k^{-2}G(e^{\mathrm i k\theta}Ab).
$$
By \eqref{eq:osc-calculus} with $j=2$ and the boundedness of $G:H^{-2}\to L^2$, the right-hand side is $O_{L^2}(k^{-3})$.
This proves \eqref{eq:osc-forward}.
\end{proof}

For real $a\not\equiv0$, put $\eta_k^{\rm r}=\operatorname{Re}\eta_k$ and $h=\frac{|\dd\theta|_g^2}{4\rho_0}$.
By \eqref{eq:osc-calculus}, the mean of $a\cos(k\theta)$ tends to zero and
$\|b\cos(k\theta)\|_2^2\to\frac12\|b\|_2^2$ for $b=a,ha$.
Taking real parts in \eqref{eq:osc-inverse} therefore gives
\begin{equation*}
 \lim_{k\to\infty}\frac{\|\chi_0^{-1}\eta_k^{\rm r}\|_2}{k^2\|\eta_k^{\rm r}\|_2}
 =\frac{\|ha\|_2}{\|a\|_2}.
\end{equation*}
On a flat torus, a partition of unity extends the argument to periodic amplitudes and linear phases $\theta(x)=b\cdot x$ on the universal cover, where $b$ is a nonzero reciprocal lattice vector and $k\in\mathbb N$.
In particular, for constant $\rho_0$ on $(\mathbb R/(2\pi\mathbb Z))^3$ and $c_k(x)=\cos(kx_1)$, $k\in\mathbb N$,
\begin{equation*}
 \lim_{k\to\infty}\frac{\|\chi_0^{-1}c_k\|_2}{k^2\|c_k\|_2}=\frac{1}{4\rho_0}.
\end{equation*}

\paragraph{Forward response on a finite Bloch mesh.}
For a smooth real potential $v$ on the flat torus $\mathcal M$ associated with the lattice, the Bloch Hamiltonian at a mesh point $\kappa$ is
$$
 h_\kappa(v)=\frac12(-\mathrm i\nabla+\kappa)^2+v:H^2(\mathcal M;\mathbb C)\to L^2(\mathcal M;\mathbb C).
$$
Fix a smooth real $v_0$ with a gap above the lowest $n_{\rm occ}$ eigenvalues at each mesh point.
For $v$ sufficiently close to $v_0$ in $L^\infty$, let $\{\psi_{i,\kappa}(v)\}_{i=1}^{n_{\rm occ}}$ be an $L^2$-orthonormal eigenbasis of the occupied space of $h_\kappa(v)$, ordered by nondecreasing eigenvalue.
For fixed occupation $m>0$, set $\rho_\kappa(v):=m\sum_{i=1}^{n_{\rm occ}}|\psi_{i,\kappa}(v)|^2$.
We omit the argument $v_0$ in the orbitals and densities.
Let $Q_\kappa$ project orthogonally onto the unoccupied space at $v_0$ and define $R_{i,\kappa}^{Q_\kappa}$ for $h_\kappa(v_0)$ as in \eqref{eq:reduced-resolvent-general}, with $N=n_{\rm occ}$ and $Q=Q_\kappa$.
For $w\in C^\infty(\mathcal M;\mathbb R)$, the argument of Proposition~\ref{prop:response-formula} gives the Sternheimer formula~\cite{Baroni2001}
$$
 D\rho_\kappa(v_0)w=-2m\operatorname{Re}(T_\kappa w),
 \quad T_\kappa=\sum_{i=1}^{n_{\rm occ}}M_{\overline{\psi_{i,\kappa}}}R_{i,\kappa}^{Q_\kappa} M_{\psi_{i,\kappa}}.
$$
The Bloch shift leaves the principal symbol of the Hamiltonian unchanged, so the argument of Lemma~\ref{lem:smooth-reduced} gives $R_{i,\kappa}^{Q_\kappa}\in\Psi^{-2}(\mathcal M)$ with $\sigma_{-2}(R_{i,\kappa}^{Q_\kappa})=2|\xi|^{-2}$.
Thus $R_{i,\kappa}^{Q_\kappa}$ and $T_\kappa$ map $H^t(\mathcal M;\mathbb C)$ boundedly into $H^{t+2}(\mathcal M;\mathbb C)$ for every $t\in\mathbb R$.
For complex conjugation $C$, the complex-linear extension of the response is $-m(T_\kappa+CT_\kappa C)$.
Both terms in parentheses have principal symbol $\frac{2\rho_\kappa}{m|\xi|^2}$, since conjugation takes a principal symbol $p(x,\xi)$ to $\overline{p(x,-\xi)}$.

For fixed weights $\omega_\kappa\geq0$ such that $\sum_{\kappa} \omega_{\kappa}=1$, write $\rho_{\rm av}=\sum_\kappa\omega_\kappa\rho_\kappa$ and $\chi_{\rm av}=\sum_\kappa\omega_\kappa D\rho_\kappa(v_0)$.
In Section~\ref{subsec:symbol-numerics}, these averages are denoted by $\rho_0$ and $\chi_0$, respectively.
Each $\rho_\kappa$ has fixed mass $m n_{\rm occ}$, so $D\rho_\kappa(v_0)$ and $\chi_{\rm av}$ extend to bounded maps from $H^t(\mathcal M;\mathbb R)$ to $H^{t+2}_\diamond(\mathcal M;\mathbb R)$ for every $t\in\mathbb R$.
The complex-linear extension of $\chi_{\rm av}$ satisfies $\chi_{\rm av}+4M_{\rho_{\rm av}}G\in\Psi^{-3}$, so the proof of \eqref{eq:osc-forward} applies to the mesh average.

For the perturbations $w_n$ in Section~\ref{subsec:symbol-numerics}, the principal symbol approximation to $\chi_{\rm av}w_n$ is
$$
  \sigma_{-2}(\chi_{\rm av})(\cdot,\xi_n)w_n
  =-\frac{4\rho_{\rm av}w_n}{|\xi_n|^2},
$$
as in \eqref{eq:main-response-symbol}.
Substituting this approximation for $\chi_{\rm av}w_n$ in \eqref{eq:symbol-diagnostics} gives the reference values
\begin{align*}
  g_n &\longmapsto g_n^{\mathrm{principal}}
  =-\left\langle w_n,-\frac{4\rho_{\rm av}w_n}{|\xi_n|^2}\right\rangle_{L^2}
  =\frac{4}{|\xi_n|^2}\int_{\mathcal M}\rho_{\rm av}w_n^2,\\
  Q_n &\longmapsto \frac{|\xi_n|^2g_n^{\mathrm{principal}}}{4\int_{\mathcal M}\rho_{\rm av}w_n^2}=1,\\
  E_n &\longmapsto \frac{\|-4\rho_{\rm av}w_n+4\rho_{\rm av}w_n\|_2}{4\|\rho_{\rm av}w_n\|_2}=0.
\end{align*}

For the periodized Gaussian $a$, subtracting the mean of $a\cos(\xi_n\cdot(x-x_c))$ does not affect the response since $\chi_{\rm av}1=0$.
This mean is $O(n^{-1})$ by \eqref{eq:osc-calculus}, and cosine averaging gives
$$
 \|\rho_{\rm av}w_n\|_2\geq\int_{\mathcal M}\rho_{\rm av}w_n^2
 \longrightarrow\frac{\int_{\mathcal M}\rho_{\rm av}a^2}{\|a\|_2^2}>0.
$$
For the full response $\chi_{\rm av}w_n$, the errors in \eqref{eq:symbol-diagnostics} satisfy, as $n\to\infty$,
\begin{equation}\label{eq:response-error-rates}
  |Q_n-1|=O(|\xi_n|^{-2}),\qquad
  E_n=O(|\xi_n|^{-1}).
\end{equation}

To see this, write $k=|\xi_n|$, $e=\frac{b_1}{|b_1|}$ and $\phi_n=\xi_n\cdot(x-x_c)$.
For each occupied orbital at a fixed mesh point $\kappa$, set
$$
  L=h_\kappa(v_0)-\eps_{i,\kappa},\qquad
  D_\kappa=\partial_e+\mathrm i\kappa\cdot e,\qquad
  R=R_{i,\kappa}^{Q_\kappa},
$$
where $\eps_{i,\kappa}$ is the corresponding eigenvalue and $\partial_e=e\cdot\nabla$.
For any fixed smooth periodic function $f$, the product rule gives
\begin{align*}
 L(f\cos\phi_n)
 &=\left(\frac{k^2}{2}f+Lf\right)\cos\phi_n+k(D_\kappa f)\sin\phi_n,\\
 L(f\sin\phi_n)
 &=\left(\frac{k^2}{2}f+Lf\right)\sin\phi_n-k(D_\kappa f)\cos\phi_n.
\end{align*}
Applying these identities to
$$
 z_n=2k^{-2}f\cos\phi_n-4k^{-3}(D_\kappa f)\sin\phi_n
$$
and using \eqref{eq:osc-calculus} with $j=2$, we obtain
\begin{align*}
 Lz_n-f\cos\phi_n
 &=k^{-2}(2Lf+4D_\kappa^2f)\cos\phi_n-4k^{-3}(LD_\kappa f)\sin\phi_n\\
 &=O_{H^{-2}}(k^{-4}).
\end{align*}
The same estimate gives $\|z_n\|_{H^{-2}}=O(k^{-4})$.
Since $I-Q_\kappa$ is smoothing, $\|(I-Q_\kappa)z_n\|_2=O(k^{-4})$.
Using $RL=Q_\kappa$ and the boundedness of $R:H^{-2}\to L^2$, we conclude that
$$
 R(f\cos\phi_n)
 =2k^{-2}f\cos\phi_n-4k^{-3}(D_\kappa f)\sin\phi_n+O_{L^2}(k^{-4}).
$$

We now take $f=a\psi_{i,\kappa}$ in this expansion.
Since the term involving $\mathrm i\kappa\cdot e$ has zero real part after multiplication by $\overline{\psi_{i,\kappa}}$,
$$
 m\operatorname{Re}\sum_{i=1}^{n_{\rm occ}}\overline{\psi_{i,\kappa}}D_\kappa(a\psi_{i,\kappa})
 =\rho_\kappa\partial_e a+\tfrac12 a\partial_e\rho_\kappa.
$$
For $u_n=a\cos\phi_n$ as in Section~\ref{subsec:symbol-numerics}, \eqref{eq:osc-calculus} and cosine averaging give
$$
 \|\Pi_{\rm c}u_n\|_2=O(k^{-2}),\qquad
 d_n:=\|(I-\Pi_{\rm c})u_n\|_2\longrightarrow\frac{\|a\|_2}{\sqrt{2}}>0.
$$
Substituting into the Sternheimer formula, averaging over the Bloch mesh and using $\chi_{\rm av}1=0$, we obtain
$$
 r_n:=k^2\chi_{\rm av}w_n+4\rho_{\rm av}w_n
 =\frac{4B}{kd_n}\sin\phi_n+O_{L^2}(k^{-2}),
 \qquad B=2\rho_{\rm av}\partial_e a+a\partial_e\rho_{\rm av}.
$$
Thus $\|r_n\|_2=O(k^{-1})$.
On the other hand, \eqref{eq:osc-calculus} with $j=1$ gives
$$
 \int_{\mathcal M}aB\cos\phi_n\sin\phi_n
 =\frac12\int_{\mathcal M}aB\sin(2\phi_n)
 =O(k^{-1}).
$$
It follows that $\langle w_n,r_n\rangle_{L^2}=O(k^{-2})$.
Since
$$
 1-Q_n=\frac{\langle w_n,r_n\rangle_{L^2}}{4\int_{\mathcal M}\rho_{\rm av}w_n^2},
 \qquad E_n=\frac{\|r_n\|_2}{4\|\rho_{\rm av}w_n\|_2},
$$
the lower bounds on the denominators established above yield \eqref{eq:response-error-rates}.

\subsection{Direct KS inversion for the hydrogen molecule}\label{subsec:h2-inversion}

We derive the inversion formulas used in Section~\ref{subsec:high-frequency-numerics}.
In the spin-restricted KS ground state of $\mathrm H_2$, the electron density is twice the square of the normalized ground-state orbital.
We therefore write
$$
  \psi_0=\sqrt{\frac{\rho_0}{2}},\qquad
  \psi_{\mathrm{tar}}=\sqrt{\frac{\rho_{\mathrm{tar}}}{2}}=\psi_0 f_k,\qquad
  f_k:=\sqrt{\frac{\rho_{\mathrm{tar}}}{\rho_0}}.
$$
Since the perturbation preserves the electron number, $\|\psi_{\mathrm{tar}}\|_2=1$.
The factor $f_k$ is the positive square root of the expression in square brackets in the definition of $\rho_{\mathrm{tar}}$.
It extends smoothly to the boundary, so $\psi_{\mathrm{tar}}$ satisfies the same homogeneous Dirichlet condition as $\psi_0$.

We fix the additive constant in the target potential by requiring the occupied eigenvalue to coincide with its reference value $\eps_1(v_0)$.
The reference and target orbitals then satisfy
$$
  \left(-\frac12\Delta+v_0\right)\psi_0
  =\eps_1(v_0)\psi_0,\qquad
  \left(-\frac12\Delta+v_{\mathrm{tar}}\right)\psi_{\mathrm{tar}}
  =\eps_1(v_0)\psi_{\mathrm{tar}}.
$$
In the interior of the computational domain away from the nuclei, the product rule gives
\begin{align*}
  v_{\mathrm{tar}}
  &=\eps_1(v_0)+\frac{\Delta\psi_{\mathrm{tar}}}{2\psi_{\mathrm{tar}}}\\
  &=v_0+\frac{\Delta(\psi_0 f_k)-f_k\Delta\psi_0}{2\psi_0 f_k}\\
  &=v_0+\frac{\Delta f_k+\nabla\log\rho_0\cdot\nabla f_k}{2f_k},
\end{align*}
where we used $2\nabla\psi_0=\psi_0\nabla\log\rho_0$.
We evaluate the last expression by differentiating $f_k$ analytically and $\psi_0$ numerically.

To reconstruct $v_{\mathrm{inv}}$ from $\rho_{\mathrm{tar}}$, we first subtract the inversion formulas for the two orbitals to eliminate the common eigenvalue.
We then replace $-\frac12\Delta$ by the discrete kinetic energy operator $T_h$ acting on the nodal values of the orbitals and set
\begin{align*}
  v_{\mathrm{inv}}-v_0
  &:=\frac{T_h\psi_0}{\psi_0}-\frac{T_h\psi_{\mathrm{tar}}}{\psi_{\mathrm{tar}}}\\
  &=-\frac{T_h\big(\psi_0(f_k-1)\big)-(f_k-1)T_h\psi_0}{\psi_0 f_k}.
\end{align*}
We evaluate the last expression pointwise at the interior grid nodes.
This formulation ensures that $v_{\mathrm{inv}}=v_0$ when $\rho_{\mathrm{tar}}=\rho_0$, even if the discrete reference eigenpair has a small residual.

\section{Counterexamples under weaker regularity assumptions}\label{app:endpoints}

The conditions $s+2>\frac{d}{2}$ and $p>\frac{d}{2}$ in \eqref{eq:space-pairs} play different roles.
For $s+2\le \frac{d}{2}$, nonnegativity obstructs local surjectivity in the fixed-mass affine space.
For $p=\frac{d}{2}$, even gapped potentials of arbitrarily small $L^p$ norm may yield densities outside $W^{2,p}$.

Both examples concern one particle on the flat torus $\mathcal M=\mathbb R^d/(2\pi\mathbb Z)^d$ of volume $V=(2\pi)^d$.
At $v_0=0$, the normalized ground-state orbital is $V^{-\frac{1}{2}}$, the density is $\rho_0=V^{-1}$, and $\eps_2(0)-\eps_1(0)=\frac{1}{2}$.

\begin{proposition}\label{prop:endpoint-sobolev}
For $t\le \frac{d}{2}$, every neighborhood of $\rho_0$ in $\rho_0+H^t_\diamond$ contains a smooth function that is negative on a nonempty open set.
Consequently, $\operatorname{Range}(\mathcal F)$ cannot contain such a neighborhood.
\end{proposition}
\begin{proof}
For $R\ge2$, with $k\in\mathbb Z^d$, put
\begin{equation*}
  S_R=\sum_{0<|k|\le R}|k|^{-d},\quad \eta_R(x)=-\frac{2}{VS_R}\sum_{0<|k|\le R}|k|^{-d}e^{ik\cdot x}.
\end{equation*}
A standard volume comparison, with the inner and outer radii shifted by $\sqrt d$ in opposite directions, yields
\[
  \#\{k\in\mathbb Z^d:2^j<|k|\le 2^{j+1}\}\asymp 2^{dj}
\]
for all sufficiently large $j$.
Summing over the dyadic shells gives $S_R\asymp\log R$. Symmetry and the absence of the zero mode give $\eta_R\in C^\infty(\mathcal M;\mathbb R)\cap H^t_\diamond$.
By Parseval's identity,
$$ \|\eta_R\|_{H^t}^2 =\frac{4}{VS_R^2}\sum_{0<|k|\le R}(1+|k|^2)^t|k|^{-2d} \le\frac{C_t}{S_R^2}\sum_{0<|k|\le R}|k|^{-d} =\frac{C_t}{S_R}\longrightarrow0 . $$
On the other hand, $\int_{\mathcal M}(\rho_0+\eta_R)=1$ and $(\rho_0+\eta_R)(0)=-V^{-1}$.
By continuity, $\rho_0+\eta_R$ is negative on an open neighborhood of the origin and thus cannot be a ground-state density.
\end{proof}

Thus the local surjectivity in Theorem~\ref{thm:wellposed} cannot extend to $t=s+2\le \frac{d}{2}$ in the full mass-one affine space. The argument does not apply to relative neighborhoods in the nonnegative cone.

\begin{proposition}\label{prop:endpoint-lebesgue}
Let $d\ge3$ and $p=\frac{d}{2}$. For all sufficiently large $T$, there exist real potentials $v_T\in L^p_\diamond$ with $\|v_T\|_p\to0$ as $T\to\infty$ and $\eps_2(v_T)-\eps_1(v_T)\ge\frac{1}{4}$ for which the normalized positive ground-state orbital $\psi_T$ satisfies
$$ \psi_T\in W^{2,p},\quad \rho_{v_T}=\psi_T^2\notin W^{2,p}. $$
\end{proposition}
\begin{proof}
\emph{Step 1. Construction of the potential.}
We choose the logarithmic singularity so that the Hessian of the orbital lies in $L^p$ while that of its square does not.
As seen in Step~3, it suffices to require $p(a-1)<-1<p(2a-1)$. For $p=\frac{d}{2}$, we take $a=\frac{3(d-2)}{4d}$.

Fix $0<r_0<\pi$.
Choose a nonnegative $\sigma\in C^\infty(\mathbb R)$ equal to zero for $t\le0$ and to $t$ for $t\ge1$. For $0<r=|x|<r_0$, put $t=\log\!\left(\frac{r_0}{r}\right)$. For $T\ge1$, define
$$
\Phi_T(x)=
\begin{cases}
  \left(1+\frac{\sigma(t)}{T}\right)^a,&0<r<r_0,\\
  1,&x\notin B_{r_0}(0),
\end{cases}
\quad b_T=\frac{\Delta\Phi_T}{2\Phi_T}\quad(x\ne0).
$$
Both functions extend smoothly across $r=r_0$. For a radial function $F(t)$,
$$ \partial_r F=-r^{-1}F',\quad \partial_r^2 F=r^{-2}(F''+F'),\quad \Delta F=r^{-2}\big(F''-(d-2)F'\big). $$
Thus $|b_T|\le \frac{C}{T}$ for $0\le t\le1$, and for $t\ge1$,
\begin{equation*}
  b_T(r)=-\frac{a(d-2)}{2r^2(T+t)} +\frac{a(a-1)}{2r^2(T+t)^2}.
\end{equation*}
Using $2p=d$ and $\frac{\dd r}{r}=-\dd t$, we obtain
$$
\begin{aligned}
  \|b_T\|_p^p &\le CT^{-p}+C\int_1^\infty(T+t)^{-p}\dd t \le C'T^{1-p}\longrightarrow0,\\
  v_T&=b_T-\Pi_{\rm c}b_T,\quad
  \|v_T\|_p\le\|b_T\|_p+\|\Pi_{\rm c}b_T\|_p\le2\|b_T\|_p .
\end{aligned}
$$

\emph{Step 2. The weak ground-state equation and the gap.}
Put $\psi_T=c_T\Phi_T$, $c_T=\|\Phi_T\|_2^{-1}$. For $r<\frac{r_0}{e}$ we have $\psi_T=c_T T^{-a}(T+t)^a$ and
$$ \int_{B_{\frac{r_0}{e}}} |\nabla_g\psi_T|^2 \le C_T\int_0^{\frac{r_0}{e}}r^{d-3}\left(T+\log\!\left(\frac{r_0}{r}\right)\right)^{2a-2}\dd r<\infty . $$
The logarithmic growth gives $\psi_T\in L^2$. For $t_\epsilon=\log\!\left(\frac{r_0}{\epsilon}\right)$, the boundary terms in distributional differentiation are bounded by
$$ \int_{\partial B_\epsilon}|\psi_T| \le C_T\epsilon^{d-1}(T+t_\epsilon)^a,\quad \int_{\partial B_\epsilon}|\nabla_g\psi_T| \le C_T\epsilon^{d-2}(T+t_\epsilon)^{a-1}. $$
Both bounds vanish as $\epsilon\downarrow0$, so $\psi_T\in H^1$. By $H^1\hookrightarrow L^{\frac{2d}{d-2}}$ and H\"older's inequality, $b_T\psi_T\in L^{\frac{2d}{d+2}}$.
Integration by parts outside $B_\epsilon$ and passage to the limit give $-\frac{1}{2}\Delta\psi_T+b_T\psi_T=0$ in distributions on $\mathcal M$.
The same inequalities yield
$$ \left|\int_{\mathcal M}b_T\overline u w\right|\le\delta_T\|u\|_{H^1}\|w\|_{H^1},\quad
\delta_T:=C\|b_T\|_p\longrightarrow0 . $$
It follows by density of smooth test functions that $\mathfrak h_{b_T}(u,\psi_T)=0$ for all $u\in H^1$.
Moreover,
$$ \left(\frac{1}{2}-\delta_T\right)\|\nabla_g u\|_2^2-\delta_T\|u\|_2^2
\le \mathfrak h_{b_T}(u,u)
\le\left(\frac{1}{2}+\delta_T\right)\|\nabla_g u\|_2^2+\delta_T\|u\|_2^2 . $$
For sufficiently large $T$, $\mathfrak h_{b_T}(u,u)+\|u\|_2^2$ is therefore equivalent to $\|u\|_{H^1}^2$.
Hence the form is closed and bounded from below.
The representation theorem for closed forms~\cite[Theorems~VI.2.1 and~VI.2.6]{Kato1995} gives the associated self-adjoint operator $h_{b_T}$, which has compact resolvent by the compact embedding $H^1\hookrightarrow L^2$.

The weak equation gives $h_{b_T}\psi_T=0$. By the min--max principle for quadratic forms~\cite[Theorem~XIII.2]{ReedSimon1978},
$$ \eps_2(b_T)\ge(1-2\delta_T)\eps_2(0)-\delta_T=\frac{1}{2}-2\delta_T\ge\frac{1}{4} $$
for all sufficiently large $T$.
Thus zero is the simple lowest eigenvalue.
Subtracting $\Pi_{\rm c}b_T$ shifts all eigenvalues by the same constant and preserves the eigenfunctions and the gap.

\emph{Step 3. Regularity of the orbital and its square.}
We write $D^2$ for the Hessian in flat coordinates. For $t\ge1$, the radial formulas give
$$ |D^2\psi_T|\le C_T r^{-2}(T+t)^{a-1},\quad \frac{(\psi_T^2)'(r)}{r} =-2ac_T^2 T^{-2a} r^{-2}(T+t)^{2a-1}. $$
The second expression is a tangential eigenvalue of $D^2(\psi_T^2)$.
Since $\psi_T$ grows at most logarithmically near the origin and $|\nabla_g\psi_T|\leq C_T r^{-1}$, both $\psi_T$ and $\nabla_g\psi_T$ belong to $L^p$ for $p<d$.
The boundary estimates in Step~2 identify the classical second derivatives of $\psi_T$ away from the origin with its weak derivatives on the torus.
Using $2p=d$ again, we obtain
$$
\begin{aligned}
  \int_{B_{\frac{r_0}{e}}}|D^2\psi_T|^p &\le C_T\int_1^\infty(T+t)^{p(a-1)}\dd t<\infty, &p(a-1)&=-\frac{d+6}{8}<-1,\\
  \int_{B_{\frac{r_0}{e}}\setminus\{0\}}|D^2(\psi_T^2)|^p &\ge c'_T\int_1^\infty(T+t)^{p(2a-1)}\dd t=\infty, &p(2a-1)&=\frac{d-6}{4}>-1
\end{aligned}
$$
with $c'_T>0$.
The first estimate gives $\psi_T\in W^{2,p}$.
If $\psi_T^2$ belonged to $W^{2,p}$, its weak Hessian would agree with the classical Hessian on $\mathcal M\setminus\{0\}$, contradicting the second estimate.
Hence $\rho_{v_T}=\psi_T^2\notin W^{2,p}$.
\end{proof}

\section*{AI use declaration}
The authors used generative AI tools to assist with the mathematical analysis and proofs, the numerical implementation, and the preparation of the manuscript.
The authors have carefully checked all proofs and take full responsibility for the contents of this paper.

\setlength{\bibsep}{2.5pt plus 1pt minus 1pt}
\renewcommand{\bibfont}{\small}
\bibliographystyle{abbrvnat}
\bibliography{references}
\end{document}